\documentclass[final,hidelinks,onefignum,onetabnum]{siamart251216}

\usepackage{amssymb}
\usepackage{graphicx}
\usepackage{epstopdf}
\usepackage{algorithmic}
\usepackage{booktabs}
\usepackage{multirow}
\usepackage{enumitem}
\usepackage[caption=false]{subfig}
\ifpdf
  \DeclareGraphicsExtensions{.eps,.pdf,.png,.jpg}
\else
  \DeclareGraphicsExtensions{.eps}
\fi

\newsiamremark{remark}{Remark}
\newsiamremark{hypothesis}{Hypothesis}
\crefname{hypothesis}{Hypothesis}{Hypotheses}
\newsiamthm{claim}{Claim}
\newsiamremark{fact}{Fact}
\crefname{fact}{Fact}{Facts}
\newsiamremark{example}{Example}
\crefname{example}{Example}{Examples}
\Crefname{example}{Example}{Examples}
\AddToHook{env/example/begin}{\crefalias{theorem}{example}}

\headers{CN-Type Schemes for the Dissipative Rotating GPE}
{X. Teng, W. Liu, and X. Qian}

\title{Numerical Analysis of Crank--Nicolson-Type Schemes for the Dissipative Rotating Gross--Pitaevskii Equation\thanks{\funding{This work was supported by the National Natural
Science Foundation of China (Grant Nos.~12571448 and 12371374), the Innovation Research Foundation of NUDT (202402-YJRC-XX-002), and the Science and Technology Innovation Program of Hunan Province (Grant No.~2026RC1041).}}}

\author{
Xueqing Teng\thanks{
College of Science, National University of Defense Technology,
Changsha 410073, China
(\email{tengxueqing22@nudt.edu.cn}).
}
\and
Wei Liu\thanks{
Corresponding author. College of Science,
National University of Defense Technology, Changsha 410073, China
(\email{wl@nudt.edu.cn}).
}
\and
Xu Qian\thanks{
College of Science, National University of Defense Technology,
Changsha 410073, China
(\email{qianxu@nudt.edu.cn}).
}
}

\usepackage{amsopn}

\ifpdf
\hypersetup{
  pdftitle={Numerical Analysis of Crank--Nicolson-Type Schemes for the Dissipative Rotating Gross--Pitaevskii Equation},
  pdfauthor={Xueqing Teng, Wei Liu, and Xu Qian}
}
\fi

\begin{document}
\raggedbottom
\maketitle
\begin{abstract}
The dissipative rotating Gross--Pitaevskii equation is an effective model for relaxation and vortex dynamics in finite-temperature Bose--Einstein condensates. Despite its widespread use in computational physics, structure-preserving discretizations and rigorous numerical analysis for its mass-conservative formulation remain limited, particularly in the presence of a globally defined, solution-dependent chemical potential.
In this work, we rigorously analyze two Crank--Nicolson-type finite difference schemes in $2\mathrm{D}$. The fully implicit scheme exactly preserves mass and satisfies a discrete energy dissipation law. We establish its solvability
and optimal $\mathcal{O}(h^2+\tau^2)$ error estimates in the discrete $L^2$ norm, and investigate its long-time behavior at both the time-semidiscrete and fully discrete levels.
To reduce the cost of nonlinear solves, we further propose a linearly implicit method via temporal extrapolation and an auxiliary correction of the chemical potential. The resulting scheme requires only two linear solves with a fixed coefficient matrix and a scalar quadratic equation, while maintaining mass conservation and the same error estimate, incurring only a controllable energy-dissipation residual. 
For $g\ge0$, the schemes and main theoretical results can be extended to $3\mathrm{D}$ with minor modifications. 
Numerical experiments validate the theoretical results and illustrate the performance of the proposed schemes for rotating condensate dynamics.
\end{abstract}



\section{Introduction}

At finite temperatures, interactions between a Bose--Einstein condensate (BEC) and the thermal cloud lead to the damping of excitations and relaxation toward equilibrium. The dissipative Gross--Pitaevskii equation (dGPE) accounts for these effects by introducing phenomenological damping into the conservative Gross--Pitaevskii equation (GPE)  \cite{pitaevskii1961vortex,gross1963hydrodynamics,bao2013mathematical}, without explicitly resolving the dynamics of the thermal cloud. Choi et al.~\cite{choi1998phenomenological} introduced this approach for trapped BECs, following Pitaevskii's phenomenological treatment of superfluid helium near the $\lambda$ point \cite{pitaevskii1959phenomenological}. The dGPE and its variants have been used to demonstrate how periodic optical driving counteracts damping and extends the lifetime of dark solitons \cite{proukakis2004parametric} and to reproduce experimentally observed Kolmogorov scaling in the velocity structure functions of turbulent $2\mathrm{D}$ BECs \cite{zhao2025kolmogorov}. Bland et al.~\cite{bland2022two} used a stochastic extended GPE with damping and thermal fluctuations to identify an experimentally validated evaporative-cooling route to $2\mathrm{D}$ dipolar supersolidity.

In rotating BECs, $2\mathrm{D}$ dGPE simulations capture the evolution from elliptic deformation and surface instability to vortex nucleation and lattice formation \cite{kasamatsu2003nonlinear,tsubota2002vortex}, with the calculated deformation dynamics agreeing with the experimental measurements of Madison et al.~\cite{madison2001stationary}. Such simulations further reveal vortex-line vibrations arising from Kelvin-wave excitations during vortex nucleation in $3\mathrm{D}$ \cite{kasamatsu2005three} and giant-vortex formation in rapidly rotating condensates \cite{kasamatsu2002giant}. In this work, we consider the mass-conservative formulation of the rotating dGPE \cite{tsubota2002vortex} on a sufficiently large bounded computational domain $\Omega\subset\mathbb R^d$ ($d=2,3$) with homogeneous Dirichlet boundary conditions to approximate the far-field decay of the wave function:
\begin{equation}\label{equ:dissgp2}
(\mathrm{i}-\gamma)\partial_t\psi
=\left[-\frac12\Delta+V(\mathbf{x})-\omega L_z
+g|\psi|^2-\mu(\psi)\right]\psi.
\end{equation}
Here, $\psi = \psi(\mathbf{x}, t)$ is the complex-valued wave function; $\gamma > 0$ is a damping coefficient fitted to experimental data \cite{choi1998phenomenological}; $V\in C(\bar{\Omega};\mathbb R)$ is the nonnegative trapping potential; $L_z=-\mathrm{i}(x\partial_y-y\partial_x)$ is the $z$-component of the angular momentum operator, and $\omega$ is the angular velocity about the $z$-axis. Throughout this paper, we consider nonzero initial data $\psi(\cdot,0)=\psi_0\neq0$. The chemical potential is defined by
\begin{equation}\label{equ:mu2}
\mu(\psi(\cdot,t)) = \frac{1}{\|\psi\|_{L^2}^2}
\int_\Omega \left[ \frac12|\nabla\psi|^2 +V(\mathbf{x})|\psi|^2 -\omega\overline{\psi}L_z\psi
+g|\psi|^4 \right] \mathrm{d}\mathbf{x}.
\end{equation}
This choice yields the mass conservation property
\begin{equation}\label{equ:massconserve}
\|\psi(\cdot,t)\|_{L^2}^2=\|\psi(\cdot,0)\|_{L^2}^2.
\end{equation}
The associated energy functional is defined by
\begin{equation}\label{equ:energy2}
E(\psi(\cdot,t)) = \int_\Omega \left[ \frac12|\nabla\psi|^2
+V(\mathbf{x})|\psi|^2 -\omega\overline{\psi}L_z\psi +\frac{g}{2}|\psi|^4
\right]\mathrm{d}\mathbf{x}.
\end{equation}
The damping coefficient $\gamma>0$ induces energy dissipation, characterized by
\begin{equation*}
\frac{\mathrm{d}}{\mathrm{d}t}E(\psi(\cdot,t))
=-2\gamma\|\partial_t\psi(\cdot,t)\|_{L^2}^2
\leq 0.
\end{equation*}

At the continuous level, Cheskidov et al. \cite{cheskidov2017global} established global well-posedness and the existence of a global attractor for a dGPE with constant chemical potential. For the mass-conserving formulation, Antonelli and Shakarov \cite{antonelli2024existence} established global well-posedness and investigated the long-time behavior of solutions. In the physics literature, 
numerical simulations of the dGPE have employed Runge--Kutta methods \cite{choi1998phenomenological}, alternating-direction implicit methods \cite{kasamatsu2003nonlinear}, and Crank--Nicolson (CN)-type schemes \cite{tsubota2002vortex,kasamatsu2005three}. These CN-based studies describe chemical-potential adjustments to maintain normalization, with the main emphasis on the physical simulations rather than on the structural properties of the underlying discretizations. Since spurious mass drift or nonphysical energy behavior may distort long-time simulations, it is desirable to construct stable and accurate schemes that preserve mass conservation and energy dissipation at the discrete level.


A direct approach to preserving energy structures is to construct a two-level discrete energy gradient whose inner product with the solution increment reproduces the energy difference between consecutive time levels. Discrete variational derivative methods \cite{matsuo2001dissipative,huang2025high} construct such gradients by enforcing discrete energy identities, whereas average vector field methods \cite{celledoni2012preserving} obtain them by integrating the variational derivative along the segment joining the two states. Our fully implicit CN scheme discretizes the nonlinear term by adopting this mechanism and determines the chemical potential consistently with the mass constraint.
To reduce the computational cost of nonlinear solves, auxiliary variable approaches such as invariant energy quadratization \cite{yang2017numerical,zhao2017numerical} and scalar auxiliary variable (SAV) methods \cite{shen2018scalar,feng2021highorder} reformulate the nonlinear energy as a quadratic form, enabling linearly implicit schemes with modified energy-dissipation laws. Combining SAV with a Lagrange multiplier approach \cite{cheng2020new} further enforces global constraints through low-dimensional algebraic equations \cite{cheng2020global,zhang2023new}. Rather than quadratizing the nonlinear energy, the supplementary variable method \cite{gong2021supplementary} adds correction terms to the evolution equation and determines their scalar coefficients from prescribed dissipation laws. For the present dGPE, we also develop a CN treatment in which the nonlinearity and the chemical potential are extrapolated and a scalar correction is determined from the mass constraint.

Rigorous error analyses for CN-type Galerkin and linearly implicit finite element schemes for the nonrotating nonlinear Schr\"odinger equation have been established in $2\mathrm{D}$ and $3\mathrm{D}$ \cite{akrivis1991fully,zouraris2001convergence}. The inclusion of angular-momentum rotation, however, introduces a sign-indefinite contribution $-\omega(L_z \psi,\psi)$ to the energy, requiring additional estimates to establish the energy lower bound. For the rotating GPE, Bao and Cai \cite{bao2013optimal} provided a classical benchmark for the CN finite difference (CNFD) and semi-implicit FD schemes, establishing second-order convergence in both discrete $L^2$ and $H^1$ norms. Subsequent studies further refined the $H^1$-error analysis of CN-type FD schemes, with particular attention to optimal convergence without grid-ratio restrictions. Cui et al. \cite{cui2018optimal} derived the corresponding estimates by combining classical energy estimates with a lifting argument. Analogous error estimates \cite{wang2018unconditional} were obtained for a variant with an alternative treatment of the nonlinearity. 

These works provide important analytical foundations for the conservative GPE, yet they do not cover the dissipative dynamics considered here. The main additional difficulty arises from the solution-dependent chemical potential, which involves a nonlinear functional of the wave function divided by its squared $L^2$ norm. This nonlocal quotient requires control of the denominator away from zero, while estimates of differences in the chemical-potential term involve discrete $H^1$ norms of solution differences. The resulting gradient contributions complicate the closure of discrete $L^2$ estimates in the presence of the sign-indefinite rotational term.

In this paper, we develop and analyze two CN-type schemes for the dGPE. 
The implicit CN scheme preserves mass conservation and satisfies an energy dissipation law. These structure-preserving properties, together with the energy lower bound, enable us to control the denominator of the chemical potential. 
For the time-semidiscrete scheme, we establish a uniform $H^2$ bound for the midpoint sequence at sufficiently large times and prove its subsequential convergence in $H^1$ to a stationary solution of the continuous constrained problem. Subsequential convergence to a discrete stationary state also holds at the fully discrete level. By exploiting the damping term in conjunction with a discrete G{\aa}rding inequality for the rotating linear operator, we control the additional gradient contributions and establish unique solvability and $\mathcal{O}(h^2+\tau^2)$ error estimates in the discrete $L^2$ norm without a mesh-ratio restriction. 

To avoid nonlinear iterations while retaining exact mass conservation, we further develop a linearly implicit scheme. Each time step requires only two linear solves with the same time-independent coefficient matrix and the solution of a scalar quadratic equation. We prove that exactly one root of the quadratic equation yields an auxiliary correction consistent with the continuous limit and of order $\mathcal{O}(h^2+\tau^2)$, and establish unique solvability, the same optimal error estimate, and a bound on the residual in the discrete energy-dissipation law.

The remainder of this paper is organized as follows. In Section \ref{sec:semi_cn}, we analyze the structural properties and long-time behavior of the time-semidiscrete CN scheme. Section \ref{sec:implicit_cn} presents the fully discrete CN scheme and addresses its solvability and error analysis. The linearly implicit CN scheme is developed and
analyzed in Section \ref{sec:linear_cn}. Section 5 provides numerical experiments, and Section \ref{sec:conclusions} concludes the paper.

\section{Time-Semidiscrete Crank--Nicolson Scheme}\label{sec:semi_cn}
\subsection{Scheme formulation and structural properties}
We restrict the following analysis to $2\mathrm{D}$, with $\Omega=(a,b)\times(c,d)\subset\mathbb R^2$. Let $\tau>0$ be the time step size and set $t_n:=n\tau$, $n=0,1,2,\ldots$. Throughout the analysis, $C>0$ denotes a generic constant independent of $n$, $h$ and $\tau$, which may take different values at different occurrences. For nonnegative $a$ and $b$, we write $a \lesssim b$ if $a\leq Cb$. 
Introduce
\[\mathcal A:=-\frac12\Delta+V(\mathbf{x})-\omega L_z,
\quad
D_tu^{n+\frac12}:=\frac{u^{n+1}-u^n}{\tau},
\quad
u^{n+\frac12}:=\frac{u^{n+1}+u^n}{2}.  \]
We approximate $\partial_t\psi$ by the centered difference $D_t\psi^{n+\frac12}$ and the linear term $\mathcal A\psi$ by the
midpoint approximation $\mathcal A\psi^{n+\frac12}$. For the cubic nonlinear term $\mathcal N(u):=g|u|^2 u$, we construct a two-level approximation 
satisfying an exact discrete chain rule for the quartic interaction energy. Specifically, define $\mathcal N(u,v):=g\frac{|u|^2+|v|^2}{2}\frac{u+v}{2}$, then
\begin{equation}\label{equ:nonlicha}
\frac{g}{2}\int_\Omega
\left(|\psi^{n+1}|^4-|\psi^n|^4\right)\mathrm d\mathbf{x}=2\Re\int_\Omega
\mathcal N(\psi^{n+1},\psi^n)
\overline{\left(\psi^{n+1}-\psi^n\right)}
\mathrm d\mathbf{x}.
\end{equation}
Setting $\mathcal N^{n+\frac12}:= \mathcal N(\psi^{n+1},\psi^n)$, we consider the CN scheme initialized with $\psi^0=\psi_0$:
\begin{gather}
(\mathrm{i}-\gamma)D_t\psi^{n+\frac12}
=\mathcal A\psi^{n+\frac12}
+\mathcal N^{n+\frac12}
-\mu^{n+\frac12}\psi^{n+\frac12},
\label{equ:semi_cn}\\
\mu^{n+\frac12}:=
\frac{\Re\langle
\mathcal A\psi^{n+\frac12}+\mathcal N^{n+\frac12},
\psi^{n+\frac12}\rangle}
{\|\psi^{n+\frac12}\|_{L^2}^2}.
\label{equ:mu_semi_cn}
\end{gather}

We now establish the structural properties of the CN scheme \eqref{equ:semi_cn}-\eqref{equ:mu_semi_cn}.
\begin{theorem}
\label{thm:semi_structure}
Let $\{\psi^n\}_{n\ge0}\subset H_0^1(\Omega;\mathbb C)$ be a solution of the CN scheme \eqref{equ:semi_cn}-\eqref{equ:mu_semi_cn}.
The scheme preserves mass:
\begin{equation}\label{equ:conser_semimass}
\|\psi^{n+1}\|_{L^2}^2
=\|\psi^n\|_{L^2}^2,\quad n\ge0,
\end{equation}
and satisfies the discrete energy-dissipation law
\begin{equation}\label{equ:semi_Eh_identity}
E(\psi^{n+1})-E(\psi^n) =-2\gamma\tau \|D_t\psi^{n+\frac12}\|_{L^2}^2,\quad n\ge0.
\end{equation}
\end{theorem}

\begin{proof}
By the self-adjointness of $\mathcal A$ and the definition of $\mu^{n+\frac12}$, taking the $L^2$ inner product of \eqref{equ:semi_cn} with $\psi^{n+\frac12}$ gives $\langle D_t\psi^{n+\frac12},
\psi^{n+\frac12}\rangle=0$, which yields \eqref{equ:conser_semimass}.
Testing with $\psi^{n+1}-\psi^n$ and taking real parts yields,
by \eqref{equ:nonlicha} and \eqref{equ:conser_semimass},
\begin{equation*}
E(\psi^{n+1})-E(\psi^n)  =2\Re\langle \mathcal{A} \psi^{n+\frac12} + \mathcal{N}^{n+\frac12},\psi^{n+1}-\psi^n\rangle
=-2\gamma\tau \|D_t\psi^{n+\frac12}\|_{L^2}^2.    
\end{equation*}
\end{proof}

\subsection{Long-time behavior} \label{app:longtime-cn}
Building on the structural properties, we now investigate the long-time behavior of the time-semidiscrete CN scheme. To this end, we first establish a Gårding inequality and an elliptic regularity estimate for \(\mathcal A\).

\begin{lemma}
\label{lem:A_estimates}
Let $R:=\max_{\mathbf{x}\in\bar{\Omega}}\sqrt{x^2+y^2}$. Then, for any $u\in H_0^1(\Omega)$ and $\varepsilon>0$,
\begin{equation}\label{equ:A_coercive}
\langle\mathcal Au,u\rangle
\ge(\frac12-\varepsilon)\|\nabla u\|_{L^2}^2
-\frac{|\omega|^2R^2}{4\varepsilon}\|u\|_{L^2}^2.
\end{equation}
Moreover, if $\mathcal Au\in L^2(\Omega)$, then $u\in H^2(\Omega)\cap H_0^1(\Omega)$,
\begin{equation}\label{equ:Ellipticregularity}
\|u\|_{H^2} \lesssim \|\mathcal Au\|_{L^2}+\|u\|_{L^2}.
\end{equation}
\end{lemma}
\begin{proof}
By the Cauchy--Schwarz and Young inequalities, for any $\varepsilon>0$,
\begin{equation*}
|\omega\Re\langle L_z u,u\rangle| \le |\omega|R\|\nabla u\|_{L^2}\|u\|_{L^2}
\le \varepsilon\|\nabla u\|_{L^2}^2 + \frac{|\omega|^2R^2}{4 \varepsilon}\|u\|_{L^2}^2.
\end{equation*}
Using $V(\mathbf{x})\ge0$, we obtain \eqref{equ:A_coercive}. Moreover, if $\mathcal Au\in L^2(\Omega)$, then $\|u\|_{H^1}\lesssim\|\mathcal Au\|_{L^2}+\|u\|_{L^2}$ follows from \eqref{equ:A_coercive} and the Cauchy--Schwarz inequality. Since $V(\mathbf{x}) \in L^\infty(\Omega)$, we have $-\Delta u=2\mathcal Au-2Vu+2\omega L_z u \in L^2(\Omega)$. The Dirichlet elliptic regularity estimate on $\Omega$ further gives $u\in H^2(\Omega)$ and
\begin{equation*}
\|u\|_{H^2} \lesssim \|\mathcal Au\|_{L^2}+\|u\|_{L^2}+\|\nabla u\|_{L^2}   
\lesssim \|\mathcal Au\|_{L^2}+\|u\|_{L^2}.
\end{equation*}
\end{proof}

\begin{theorem}
\label{thm:longtime_semi_cn}
Assume that either $g\geq0$, or $g<0$ with $\|\psi^0\|_{L^2}^2<1/|g|$.
Let $\{\psi^n\}_{n\geq0}\subset H_0^1(\Omega)$ be a solution of the CN scheme
\eqref{equ:semi_cn}-\eqref{equ:mu_semi_cn}. Then  $\{\psi^n\}_{n\geq0}$ is uniformly bounded in $H^1(\Omega)$, and there exists $n_0\geq0$ such that $\sup\limits_{n\geq n_0}\|\psi^{n+\frac12}\|_{H^2}<\infty$. Moreover, there exist a subsequence $\{\psi^{n_j+\frac12}\}_{j=1}^\infty$
and a stationary state $\psi^\ast\in H^2(\Omega)\cap H_0^1(\Omega)$
such that $\psi^{n_j+\frac12}\to\psi^\ast$ in $H^1(\Omega)$, with
\begin{equation}\label{equ:steadystate}
\mathcal A\psi^\ast+g|\psi^\ast|^2\psi^\ast
=\mu(\psi^\ast)\psi^\ast
\quad\text{in }L^2(\Omega).
\end{equation}
\end{theorem}

\begin{proof}
Set $\varepsilon:=\frac18(1+\min\{g,0\}\|\psi^0\|_{L^2}^2)>0$. By the $2 \mathrm{D}$ Gagliardo--Nirenberg inequality $\|u\|_{L^4}^4
\le \|u\|_{L^2}^2\|\nabla u\|_{L^2}^2$, together with \eqref{equ:conser_semimass}-\eqref{equ:A_coercive}, we obtain
\begin{equation}\label{equ:psi_h1}
\varepsilon\|\psi^n\|_{H^1}^2
\le E(\psi^n)+C_0\|\psi^0\|_{L^2}^2
\le E(\psi^0)+C_0\|\psi^0\|_{L^2}^2,
\end{equation}
where $C_0=|\omega|^2R^2/(4\varepsilon)+\varepsilon$.
Hence $\{\psi^n\}_{n\ge0}$ is uniformly bounded in
$H_0^1(\Omega)$, and the energy $E(\psi^n)$
is bounded from below.
We then establish the uniform $H^2$ bound for $\psi^{n+\frac12}$. By \eqref{equ:conser_semimass} and \eqref{equ:Ellipticregularity}, it suffices to show that $\|\mathcal A\psi^{n+\frac12}\|_{L^2}\le C$ for all sufficiently large $n$. To this end, we rewrite \eqref{equ:semi_cn} as the elliptic equation
\begin{equation}\label{equ:ellipticequ}
\mathcal{A}\psi^{n+\frac12} = (\mathrm{i}-\gamma)D_t\psi^{n+\frac12} - \mathcal{N}^{n+\frac12} + \mu^{n+\frac12}\psi^{n+\frac12}.   
\end{equation}
Since $\{E(\psi^n)\}_{n\ge0}$ is non-increasing and bounded from below, it follows from (\ref{equ:semi_Eh_identity}) that $\|D_t\psi^{n+\frac12}\|_{L^2} \to 0$. Next, the $H^1$ bound in \eqref{equ:psi_h1} and the Sobolev embedding
$H^1(\Omega)\hookrightarrow L^6(\Omega)$ in 2D, together with H\"older's inequality give 
\begin{equation}\label{equ:N_L2}
\|\mathcal N^{n+\frac12}\|_{L^2} \lesssim
\big(\|\psi^{n+1}\|_{L^6}^2 +\|\psi^n\|_{L^6}^2\big)\|\psi^{n+\frac12}\|_{L^6}
\lesssim 1.
\end{equation}
For the chemical-potential term in \eqref{equ:ellipticequ}, 
it follows from $\|D_t\psi^{n+\frac12}\|_{L^2}\to0$ and \eqref{equ:conser_semimass} that, for all sufficiently large $n$,
\begin{equation}\label{equ:psilowerbound}
\|\psi^{n+\frac12}\|_{L^2} \geq \|\psi^n\|_{L^2} - \frac{1}{2}\|\psi^{n+1}-\psi^n\|_{L^2} \geq \frac{\|\psi^0\|_{L^2}}{2} > 0.
\end{equation}
Furthermore, the boundedness of the sesquilinear form associated with $\mathcal A$, together with \eqref{equ:psi_h1}, \eqref{equ:N_L2}, and \eqref{equ:psilowerbound} implies $|\mu^{n+\frac12}|\lesssim 1$ and $\|\mu^{n+\frac12}\psi^{n+\frac12}\|_{L^2} \lesssim 1$.
Combining these estimates with \eqref{equ:ellipticequ} gives
$\|\mathcal A\psi^{n+\frac12}\|_{L^2}\lesssim 1$.
The estimate \eqref{equ:Ellipticregularity} further yields
\begin{equation}\label{equ:psih2bound}
\|\psi^{n+\frac12}\|_{H^2} \lesssim \|\mathcal A\psi^{n+\frac12}\|_{L^2}
+\|\psi^{n+\frac12}\|_{L^2} \lesssim 1,
\end{equation}
for all sufficiently large $n$.
Moreover, by the uniform $H^1$ bound \eqref{equ:psi_h1} and the Rellich compact embedding $H_0^1(\Omega)\Subset L^p(\Omega)$, there exist a subsequence $\{\psi^{n_j}\}_{j=1}^{\infty}$ and a function $\psi^\ast\in H_0^1(\Omega)$ such that $\psi^{n_j}\rightharpoonup\psi^\ast$ in $H_0^1(\Omega)$ and
\begin{equation}\label{equ:conver_lp}
\psi^{n_j}\to\psi^\ast
\quad\text{in }L^p(\Omega),\quad 2\leq p<\infty.
\end{equation}
Since $\|D_t\psi^{n+\frac12}\|_{L^2}\to0$, \eqref{equ:conver_lp} implies that
$\psi^{n_j+\frac12}\to\psi^\ast$ in $L^2(\Omega)$. The uniform $H^2$ bound \eqref{equ:psih2bound} and the compact embedding $H^2(\Omega)\Subset H^1(\Omega)$ imply $\{\psi^{n_j+\frac12}\}$ is relatively compact in $H^1(\Omega)$. Since every strongly convergent subsequence in $H^1(\Omega)$ has the same $L^2$ limit $\psi^*$, we have
\begin{equation}\label{equ:1/2}
\psi^{n_j+\frac12}\to\psi^*
\quad\text{in }H^1(\Omega).
\end{equation}

We finally show $\psi^*$ is a steady-state solution of \eqref{equ:dissgp2}.
The $H^2$ bound \eqref{equ:psih2bound} and the strong $H^1$ convergence \eqref{equ:1/2} imply $\psi^{n_j+\frac12}\rightharpoonup\psi^*$ in $H^2(\Omega)$. Since $\mathcal{A}:H^2(\Omega)\cap H_0^1(\Omega) \to L^2(\Omega)$ is a continuous linear operator, we obtain
\begin{equation}\label{equ:A_weak}
\mathcal{A}\psi^{n_j+\frac12} \rightharpoonup \mathcal{A}\psi^*
\quad \text{ in } L^2(\Omega).
\end{equation}
For the limit of $\mathcal N^{n+\frac12}$, since
$\psi^{n_j+1}-\psi^{n_j}
=2(\psi^{n_j+\frac12}-\psi^{n_j})$,
\eqref{equ:conver_lp}, \eqref{equ:1/2}, and the embedding
$H^1(\Omega)\hookrightarrow L^4(\Omega)$ imply
$\|\psi^{n_j+1}-\psi^{n_j}\|_{L^4}\to0$.
Moreover, by \eqref{equ:psih2bound} and the Sobolev embedding
$H^2(\Omega)\hookrightarrow L^\infty(\Omega)$, together with
H\"older's inequality, we obtain
\begin{equation}\label{equ:Nconver}
\begin{aligned}
\|\mathcal N^{n_j+\frac12}-g|\psi^*|^2\psi^*\|_{L^2}
&\lesssim
\|\psi^{n_j+1}-\psi^{n_j}\|_{L^4}^2
\|\psi^{n_j+\frac12}\|_{L^\infty}\\
&\quad+
\big(\|\psi^{n_j+\frac12}\|_{L^\infty}^2
+\|\psi^*\|_{L^\infty}^2\big)
\|\psi^{n_j+\frac12}-\psi^*\|_{L^2}
\to0.
\end{aligned}
\end{equation}
For the chemical potential $\mu^{n+\frac12}$, the convergence $\langle\mathcal A\psi^{n_j+\frac12}, \psi^{n_j+\frac12}\rangle \to \langle\mathcal A\psi^*,\psi^*\rangle$
follows from \eqref{equ:1/2} and  \eqref{equ:A_weak}.
Similarly, \eqref{equ:1/2} and \eqref{equ:Nconver} give $\langle\mathcal N^{n_j+\frac12}, \psi^{n_j+\frac12}\rangle \to g\|\psi^*\|_{L^4}^4$. 
Since $\|\psi^{n_j+\frac12}\|_{L^2}^2\to\|\psi^*\|_{L^2}^2=\|\psi^0\|_{L^2}^2>0$,
we deduce
\begin{equation}\label{equ:muconver}
\mu^{n_j+\frac12} \to \frac{\Re\langle\mathcal A\psi^*,\psi^*\rangle
+g\|\psi^*\|_{L^4}^4} {\|\psi^*\|_{L^2}^2} =\mu(\psi^*).
\end{equation}
Passing to the limit in \eqref{equ:ellipticequ}, using \eqref{equ:A_weak}-\eqref{equ:muconver}, and $\|D_t\psi^{n_j+\frac12}\|_{L^2}\to0$ yields \eqref{equ:steadystate}. Hence $\psi^*$ is a steady-state solution of \eqref{equ:dissgp2}.
\end{proof}

\section{Fully Discrete Crank--Nicolson Scheme}\label{sec:implicit_cn}

\subsection{Spatial discretization and structural properties}
We define the grid index sets $\mathcal{G}_{h}:=\{(i, j): 0 \leq i \leq N_x, 0 \leq j \leq N_y\}$ and $\mathcal{G}_{h}^{\circ}:=\{(i, j): 1 \leq i \leq N_x-1,1 \leq j \leq N_y-1\}$. The discrete function space is then defined as
\begin{equation*}
 X_h := \big\{ u = (u_{i, j})_{(i, j) \in \mathcal{G}_h} \in \mathbb{C}^{(N_x+1) \times (N_y+1)} : u_{0,j} = u_{N_x,j} = u_{i,0} = u_{i,N_y} = 0 \big\}.   
\end{equation*}
The spatial discretizations of the gradient operator, Laplacian operator, and rotation term are given by:
\begin{equation*}
\begin{aligned}
\delta_{x}^{+} u_{i, j} & =\frac{u_{i+1, j}-u_{i, j}}{h}, \ \ \delta_{y}^{+} u_{i, j}=\frac{u_{i, j+1}-u_{i, j}}{h}, \ \ \nabla_{h}^{+} u_{i, j}=(\delta_{x}^{+} u_{i, j}, \delta_{y}^{+} u_{i, j}), \\
\delta_{x}^2 u_{i, j} &= \frac{u_{i+1, j}-2 u_{i, j}+u_{i-1, j}}{h^{2}}, \ \ \delta_{y}^2 u_{i, j}=\frac{u_{i, j+1}-2 u_{i, j}+u_{i, j-1}}{h^{2}},  \\
\delta_{x} u_{i, j} &=\frac{u_{i+1, j}-u_{i-1, j}}{2 h},\ \ \delta_{y} u_{i, j}=\frac{u_{i, j+1}-u_{i, j-1}}{2 h}, \\
\Delta_{h} u_{i, j} &=\delta_{x}^2 u_{i, j}+\delta_{y}^2 u_{i, j}, \ \ L_{z}^{h} u_{i, j} =-\mathrm{i}(x_{i} \delta_{y} u_{i, j}-y_{j} \delta_{x} u_{i, j}). 
\end{aligned}   
\end{equation*}
Thus the discrete linear operator $A_h$ can be described as $A_h u_{i, j}=-\frac{1}{2} \Delta_h u_{i, j}+V_{i,j} u_{i, j}-\omega L_{z}^h u_{i, j}$, where $V_{i,j} = V(x_i, y_j)$. Furthermore, we introduce $(u, v)_h=h^2 \sum_{(i,j)\in\mathcal G_h^{\circ}} u_{i, j} \bar{v}_{i, j}$ and  $\|u\|_h^{2}=(u, u)_h$. The discrete infinity norm and $H^1$ norm are defined as $\|u\|_{\infty}=\max_{(i,j)\in \mathcal{G}_{h}^{\circ}}|u_{i, j}|$ and $\|u\|_{1,h} = (\|u\|^2_{h}+\|\nabla_h^+ u\|^2_{h})^{\frac{1}{2}}$, respectively, where
$\|\nabla_h^+u\|_h^2 :=h^2\sum_{i=0}^{N_x-1}\sum_{j=0}^{N_y-1}
\left(|\delta_x^+u_{i,j}|^2 +|\delta_y^+u_{i,j}|^2\right)$.
Moreover, the discrete energy and chemical-potential functionals are defined by
\begin{gather}
E_h(u) :=(A_hu,u)_{h} + \frac{g}{2}(|u|^4,1)_h,
\label{equ:disener}
\\
\mu_h(u) := \frac{\Re(A_hu,u)_{h} +g(|u|^4,1)_h}{\|u\|_h^2},
\quad u\in X_h\setminus\{0\}.
\label{equ:dismu}
\end{gather}

The fully discrete CN scheme is then given by 
\begin{gather}
(\mathrm{i}-\gamma)D_t\psi_{i,j}^{n+\frac12}
=
A_h \psi_{i, j}^{n+\frac{1}{2}}
+ N_{i,j}^{n+\frac12}
-\mu_h^{n+\frac12}\psi_{i,j}^{n+\frac12},
\quad (i,j)\in\mathcal G_h^\circ,
\label{equ:cn}
\\
\mu_h^{n+\frac12} :=\frac{\Re\bigl(A_h\psi^{n+\frac12}+N^{n+\frac12},\psi^{n+\frac12}\bigr)_{h}}{\|\psi^{n+\frac12}\|_h^2},
\label{equ:cn_mu}
\end{gather}
where $N_{i,j}^{n+\frac12} =\mathcal N(\psi_{i,j}^{n+1},\psi_{i,j}^n)$. The scheme is initialized with $\psi^0=P_h\psi_0$,
where $P_h$ is the grid restriction operator defined by
$(P_hu)_{i,j}:=u(x_i,y_j)$ for $(i,j)\in\mathcal G_h$. The resulting nonlinear system is solved by Newton's method
using the Sherman--Morrison formula, with two sparse linear
solves per iteration; see Appendix~\ref{app:cn_newton}.

Furthermore, the following lemma collects the discrete operator properties and inequalities used in the subsequent analysis.

\begin{lemma}\label{lem:discrete-estimates}
The discrete operator $A_h$ is self-adjoint and satisfies the following estimates for all $u,v\in X_h$ and $\varepsilon>0$:
\begin{align}
(A_hu,v)_h&=(u,A_hv)_h,\quad
|(A_hu,v)_h|\lesssim\|u\|_{1,h}\|v\|_{1,h},
\label{equ:Ahself}\\
(A_hu,u)_h&\ge (\frac12-\varepsilon)\|\nabla_h^+u\|_h^2-\frac{|\omega|^2R^2}{4\varepsilon}\|u\|_h^2.
\label{equ:El}
\end{align}
Moreover, the following discrete inequalities hold for all $u\in X_h$:
\begin{equation}\label{equ:nonine}
\|u\|_h^2\lesssim\|\nabla_h^+u\|_h^2,
\quad
(|u|^4,1)_h\le \|u\|_h^2\|\nabla_h^+u\|_h^2.
\end{equation}
\end{lemma}

\begin{proof}
Estimates \eqref{equ:Ahself} and \eqref{equ:nonine} follow
from \cite[Lemma~3.1]{bao2013optimal} and the
Cauchy--Schwarz inequality. Estimate \eqref{equ:El}
follows as in the proof of Lemma~\ref{lem:A_estimates}.
\end{proof}

The choice of $\mu_h^{n+\frac12}$ in \eqref{equ:cn_mu}, together with the self-adjointness of $A_h$ and the discrete chain rule, yields the following structural properties. The proof is omitted.

\begin{lemma}
\label{lem:fully-discrete-structure}
The CN scheme (\ref{equ:cn})-(\ref{equ:cn_mu}) preserves the discrete mass
\begin{equation}\label{equ:conser_mass}
\|\psi^{n+1}\|_h^2=\|\psi^n\|_h^2,\qquad n\ge0,
\end{equation}
and satisfies the discrete energy dissipation law
\begin{equation}\label{equ:Eh_identity}
E_h(\psi^{n+1})-E_h(\psi^n) = -2\gamma \tau \|D_t\psi^{n+\frac12}\|_h^2 \le 0.
\end{equation}
\end{lemma}

For the subsequent analysis, we introduce the following assumptions:

\noindent (A1)
Assume $\psi_0\in W^{1,\infty}(\Omega)\cap H_0^1(\Omega)$, and either $g\ge0$ or $g<0$ with $\|\psi_0\|_{L^2}^2< \frac{1}{|g|}$.

\noindent (A2)
For a given $T>0$, assume $V\in C^2(\bar\Omega;\mathbb R)$ and
the exact solution $\psi$ satisfies
\begin{equation*}
\psi\in L^\infty(0,T;W^{5,\infty}(\Omega)\cap H_0^1(\Omega))\cap W^{2,\infty}(0,T;W^{3,\infty}(\Omega))\cap W^{3,\infty}(0,T;W^{1,\infty}(\Omega)).
\end{equation*}
Under assumption (A1), $\psi^0=P_h\psi_0$ satisfies $\|\psi^0\|_{1,h}\lesssim1$ and $\|\psi^0\|_h^2=\|\psi_0\|_{L^2}^2+O(h)$. 

\begin{corollary}\label{cor:cn_bounds}
Under assumption (A1), let $\{\psi^n\}_{n\ge0}\subset X_h$ be a solution of the CN scheme \eqref{equ:cn}-\eqref{equ:cn_mu}.
Set $\varepsilon:=\frac18(1+\min\{g,0\}\|\psi_0\|_{L^2}^2)$
and $B_0:=E_h(\psi^0)+\frac{|\omega|^2R^2}{4\varepsilon}\|\psi^0\|_h^2$.
Then, for sufficiently small $h$ and all $n\ge0$, \begin{equation}\label{equ:cn_apriori}
\|\nabla_h^+\psi^n\|_h^2
\le\frac1{\varepsilon} \Big(E_h(\psi^n)+\frac{|\omega|^2R^2}{4\varepsilon}\|\psi^0\|_h^2\Big)
\le B_0/\varepsilon \lesssim1.
\end{equation}
Moreover, for sufficiently small $\tau$,
\begin{equation}\label{equ:psilowerbound2}
\|\psi^{n+\frac12}\|_h
\ge\|\psi^0\|_h-\frac12\sqrt{\frac{\tau B_0}{2\gamma}}
\ge\frac12\|\psi_0\|_{L^2}>0.
\end{equation}
\end{corollary}
\begin{proof}
By (A1) and $\psi^0=P_h\psi_0$, we have $\frac12-\varepsilon+\frac{\min\{g,0\}}2\|\psi^0\|_h^2 \ge\varepsilon>0$ for sufficiently small $h$,
and $B_0\lesssim1$ follows from \eqref{equ:Ahself} and \eqref{equ:nonine}.
Combining \eqref{equ:El}-\eqref{equ:Eh_identity}
yields \eqref{equ:cn_apriori}.
Moreover, \eqref{equ:Eh_identity} and \eqref{equ:cn_apriori}
imply $\|\psi^{n+1}-\psi^n\|_h^2\le\tau B_0/(2\gamma)$,
which, together with \eqref{equ:conser_mass},
the triangle inequality, $B_0\lesssim1$, and
$\|\psi^0\|_h^2=\|\psi_0\|_{L^2}^2+O(h)$,
gives \eqref{equ:psilowerbound2} for sufficiently small $h$ and $\tau$.
\end{proof}

To control differences of chemical potential, we establish the following estimates.
\begin{lemma}\label{lem:chemical_potential}
Let $u,v\in X_h\setminus\{0\}$ and $N_u,N_v\in X_h$ satisfy 
\begin{equation}\label{equ:assum}
\|u\|_{1,h}+\|v\|_{1,h}\lesssim 1, \ \ 
\|u\|_h, \|v\|_h\ge c, \ \ 
|\Re(N_u,u)_h|+|\Re(N_v,v)_h|\lesssim 1,
\end{equation}
where $c>0$ is independent of $h$. Define
\begin{equation*}
f_u:=\Re(A_hu+N_u,u)_h,\
f_v:=\Re(A_hv+N_v,v)_h,\ 
\mu_u:= \frac{f_u}{\|u\|_h^2},\  \mu_v:= \frac{f_v}{\|v\|_h^2}.
\end{equation*}
Then 
\begin{equation}\label{equ:mu_diff_H1}
\|\mu_u u-\mu_v v\|_h \lesssim \|u-v\|_{1,h}+\big|\Re(N_u,u)_h-\Re(N_v,v)_h\big|.
\end{equation}
Moreover, if $\|A_hu\|_h+\|A_hv\|_h\lesssim1$, then
\begin{equation}\label{equ:mu_diff_L2}
\|\mu_u u-\mu_v v\|_h \lesssim \|u-v\|_h+\big|\Re(N_u,u)_h-\Re(N_v,v)_h\big|.
\end{equation}
\end{lemma}

\begin{proof}
It follows from \eqref{equ:Ahself} and condition \eqref{equ:assum} that $|f_v|\lesssim 1$ and $|\mu_u|\lesssim 1$. Combining these bounds with  $\mu_u u-\mu_v v =\mu_u(u-v)+(\mu_u-\mu_v)v$ and the estimate
\begin{equation*}
\begin{aligned}
|\mu_u-\mu_v|
&\le \frac{|f_u-f_v|}{\|u\|_h^2}
+\frac{|f_v|\big|\|v\|_h^2-\|u\|_h^2\big|}
{\|u\|_h^2\|v\|_h^2}\\
&\lesssim |(A_h(u-v),u)_h|
+|(A_hv,u-v)_h|+\big|\Re(N_u,u)_h-\Re(N_v,v)_h\big|
+\|u-v\|_h\\
&\lesssim \|u-v\|_{1,h}
+\big|\Re(N_u,u)_h-\Re(N_v,v)_h\big|,
\end{aligned}
\end{equation*}
we arrive at \eqref{equ:mu_diff_H1}. Here, the third inequality in above estimate is derived from \eqref{equ:Ahself}.

Moreover, if $\|A_hu\|_h+\|A_hv\|_h\lesssim 1$, the self-adjointness of $A_h$ yields
\begin{equation*}
|(A_h(u-v),u)_h| +|(A_hv,u-v)_h|\le(\|A_hu\|_h+\|A_hv\|_h)\|u-v\|_h\lesssim\|u-v\|_h.    
\end{equation*}
Substituting this estimate into the estimate of $|\mu_u-\mu_v|$ leads to \eqref{equ:mu_diff_L2}.
\end{proof}

\begin{remark}[Long-time behavior]
For fixed $h$ and $\tau$, the CN solution with $\psi^0\ne0$ admits a subsequence $\{\psi^{n_k}\}$ converging to $\psi^*\in X_h$ such that
\begin{equation}\label{equ:disstationary}
A_h\psi^*+g|\psi^*|^2\psi^*=\mu_h(\psi^*)\psi^*.
\end{equation}
Indeed, mass conservation \eqref{equ:conser_mass} and the finite dimensionality of $X_h$ imply subsequential convergence and the boundedness of
$E_h$ from below. Hence, \eqref{equ:Eh_identity} ensures $\|\psi^{n+1}-\psi^n\|_h\to0$. Passing to the limit in \eqref{equ:cn}-\eqref{equ:cn_mu} yields \eqref{equ:disstationary}.
\end{remark}

\subsection{Uniqueness and Solvability}
\begin{theorem}\label{thm:exist_unique}
For any given $\psi^n\in X_h\setminus\{0\}$, the CN scheme \eqref{equ:cn}-\eqref{equ:cn_mu} admits at least one solution $\psi^{n+1}\in X_h$. Moreover, under assumption (A1), there exist constants $h_0$ and $\tau_0$ such that, for $0<h\le h_0$ and $0<\tau\le \tau_0$, the solution at each time step is unique.
\end{theorem}

\begin{proof}
We first prove the existence of solutions for the CN scheme (\ref{equ:cn})-(\ref{equ:cn_mu}).
For any given $\psi^{n} \in X_h$, we introduce the unknown $u:=\psi^{n+\frac{1}{2}} \in X_{h}$, and define the mapping $K^{n}: X_{h} \rightarrow X_{h}$ as
\begin{equation}\label{equ:Ku}
K^n(u):=(\mathrm{i} -\gamma)(u-\psi^{n})-\frac{\tau}{2}\big(A_h u+N_h(u)-\widetilde\mu_h(u) u\big),
\end{equation}
\begin{equation*}
\begin{aligned}
\mbox{with }
N_h(u)&:=g\frac{|2u-\psi^n|^2+|\psi^n|^2}{2}u, \quad
\widetilde\mu_h(u):=
\begin{cases}
\dfrac{\Re\big(A_hu+N_h(u),u\big)_h}{\|u\|_h^2},
& u\neq0,\\
0, & u=0.
\end{cases}
\end{aligned}
\end{equation*}
Clearly, $A_h$ and $N_h$ are continuous on $X_h$. Since $\|\widetilde\mu_h(u)u\|_h \le \|A_hu+N_h(u)\|_h\to0$ as $u\to0$, the mapping $K^n:X_h\to X_h$ is continuous. Taking the inner product of both sides of (\ref{equ:Ku}) with $u$ and taking the real part, it follows from the definition of $\widetilde\mu_h(u)$ that $\Re\big(A_{h} u+N_h(u)-\widetilde\mu_h(u) u, u\big)_{h}=0$. Therefore, 
\begin{equation*}
\Re\bigl(K^n(u),u\bigr)_h = -\gamma\|u\|_h^2-\Re\bigl((\mathrm{i}-\gamma)\psi^n,u\bigr)_h
\le 
-\gamma\|u\|_h^2+\sqrt{1+\gamma^2}\,\|\psi^n\|_h\|u\|_h .
\end{equation*}
Since $\gamma>0$, there exists $R_B>0$ sufficiently large such that
\begin{equation*}
\Re\bigl(K^n(u),u\bigr)_h<0,
\quad \forall\,u\in X_h,\ \|u\|_h=R_B.
\end{equation*}
Hence, by the Brouwer fixed-point lemma (see Lemma~3.3 in \cite{qiao2015error}), there exists $u^*\in X_h$ with $\|u^*\|_h\le R_B$ such that $K^n(u^*)=0$. Since $K^n(0)=-(\mathrm{i}-\gamma)\psi^n\neq0$, we have $u^*\neq0$. Therefore, $\psi^{n+1}=2u^*-\psi^n$ is a solution of the CN scheme \eqref{equ:cn}-\eqref{equ:cn_mu}.

Next, we prove uniqueness. Let $u^{n+1}$ and $v^{n+1}$ be two solutions corresponding to the same previous value $\psi^n$, and set $w=u^{n+1}-v^{n+1}$, $u^{n+\frac12}=(u^{n+1}+\psi^n)/2$, and $v^{n+\frac12}=(v^{n+1}+\psi^n)/2$. Subtracting the equation for $v^{n+1}$ from that for $u^{n+1}$, taking the inner products with $w$, and then taking the real parts, we obtain
\begin{align}\label{equ:uni_energy}
\frac{\gamma}{\tau}\|w\|_h^2 +\frac{1}{2}(A_hw,w)_h 
=
-\Re\bigl(N_u^{n+\frac12}-N_v^{n+\frac12}
-\mu_u u^{n+\frac12}+\mu_v v^{n+\frac12}, w\bigr)_h.
\end{align}
where $N_u^{n+\frac12}:=\mathcal N(u^{n+1},\psi^n)$, $N_v^{n+\frac12}:=\mathcal N(v^{n+1},\psi^n)$, and $\mu_u$ and $\mu_v$ are defined by \eqref{equ:cn_mu} with $\psi^{n+1}$ replaced by $u^{n+1}$ and $v^{n+1}$, respectively.

We now estimate the terms on the right-hand side of \eqref{equ:uni_energy}. 
For the nonlinear term, since $|N_u^{n+\frac12}-N_v^{n+\frac12}|
\lesssim (|u^{n+1}|^2+|v^{n+1}|^2+|\psi^n|^2)|w|$, using discrete
Hölder inequalities, together with
\eqref{equ:nonine} and \eqref{equ:cn_apriori}, yields
\begin{equation}\label{equ:uni_N}
|(N_u^{n+\frac12}-N_v^{n+\frac12},w)_h| \lesssim (|w|^4,1)_h^{1/2}
\lesssim \|w\|_h\|w\|_{1,h}.
\end{equation}
For the chemical-potential term, \eqref{equ:nonine}, \eqref{equ:cn_apriori}, and \eqref{equ:psilowerbound2} ensure that the conditions \eqref{equ:assum} are satisfied. Applying Lemma \ref{lem:chemical_potential}, together with the Cauchy--Schwarz
and discrete H\"older inequalities, yields
\begin{equation*}
|(\mu_u u^{n+\frac12}-\mu_v v^{n+\frac12},w)_h|
\lesssim \|w\|_h \big(\|w\|_{1,h}+(|w|^4,1)_h^{1/4}\big)
\lesssim \|w\|_h\|w\|_{1,h}.
\end{equation*}
Substituting this estimate and \eqref{equ:uni_N} into \eqref{equ:uni_energy}, and using \eqref{equ:El} with $\varepsilon=1/8$, gives
\begin{equation*}
\frac{\gamma}{\tau}\|w\|_h^2
+\frac{3}{16}\|\nabla_h^+w\|_h^2
\lesssim \|w\|_h\|w\|_{1,h}.
\end{equation*}
Applying Young's inequality further yields $\|w\|_h^2
\lesssim \tau\|w\|_h^2$. Choosing $\tau>0$ sufficiently small yields $\|w\|_h=0$, i.e. $u^{n+1}=v^{n+1}$.
\end{proof}

\subsection{Error estimate}

For the exact solution $\psi$, we set $\Psi^n:=P_h\psi(\cdot,t_n)$ and define the error function by $e^n:=\Psi^n-\psi^n\in X_h$, then $e^0=0$. We also set $\Psi^{n+\frac12}:=P_h\psi(\cdot,t_{n+\frac12})$, and $\hat{\Psi}^{n+\frac12}:=(\Psi^{n+1}+\Psi^n)/2$.
Then the local truncation error of the CN scheme (\ref{equ:cn})-(\ref{equ:cn_mu}) is given by
\begin{gather}
\eta^{n+\frac12} = (\mathrm{i}-\gamma)D_t\Psi^{n+\frac12}
-A_h\hat{\Psi}^{n+\frac12} -\hat{N}^{n+\frac12}
+\hat{\mu}_h^{n+\frac12}\hat{\Psi}^{n+\frac12},
\label{equ:eta}
\\
\hat{ N}^{n+\frac12}:=\mathcal N(\Psi^{n+1},\Psi^n),
\quad
\hat{\mu}_h^{n+\frac12} :=
 \frac{\Re\bigl( A_h\hat{\Psi}^{n+\frac12} +\hat{ N}^{n+\frac12},
\hat{\Psi}^{n+\frac12}\bigr)_{h}}{\|\hat{\Psi}^{n+\frac12}\|_h^2}.
\label{equ:real_mu_N}
\end{gather}

\begin{lemma}\label{lem:cnerror}
Under assumption (A2), for sufficiently small $h$ and $\tau$, $|\eta_{i,j}^{n+\frac12}|\lesssim h^2+\tau^2$ for $0\le n\le T/\tau-1$ and $(i,j)\in\mathcal G_h^\circ$.
\end{lemma}

\begin{proof}
Let $\psi_*:=\psi(\cdot,t_{n+\frac12})$. 
Subtracting the grid restriction of \eqref{equ:dissgp2} at $t=t_{n+\frac12}$
from \eqref{equ:eta}, the standard consistency estimates obtained by Taylor
expansions, as in \cite[Lemmas~3.3 and 4.3]{bao2013optimal} imply
\begin{equation}\label{equ:standard_CN_error}
\begin{aligned}
&\big|(\mathrm{i}-\gamma) \big(D_t\Psi_{i,j}^{n+\frac12} -(P_h\partial_t\psi(\cdot,t_{n+\frac12}))_{i,j}\big)\big|
+\big|A_h\hat{\Psi}_{i,j}^{n+\frac12}-(P_h\mathcal A\psi_*)_{i,j}\big|\\
&+\big|\hat N_{i,j}^{n+\frac12}-g|\Psi_{i,j}^{n+\frac12}|^2
\Psi_{i,j}^{n+\frac12}\big| \lesssim h^2+\tau^2.
\end{aligned}
\end{equation}

To estimate the chemical-potential term, let $f^{n+\frac12}=\langle\mathcal A\psi_*+g|\psi_*|^2\psi_*,\psi_*\rangle$ and $\hat f_h^{n+\frac12}
=\Re(A_h\hat\Psi^{n+\frac12}+\hat N^{n+\frac12},\hat\Psi^{n+\frac12})_h$.
It follows from \eqref{equ:massconserve}, $\|\hat\Psi^{n+\frac12}-\Psi^{n+\frac12}\|_h\lesssim\tau^2$, and the second-order quadrature estimate that, for sufficiently small $h$ and $\tau$,
\begin{equation}\label{equ:Psibound}
\|\hat\Psi^{n+\frac12}\|_h^2
\ge \frac12\|\psi(\cdot,0)\|_{L^2}^2>0.
\end{equation}
Moreover, assumption (A2) ensures the uniform
boundedness of $\hat\Psi^{n+\frac12}$,
$f^{n+\frac12}$, and $\mu(\psi_*)$.
Thus we obtain
\begin{equation*}
|\hat\mu_h^{n+\frac12}\hat\Psi_{i,j}^{n+\frac12}
\!-\!\mu(\psi_*)\Psi_{i,j}^{n+\frac12}|\lesssim
|\hat f_h^{n+\frac12}-f^{n+\frac12}|
\!+\!\big|\|\hat\Psi^{n+\frac12}\|_h^2
\!-\!\|\psi_*\|_{L^2}^2\big|+\tau^2
\lesssim h^2+\tau^2.
\end{equation*}
Here, the last inequality follows from
\eqref{equ:standard_CN_error},
$\|\hat\Psi^{n+\frac12}-\Psi^{n+\frac12}\|_\infty
\lesssim\tau^2$, and the second-order
quadrature error.
Combining this estimate with
\eqref{equ:standard_CN_error} completes the proof.
\end{proof}

\begin{theorem}\label{thm:global_error_cn}
Under assumptions (A1) and (A2), there exist constants $h_0,\tau_0>0$ such that, for $0<h\le h_0$ and $0<\tau\le\tau_0$, the following estimates hold:
\begin{equation*}
\|e^n\|_h \lesssim h^2+\tau^2,\quad \|\psi^n\|_{\infty}\le M_1 + 1, \quad 0\le n\le T/\tau,
\end{equation*}
where $M_1 = \max\limits_{0 \leq t \leq T} \|\psi(\cdot, t)\|_{L^\infty(\Omega)}$.
\end{theorem}

\begin{proof}
Let $\chi(\rho) \in C^{\infty}([0,\infty))$ be a smooth cut-off function \cite{bao2013optimal} satisfying
\begin{equation*}
\chi(\rho):=
\begin{cases}
1, & 0\le \rho \le 1,\\
\in [0,1], & 1\le \rho \le 2,\\
0, & \rho \ge 2.
\end{cases}
\end{equation*}
Set $\sigma_0=2 (1+M_1)^2$, and define $F_R(\rho) := \chi(\rho/\sigma_0)\rho$, $\rho \geq 0$. Furthermore, let $G_R(\rho) := \int_0^\rho F_R(s) \mathrm{d}s$ denote the antiderivative of $F_R$. Then $F_R(\rho)$ is globally Lipschitz continuous and $G_R\in C^\infty([0,\infty))$. Define $\Theta_R:\mathbb{C}\times\mathbb{C}\to\mathbb{R}$ by
\begin{equation*}
\Theta_R(u,v):=
\begin{cases}
\dfrac{G_R(|u|^2)-G_R(|v|^2)}{|u|^2-|v|^2}, & |u|^2\ne |v|^2,\\[1ex]
F_R(|u|^2), & |u|^2=|v|^2,
\end{cases}
\quad u,v\in\mathbb{C}.
\end{equation*}
Then the truncated cubic term and chemical potential are given by
\begin{equation*}
N_h^R(u,v)\! :=\! g \Theta_R(u,v) \hat{u},\ \ \mu_h^R(u,v)\!:= \!\frac{\Re\bigl(A_h\hat{u}+N_h^R(u,v),\hat{u}\bigr)_{h}}
{\|\hat{u}\|_h^2}, \ \  \text{with} \ \ \hat{u} \!=\! \frac{u + v}{2}.    
\end{equation*}
Incorporating $\phi^n\in X_h$, with the initial value chosen as $\phi^0=\psi^0$, we introduce the following auxiliary truncated CN scheme:
\begin{equation}\label{equ:phi_cn}
(\mathrm{i}-\gamma)D_t\phi^{n+\frac12}
= A_h\phi^{n+\frac12} + N_{h,R}^{n+\frac12} - \mu_{h,R}^{n+\frac12}\phi^{n+\frac12},
\end{equation}
where $N_{h,R}^{n+\frac12}=N_h^R(\phi^{n+1},\phi^n)$, $\mu_{h,R}^{n+\frac12}=\mu_h^R(\phi^{n+1},\phi^n)$.
The auxiliary scheme \eqref{equ:phi_cn} admits a solution at each time step by the same Brouwer fixed-point argument used for the CN scheme.
Substituting the exact solution into the auxiliary scheme \eqref{equ:phi_cn}, we obtain the local truncation error equation
\begin{equation}\label{equ:Psi_R}
\tilde{\eta}^{n+\frac{1}{2}}=(\mathrm{i}-\gamma)D_t\Psi^{n+\frac{1}{2}}-A_h\hat{\Psi}^{n+\frac{1}{2}}-N_{E,R}^{n+\frac12}+\mu_{E,R}^{n+\frac{1}{2}}\hat{\Psi}^{n+\frac{1}{2}},    
\end{equation}
where $N_{E,R}^{n+\frac12}=N_h^R(\Psi^{n+1},\Psi^n)$, $\mu_{E,R}^{n+\frac12}=\mu_h^R(\Psi^{n+1},\Psi^n)$. Since the cut-off is inactive at the exact solution, we obtain $|\tilde{\eta}_{i,j}^{n+\frac12}|
=|\eta_{i,j}^{n+\frac12}| \lesssim h^2+\tau^2$,  $(i,j)\in \mathcal{G}_{h}^{\circ}$. Define the error $\tilde{e}^n\in X_h$ by $\tilde{e}_{i,j}^n:=\psi(x_i,y_j,t_n)-\phi_{i,j}^n$, subtracting (\ref{equ:phi_cn}) from (\ref{equ:Psi_R}) yields
\begin{equation}\label{equ:globalerr}
(\mathrm{i}-\gamma)D_t\tilde{e}^{n+\frac{1}{2}} = A_h\tilde{e}^{n+\frac{1}{2}} \!+\!\bigl(N_{E,R}^{n+\frac12}\!-\!N_{h,R}^{n+\frac12}\bigr) \!-\! \bigl(\mu_{E,R}^{n+\frac{1}{2}}\hat{\Psi}^{n+\frac{1}{2}}
\!-\!\mu_{h,R}^{n+\frac{1}{2}}\phi^{n+\frac{1}{2}} \bigr)\! +\! \tilde{\eta}^{n+\frac{1}{2}}.
\end{equation}
Taking the inner product of \eqref{equ:globalerr} with $(\gamma-\mathrm{i})\tilde{e}^{n+\frac{1}{2}}$ and taking the real part gives
\begin{align}\label{equ:err_equ}
&\frac{\|\tilde{e}^{\,n+1}\|_h^2-\|\tilde{e}^{\,n}\|_h^2}{\tau} + c_{\gamma}\bigl(A_h\tilde{e}^{n+\frac{1}{2}},\tilde{e}^{n+\frac{1}{2}}\bigr)_{h} \\
&\qquad \lesssim \left|\Big(
\big(N_{E,R}^{n+\frac12}-N_{h,R}^{n+\frac12}\big) - \big(\mu_{E,R}^{n+\frac{1}{2}}\hat{\Psi}^{n+\frac{1}{2}}
-\mu_{h,R}^{n+\frac{1}{2}}\phi^{n+\frac{1}{2}} \big)
+\tilde{\eta}^{n+\frac{1}{2}}, \tilde{e}^{n+\frac{1}{2}} \Big)_h\right|,
\nonumber
\end{align}
where $c_{\gamma}=2\gamma/(1+\gamma^2)$. 
The global Lipschitz continuity of $N_h^R(u,v):\mathbb{C}^2\to\mathbb{C}$ with the Cauchy--Schwarz and Young inequalities implies
\begin{align}
\left|\Big(N_{E,R}^{n+\frac12}-N_{h,R}^{n+\frac12}+\tilde{\eta}^{n+\frac{1}{2}},\tilde{e}^{n+\frac{1}{2}}\Big)_h\right|
&\lesssim \|\tilde{e}^{n+1}\|_h^2+\|\tilde{e}^{n}\|_h^2+(h^2+\tau^2)^2.
\label{equ:N+eta_err}
\end{align}

To estimate the error arising from $\mu_h^R(u,v)$ in \eqref{equ:err_equ}, we define the truncated energy $E_h^R(u):= (A_hu,u)_{h}+g(G_R(|u|^2),1)_h$. The definition of $\mu_{h,R}^{n+\frac12}$ and $\Theta_R(u,v)(|u|^2-|v|^2)=G_R(|u|^2)-G_R(|v|^2)$ yield mass conservation and dissipation of $E_h^R$ for the auxiliary scheme \eqref{equ:phi_cn}. Since $0\le G_R(\rho)\le \rho^2/2$, the arguments of Corollary~\ref{cor:cn_bounds} give $\|\phi^n\|_{1,h}\lesssim 1$ and $\|\phi^{n+\frac12}\|_h \ge \frac12\|\psi_0\|_{L^2}$ for sufficiently small $h$ and $\tau$. Combining these estimates with \eqref{equ:Psibound} and the boundedness of $\Theta_R$ ensures \eqref{equ:assum}. Lemma~\ref{lem:chemical_potential}, the global Lipschitz continuity of $N_h^R$, Young's inequality, and \eqref{equ:El} then yield
\begin{align}\label{equ:mu_err}
\left|\Big(\mu_{E,R}^{n+\frac12}\hat{\Psi}^{n+\frac12}
-\mu_{h,R}^{n+\frac12}\phi^{n+\frac12},\tilde e^{n+\frac12}
\Big)_h\right|
&\le C\Big( \|\tilde e^{n+\frac12}\|_{1,h} + \|\tilde e^{n+1}\|_h+\|\tilde e^n\|_h \Big)\|\tilde e^{n+\frac12}\|_h \\ 
&\le \kappa \big(A_h\tilde e^{n+\frac12},\tilde e^{n+\frac12}\big)_h \!+\!
C_{\kappa}(\|\tilde e^{n+1}\|_h^2+\|\tilde e^n\|_h^2),\! \nonumber
\end{align}
with $C_{\kappa}>0$ independent of $h$, $\tau$ and $n$. Substituting \eqref{equ:N+eta_err}-\eqref{equ:mu_err} into \eqref{equ:err_equ} gives
\begin{equation}\label{equ:cnglobal}
\begin{aligned}
\frac{\|\tilde{e}^{n+1}\|_h^2-\|\tilde{e}^n\|_h^2}{\tau} \!+\! (c_{\gamma}-\kappa)\big(A_h\tilde e^{n+\frac12}, \tilde e^{n+\frac12}\big)_h \le C_{\kappa}\bigl(\|\tilde{e}^{n+1}\|_h^2 \!+\! \|\tilde{e}^n\|_h^2 \!+\! (h^2+\tau^2)^2\bigr).\!
\end{aligned}
\end{equation}
Choosing $\kappa=c_{\gamma}$ in \eqref{equ:cnglobal},  we deduce
\begin{equation*}
(1-C_{\gamma}\tau)\|\tilde{e}^{n+1}\|_h^2 \le (1+C_{\gamma}\tau)\|\tilde{e}^n\|_h^2 + C_{\gamma}\tau(h^2+\tau^2)^2.    
\end{equation*}
Applying the Gronwall inequality for sufficiently small $\tau$ yields $\|\tilde{e}^{n}\|_h \lesssim h^2+\tau^2$.

Furthermore, taking $\kappa=c_{\gamma}/2$ in \eqref{equ:cnglobal}, and using $\|\tilde{e}^{n}\|_h \lesssim h^2+\tau^2$  and \eqref{equ:El}, we obtain $\|\tilde e^{n+\frac12}\|_{1,h} \lesssim (h^2+\tau^2)/\sqrt{\tau}$. Moreover, for the equivalent form of (\ref{equ:globalerr}),
\begin{equation*}
A_h\tilde{e}^{n+\frac{1}{2}} = (\mathrm{i}-\gamma)D_t\tilde{e}^{n+\frac{1}{2}}  -\bigl(N_{E,R}^{n+\frac12}-N_{h,R}^{n+\frac12}\bigr) + \bigl(\mu_{E,R}^{n+\frac{1}{2}}\hat{\Psi}^{n+\frac{1}{2}}
-\mu_{h,R}^{n+\frac{1}{2}}\phi^{n+\frac{1}{2}} \bigr) - \tilde{\eta}^{n+\frac{1}{2}},
\end{equation*}
utilizing \eqref{equ:mu_diff_H1} and the discrete elliptic estimate $\|\Delta_h u\|_h\lesssim \|A_h u\|_h + \|u\|_h$, we deduce for $0 <\tau \le 1$, $\|\Delta_h \tilde{e}^{n+\frac{1}{2}}\|_h \lesssim \frac{h^2+\tau^2}{\tau}$. Applying Sobolev inequality yields
\begin{equation*}
\|\tilde{e}^{n+\frac{1}{2}}\|_{\infty} \lesssim \|\tilde{e}^{n+\frac{1}{2}}\|_{h}^{\frac{1} {2}} (\|\Delta_h\tilde{e}^{n+\frac{1}{2}}\|_h + \|\tilde{e}^{n+\frac{1}{2}}\|_h)^{\frac{1}{2}} \lesssim \frac{h^2+\tau^2}{\tau^{1/2}}.
\end{equation*}
Since $\tilde e^0=0$, using $\tilde{e}^{n+1} = 2\tilde{e}^{n+\frac{1}{2}} - \tilde{e}^{n}$ and summing recursively, we obtain
\begin{equation*}
\|\tilde{e}^{n+1}\|_{\infty} \le \sum_{k=0}^{n} \|2\tilde{e}^{k+\frac{1}{2}}\|_{\infty} \lesssim (n+1)\frac{h^2+\tau^2}{\tau^{1/2}} \lesssim T\frac{h^2+\tau^2}{\tau^{3/2}}, \quad 0 \le n \le \frac{T}{\tau}-1.
\end{equation*}
On the other hand, the 2D discrete inverse inequality yields $\|\tilde{e}^{n}\|_{\infty} \lesssim \frac{1}{h}\|\tilde{e}^{n}\|_h$. Combining these estimates gives $\|\tilde{e}^{n}\|_{\infty} \lesssim \min \{\frac{h^2+\tau^2}{\tau^{3/2}},\frac{h^2+\tau^2}{h}\}$. Hence, there exists sufficiently small $h_0>0$ and $\tau_0>0$ such that when $0<h\le h_0$ and $0<\tau\le \tau_0$, 
\begin{equation*}
\|\phi^n\|_{\infty}\le \|\Psi^n\|_{\infty} + \|\tilde{e}^{n}\|_{\infty} \le 1+M_1, \quad 0 \le n \le T/\tau.
\end{equation*}
By the definition of $F_R$, the cut-off is inactive along the auxiliary solution.
Hence $\phi^n$ satisfies the original CN scheme \eqref{equ:cn}-\eqref{equ:cn_mu}. Taking $\psi^n=\phi^n$, we obtain $e^n=\tilde e^n$.
\end{proof}

\begin{remark}
Compared with the classical CNFD analysis for the conservative rotating GPE \cite{bao2013optimal}, the proof of Theorem~\ref{thm:global_error_cn}
requires additional treatment of the solution-dependent chemical potential. First, the structure-preserving cut-off retains mass conservation and energy
dissipation, providing a uniform positive lower bound for the chemical-potential denominator.
More importantly, the chemical potential introduces an additional discrete $H^1$-error term in \eqref{equ:mu_err}. Testing the error equation with
$(\gamma-\mathrm{i})\tilde e^{n+\frac12}$ produces $c_{\gamma} (A_h\tilde{e}^{n+\frac{1}{2}},\tilde{e}^{n+\frac{1}{2}})_h$, which, together with \eqref{equ:El}, allows this contribution to be absorbed, closing the $L^2$-error estimate.
Finally, two complementary estimates for $\|\tilde e^n\|_\infty$, one based on discrete elliptic and Sobolev estimates and the other on the inverse inequality, yield $\|\tilde e^n\|_\infty\lesssim h+\tau^{1/2}$,
which allows us to remove the truncation without a mesh-ratio restriction.
\end{remark}

\section{Linearly implicit Crank--Nicolson scheme}\label{sec:linear_cn}
\subsection{Scheme formulation and implementation}
The CN scheme \eqref{equ:cn}-\eqref{equ:cn_mu} requires solving a nonlinear algebraic system at each time step, resulting in a considerable computational cost on fine spatial grids. To improve computational efficiency, we employ extrapolation for the nonlinear terms while retaining the implicit treatment of the linear operator. Since extrapolation generally destroys mass conservation, we introduce an auxiliary scalar correction. To this end, we rewrite the dGPE (\ref{equ:dissgp2}):
\begin{equation}\label{equ:dissNLS1}
(\mathrm{i}-\gamma) \partial_{t} \psi = \mathcal{A}\psi +g|\psi|^{2} \psi
-\big(\mu(\psi)+\tilde{\mu} (t)\big) \psi,
\end{equation}
where $\tilde{\mu}(t)\equiv0$ at the continuous level. The resulting linearly implicit CN (LICN) scheme to (\ref{equ:dissNLS1}) is given by
\begin{gather}
(\mathrm{i}-\gamma) D_t\psi^{n+\frac12}
=A_h \psi^{n+\frac{1}{2}}+ \mathcal{N}(\psi^{*, n+\frac{1}{2}})
-(\mu_h (\psi^{*, n+\frac{1}{2}}) + \tilde{\mu}^{*, n+\frac{1}{2}})
\psi^{*, n+\frac{1}{2}}, \label{equ:linear_cn1}
\end{gather}
where $\psi^{*, n+\frac{1}{2}}=\frac{3 \psi^{n}-\psi^{n-1}}{2}$. Here $\tilde{\mu}^{*,n+\frac12}\in\mathbb R$ is an auxiliary scalar correction determined by the discrete mass constraint:
\begin{equation}\label{equ:linear_cn2}
\|\psi^{n+1}\|_h^{2}=\|\psi^{n}\|_h^{2}.    
\end{equation}
Since the extrapolation $\psi^{*,n+\frac12}$ requires two previous time levels, we compute $\psi^1$ using the CN scheme \eqref{equ:cn}-\eqref{equ:cn_mu} and apply the LICN scheme for $n\ge1$.

Note that the extrapolated quantities depend only on previous time levels, \eqref{equ:linear_cn1} is a linear scheme for $\psi^{n+1}$, with the scalar correction $\tilde{\mu}^{*,n+\frac12}$ entering linearly through the right-hand side. By the superposition principle, we decompose the solution as
\begin{equation}\label{equ:decompo}
\psi^{n+1} =\psi_1^{n+1} -\tilde{\mu}^{*,n+\frac12}\psi_2^{n+1}.
\end{equation}
Substituting this ansatz into \eqref{equ:linear_cn1} leads to the two linear problems
\begin{gather}
M\psi_1^{n+1}
=(\frac{\mathrm{i}-\gamma}{\tau}I+\frac12 A_h)\psi^n
+\mathcal{N}(\psi^{*,n+\frac12})
-\mu_h(\psi^{*,n+\frac12})\psi^{*,n+\frac12},
\label{equ:lcn1}\\
M\psi_2^{n+1}
=\psi^{*,n+\frac12}.
\label{equ:lcn2}
\end{gather}
where $M = \frac{\mathrm{i} - \gamma}{\tau} I - \frac{1}{2} A_h$.
Hence $\psi_1^{n+1}$, $\psi_2^{n+1}\in X_h$ are uniquely determined by  (\ref{equ:lcn1}) and (\ref{equ:lcn2}), respectively.
Substituting \eqref{equ:decompo} into the mass constraint \eqref{equ:linear_cn2} yields a scalar quadratic equation $F_n(\tilde{\mu}^{*,n+\frac12})=0$, where
\begin{equation}\label{Fn_lambda}
F_n(\lambda) = \|\psi_1^{n+1} - \lambda \psi_2^{n+1}\|_h^2 - \|\psi^n\|_h^2 = a_n \lambda^2 + b_n \lambda + c_n,    
\end{equation}
with coefficients $a_n =\|\psi_2^{n+1}\|_h^2$, $b_n =-2\Re(\psi_1^{n+1},\psi_2^{n+1})_h$, and $c_n=\|\psi_1^{n+1}\|_h^2-\|\psi^n\|_h^2$. 
We select the root closest to zero, given by
\begin{equation}\label{equ:tildemu}
\tilde{\mu}^{*,n+\frac12}
=\frac{-2 \operatorname{sgn}(b_n)c_n}{|b_n| + \sqrt{b_n^2-4a_nc_n}}.
\end{equation}

\subsection{Solvability and error estimates}

We first establish two operator bounds related to $M$ used in the subsequent analysis. For $u\in X_h$ satisfying $Mu=f$, taking the imaginary part of $(Mu,u)_h=(f,u)_h$ and using the self-adjointness of $A_h$ yield $\|u\|_h \le \tau \|f\|_h$. Thus $M$ is nonsingular, and 
\begin{equation}\label{equ:Mni_f}
\|M^{-1}f\|_h \le \tau \|f\|_h, \quad f\in X_h.
\end{equation}
Moreover, the identity $\frac{\mathrm{i}-\gamma}{\tau}I+\frac{1}{2}A_h=2\frac{\mathrm{i}-\gamma}{\tau}I-M$, together with (\ref{equ:Mni_f}), gives
\begin{equation}\label{equ:Mni2}
\big\|M^{-1}(\frac{\mathrm{i}-\gamma}{\tau}I+\frac{1}{2}A_h)f\big\|_h \lesssim \|f\|_h, \quad f\in X_h.
\end{equation}

\begin{lemma}\label{lem:localerr_lcn}
Under assumption (A2), for sufficiently small $h$ and $\tau$, the local truncation error satisfies $|\eta_{i,j}^{n+\frac12}|\lesssim h^2+\tau^2$
for $1\le n\le T/\tau-1$ and $(i,j)\in\mathcal G_h^\circ$.
\end{lemma}

\begin{proof}
Set $\Psi^{*,n+\frac12}:=(3\Psi^n-\Psi^{n-1})/2$ and define the local truncation error
\begin{gather}
\eta^{n+\frac12} :=R^{n+\frac12}+\tilde{\mu}_e^{*,n+\frac12}
\Psi^{*,n+\frac12}, \label{equ:etaerror}\\
R^{n+\frac{1}{2}} = (\mathrm{i} - \gamma)D_t\Psi^{n+\frac12} - A_h \hat{\Psi}^{n+\frac{1}{2}} - \mathcal{N}(\Psi^{*,n+\frac{1}{2}}) + \mu_h(\Psi^{*,n+\frac{1}{2}})\Psi^{*,n+\frac{1}{2}}. \label{equ:R_n+12}
\end{gather}
Taylor expansions show that the nonlinear and chemical-potential terms in \eqref{equ:R_n+12} differ from their counterparts in \eqref{equ:eta}
by $\mathcal{O}(\tau^2)$. Hence, by Lemma~\ref{lem:cnerror}, we obtain $|R_{i,j}^{n+\frac12}|\lesssim h^2+\tau^2$.
To estimate $\tilde{\mu}_e^{*,n+\frac12}$,  we introduce
$\Phi_1^{n+1},\Phi_2^{n+1}\in X_h$ satisfying
\begin{gather}
M\Phi_1^{n+1}
=(\frac{\mathrm{i}-\gamma}{\tau}I+\frac12A_h)\Psi^n
+\mathcal{N}(\Psi^{*,n+\frac12})
-\mu_h(\Psi^{*,n+\frac12})\Psi^{*,n+\frac12},
\label{equ:MPhi1}\\
M\Phi_2^{n+1}=\Psi^{*,n+\frac12}.
\label{equ:MPhi2}
\end{gather}
The corresponding mass constraint gives the quadratic
equation $\hat{F}_n(\lambda)=0$, where $\hat{F}_n(\lambda)=\|\Phi_1^{n+1}-\lambda\Phi_2^{n+1}\|_h^2-\|\Psi^n\|_h^2 =\hat{a}_n\lambda^2+\hat{b}_n\lambda+\hat{c}_n$, with $\hat{a}_n=\|\Phi_2^{n+1}\|_h^2$, $\hat{b}_n=-2\Re(\Phi_1^{n+1},\Phi_2^{n+1})_h$,
and $\hat{c}_n=\|\Phi_1^{n+1}\|_h^2-\|\Psi^n\|_h^2$. We select $\tilde{\mu}_e^{*,n+\frac12}$ according to \eqref{equ:tildemu}.
Combining \eqref{equ:Mni_f}, \eqref{equ:R_n+12}, and \eqref{equ:MPhi1} yields
\begin{equation}\label{equ:Phi0_error}
\|\Phi_1^{n+1}-\Psi^{n+1}\|_h
\le\tau\|R^{n+\frac12}\|_h
\lesssim\tau^3+\tau h^2.
\end{equation}
Applying the second-order quadrature estimate to $|\psi(\cdot,t_{n+1})|^2-|\psi(\cdot,t_n)|^2$ and using \eqref{equ:massconserve}, we obtain $\big|\|\Psi^{n+1}\|_h^2-\|\Psi^n\|_h^2\big| \lesssim\tau h^2$.
Together with \eqref{equ:Phi0_error}, this gives
\begin{equation*}
|\hat{c}_n| \lesssim\|\Phi_1^{n+1}-\Psi^{n+1}\|_h
+\big|\|\Psi^{n+1}\|_h^2-\|\Psi^n\|_h^2\big|
\lesssim\tau^3+\tau h^2.    
\end{equation*}

It follows from \eqref{equ:MPhi2} that $\Phi_2^{n+1}-\frac{\tau}{\mathrm{i}-\gamma}\Psi^{*,n+\frac12} =\frac{\tau}{2(\mathrm{i}-\gamma)}M^{-1}A_h\Psi^{*,n+\frac12}$. Hence, \eqref{equ:Mni_f} and the bound $\|A_h\Psi^{*,n+\frac12}\|_h\lesssim1$ obtained by Taylor expansions and assumption (A2) yield $\|\Phi_2^{n+1}-\frac{\tau}{\mathrm{i}-\gamma}
\Psi^{*,n+\frac12}\|_h\lesssim\tau^2$.
Together with \eqref{equ:Phi0_error}, we obtain
\begin{align*}
\hat{b}_n &=-2\tau\Re\bigl(\Psi^{n+1},
(\mathrm{i}-\gamma)^{-1}\Psi^{*,n+\frac12}
\bigr)_h+\mathcal{O}(\tau^2+\tau^2h^2)
\\
&=\frac{2\gamma}{1+\gamma^2}\tau\|\psi_0\|_{L^2}^2
+\mathcal{O}(\tau^2+\tau h^2).
\end{align*}
The second equality follows from $\Psi^{*,n+\frac{1}{2}} = \Psi^{n+\frac{1}{2}} + \mathcal{O}(\tau^2)$, $\Psi^{n+1} = \Psi^{n+\frac{1}{2}} + \mathcal{O}(\tau)$, and $\|\Psi^{n+\frac{1}{2}}\|_h^2 = \|\psi_0\|_{L^2}^2 + \mathcal{O}(h^2)$. Since the initial data is nontrivial, there exists $c>0$ such that $\hat{b}_n \geq c \tau$ for sufficiently small $h$ and $\tau$.

The above estimates imply $0 \leq \hat{a}_n \leq C\tau^2$, $\hat{b}_n \geq c\tau$, and $|\hat{c}_n| \leq C(\tau^3 + \tau h^2)$, then we have $\hat{b}_n^2-4\hat{a}_n \hat{c}_n \ge c^2\tau^2-C\tau^3(h^2+\tau^2)>0$ for sufficiently small $h$ and $\tau$. Hence, the root $\tilde{\mu}_e^{*,n+\frac12}$
selected by \eqref{equ:tildemu} is well defined and satisfies $|\tilde{\mu}_e^{*,n+\frac12}|\le\frac{2|\hat{c}_n|}{|\hat{b}_n|}\lesssim h^2+\tau^2$. Combining this with \eqref{equ:R_n+12} completes the proof.
\end{proof}

\begin{theorem}\label{thm:global_error_lcn}
Under assumptions (A1) and (A2), let $\psi^1$ be computed by the CN scheme
\eqref{equ:cn}-\eqref{equ:cn_mu}. Then there exist constants $h_0,\tau_0,c>0$
such that, for $0<h\le h_0$ and $0<\tau\le\min\{\tau_0,ch\}$, the LICN scheme
\eqref{equ:linear_cn1}-\eqref{equ:linear_cn2} with the root selection
\eqref{equ:tildemu} is uniquely solvable.
Moreover, $|\tilde{\mu}^{*,n+\frac12}|\lesssim h^2+\tau^2$
for $1\le n\le T/\tau-1$, and
\begin{equation}\label{equ:globalerr_lcn}
\|e^n\|_h\lesssim h^2+\tau^2,\quad
\|\psi^n\|_\infty\le M_1+1,
\qquad 1\le n\le T/\tau.
\end{equation}
\end{theorem}

\begin{proof}
We proceed by induction. By \cref{thm:global_error_cn}, $\|e^1\|_h\lesssim h^2+\tau^2$ and $\|\psi^1\|_\infty\le M_1+1$. 
Suppose that the assertion holds for $1\le k\le n\le T/\tau-1$, i.e., there exists a constant $K>0$, independent of $h$, $\tau$, and $n$, such that 
\begin{equation}\label{equ:induction}
\|e^k\|_h\le K(h^2+\tau^2),\quad
\|\psi^k\|_\infty\le M_1+1.
\end{equation}
Let $e^{*,n+\frac12}=(3e^n-e^{n-1})/2$. We first prove that $F_n(\lambda)=0$ has a unique root near zero.
For $a_n$, it follows from \eqref{equ:linear_cn2}, \eqref{equ:lcn2}, and
\eqref{equ:Mni_f} that $0\le a_n\lesssim\tau^2$.
For $b_n$, Assumption (A2), the discrete inverse inequality, and \eqref{equ:induction} imply $\|A_h \psi^n\|_h+\|A_h \psi^{*,n+\frac12}\|_h\le C(K)$ for $\tau \lesssim h$. Using this bound, \eqref{equ:lcn2}, and \eqref{equ:Mni_f}, we obtain
\begin{equation}\label{equ:psi2}  
\|\psi_2^{n+1} -  \frac{\tau}{\mathrm{i}-\gamma}\psi^{*,n+\frac12}\|_h \lesssim \tau^2,
\end{equation}
Moreover, for sufficiently small $h$, \eqref{equ:linear_cn2} gives
\begin{equation}\label{equ:psi*lowerbound_lcn}
\|\psi^{*,n+\frac12}\|_h \ge \frac{3\|\psi^n\|_h-\|\psi^{n-1}\|_h}{2}
=\|\psi^0\|_h\gtrsim1.
\end{equation}
The discrete $L^{\infty}$ bounds in \eqref{equ:induction} then give $|\mu_h(\psi^{*,n+\frac12})|\le C(K)$. Applying \eqref{equ:Mni_f} to the increment form of \eqref{equ:lcn1} yields $\|\psi_1^{n+1}-\psi^n\|_h\le C(K)\tau$. Combining this with 
\begin{equation}\label{equ:l2en-1}
\|\psi^n - \psi^{n-1}\|_h \le \|\Psi^n - \Psi^{n-1}\|_h + \|e^n\|_h + \|e^{n-1}\|_h,
\end{equation}
gives $\|\psi_1^{n+1}-\psi^{*,n+\frac12}\|_h \le C(K)(\tau+h^2+\tau^2)$. This estimate, together with \eqref{equ:psi2}, yields $b_n\ge c\tau$ for sufficiently small $h$ and $\tau$.
For $c_n$, \eqref{equ:induction} implies
\begin{equation}\label{equ:non_err_lcn}
\|\mathcal{N}(\Psi^{*,n+\frac12})-\mathcal{N}(\psi^{*,n+\frac12})\|_h\lesssim \|e^n\|_h+\|e^{n-1}\|_h.
\end{equation}
Moreover, assumption (A2), \eqref{equ:induction}, \eqref{equ:psi*lowerbound_lcn}, and the discrete inverse inequality ensure that \eqref{equ:assum} holds and $\|A_h\Psi^{*,n+\frac12}\|_h+
\|A_h\psi^{*,n+\frac12}\|_h\lesssim1$ for $\tau\lesssim h$. Applying Lemma \ref{lem:chemical_potential} and using the discrete $L^\infty$ bound in \eqref{equ:induction}, we obtain
\begin{equation}\label{equ:mu_err_lcn}
\|\mu_h(\Psi^{*,n+\frac12})\Psi^{*,n+\frac12}
-\mu_h(\psi^{*,n+\frac12})\psi^{*,n+\frac12}\|_h
\le C(K)(\|e^n\|_h+\|e^{n-1}\|_h).
\end{equation}
Subtracting \eqref{equ:lcn1} from \eqref{equ:MPhi1}, and using \eqref{equ:Mni_f}, \eqref{equ:Mni2}, \eqref{equ:induction}, \eqref{equ:non_err_lcn}, and \eqref{equ:mu_err_lcn}, we obtain $\|\Phi_1^{n+1}- \psi_1^{n+1}\|_h \le C(K)(\tau^2 + h^2)$. 
Combining this with \eqref{equ:Phi0_error} yields $\|\Psi^{n+1} - \psi_1^{n+1}\|_h \le C(K) (\tau^2 + h^2)$. Thus
\begin{equation}\label{equ:mid1}
\begin{aligned}
\big\|\frac{\psi_1^{n+1}+\psi^n}{2}
-\psi^{*,n+\frac12}\big\|_h
&\leq
\big\|\hat{\Psi}^{n+\frac12}
-\Psi^{*,n+\frac12}\big\|_h +\frac12\|\psi_1^{n+1}-\Psi^{n+1}\|_h
\\
&\quad
+\frac12\|e^n\|_h +\|e^{*,n+\frac12}\|_h
\le C(K) (h^2+\tau^2).
\end{aligned}
\end{equation}
Rewriting \eqref{equ:lcn1} in increment form and using \eqref{equ:dismu} and the self-adjoint property of $A_h$ in \eqref{equ:Ahself}, we obtain
\begin{equation*}
\begin{aligned}
|c_n| &= |2\Re \big(\psi_1^{n+1}-\psi^{n},\frac{\psi_1^{n+1}+\psi^{n}}{2}\big)_h|\\
      & \lesssim \tau \Big[\big\|A_h \psi^{*,n+\frac12} + \mathcal{N}(\psi^{*,n+\frac12}) - \mu_h(\psi^{*,n+\frac12})\psi^{*,n+\frac12}\big\|_h \Big\|\frac{\psi_1^{n+1}+\psi^{n}}{2} - \psi^{*,n+\frac12}\Big\|_h \\
      &\quad \quad + \|A_h\psi^{*,n+\frac12}\|_h \Big\| \frac{\psi_1^{n+1}+\psi^{n}}{2} - \psi^{*,n+\frac12}\Big\|_h \\
      &\quad \quad +\big\| A_h(\frac{\psi_1^{n+1}+\psi^{n}}{2} - \psi^{*,n+\frac12})\big\|_h \Big\|\frac{\psi_1^{n+1}+\psi^{n}}{2} - \psi^{*,n+\frac12}\Big\|_h\Big].
\end{aligned}
\end{equation*}
It follows from (\ref{equ:induction}), (\ref{equ:psi*lowerbound_lcn}), (\ref{equ:mid1}), and the discrete inverse inequality that $|c_n| \lesssim \tau(h^2+\tau^2)$ for $\tau \lesssim h$.
The above coefficient estimates ensure that $b_n^2-4a_nc_n>0$ for sufficiently small $h$ and $\tau$. The root selected by \eqref{equ:tildemu} is well defined
and satisfies $|\tilde{\mu}^{*,n+\frac12}| \lesssim h^2+\tau^2$. Hence, $\psi^{n+1}$ is uniquely determined by \eqref{equ:decompo}.

Combining the preceding estimates with  \eqref{equ:decompo} gives
\begin{equation}\label{equ:lcnerr_K}
\|e^{n+1}\|_h \le \|\Psi^{n+1}-\psi_1^{n+1}\|_h +|\tilde\mu^{*,n+\frac12}|\|\psi_2^{n+1}\|_h\le C(K)(h^2+\tau^2).   
\end{equation}
By the discrete inverse inequalities, we derive that for $\tau\lesssim h$, $\|e^{n+\frac{1}{2}}\|_{1,h}+\|e^{n+1}\|_\infty\le C(K)h$. Choosing $h$ sufficiently small such that $C(K)h\le 1$, we further obtain $\|\psi^{n+\frac12}\|_{1,h}\lesssim 1$ and $\|\psi^{n+1}\|_\infty\le M_1+1$. To derive an error estimate with constants independent of $K$, we subtract \eqref{equ:linear_cn1} from \eqref{equ:R_n+12} to obtain
\begin{equation}\label{equ:globalerr_lcn2}
\begin{aligned}
(\mathrm{i}-\gamma)D_t e^{n+\frac12}
&= A_h e^{n+\frac12} + \mathcal{N}(\Psi^{*,n+\frac12})
 - \mathcal{N}(\psi^{*,n+\frac12}) - \mu_h(\Psi^{*,n+\frac12})e^{*,n+\frac12} \\
&\quad
+ \big(\mu_h(\psi^{*,n+\frac12}) + \tilde{\mu}^{*,n+\frac12} - \mu_h(\Psi^{*,n+\frac12}) \big)\psi^{*,n+\frac12} + R^{n+\frac12}.
\end{aligned}
\end{equation}
By the Taylor expansion, \eqref{equ:induction} and \eqref{equ:lcnerr_K}, we obtain $\|\psi^{*,n+\frac12}-\psi^{n+\frac12}\|_h\le C(K)(h^2+\tau^2)$, combining this with \eqref{equ:psi*lowerbound_lcn}, we arrive at, for sufficiently small $h$ and $\tau$,
\begin{equation}\label{equ:lcn_multiplier_denominator}
\Re\bigl(\psi^{*,n+\frac12},
(\gamma-\mathrm{i})\psi^{n+\frac12}\bigr)_h
\ge\frac{\gamma}{2}\|\psi^0\|_h^2\gtrsim1.
\end{equation}
Thus taking the real part of the inner product of \eqref{equ:globalerr_lcn2} with
$(\gamma-\mathrm{i})\psi^{n+\frac12}$, using \eqref{equ:Ahself} and the local
Lipschitz continuity of $\mathcal N$, we obtain
\begin{equation}\label{equ:tildemu_err_lcn}
\begin{aligned}
\bigl|\mu_h(\psi^{*,n+\frac12})
+\tilde\mu^{*,n+\frac12}
-\mu_h(\Psi^{*,n+\frac12})\bigr|
&\lesssim
\big|\Re(D_te^{n+\frac12},\psi^{n+\frac12})_h\big|+
\|e^{n+\frac12}\|_{1,h}\|\psi^{n+\frac12}\|_{1,h}\\
&\quad{}+\bigl(\|e^{*,n+\frac12}\|_h+h^2+\tau^2\bigr)
 \|\psi^{n+\frac12}\|_h\\
&\lesssim
\|e^{n+\frac12}\|_{1,h}+\|e^{*,n+\frac12}\|_h+h^2+\tau^2.
\end{aligned}
\end{equation}
Here, the second inequality follows from
\begin{equation*}
\big|\Re(D_te^{n+\frac12},\psi^{n+\frac12})_h\big|=\left|\frac{\|\Psi^{n+1}\|_h^2-\|\Psi^n\|_h^2}{2\tau}-\Re(D_t\Psi^{n+\frac12},e^{n+\frac12})_h\right|
\lesssim h^2+\|e^{n+\frac12}\|_h.
\end{equation*}
Taking the real part of the discrete inner product of (\ref{equ:globalerr_lcn2}) with $(\mathrm{i}-\gamma)e^{n+\frac12}$, and using \eqref{equ:tildemu_err_lcn}, yields
\begin{equation*}
\|e^{n+1}\|_h^2 \!- \!\|e^n\|_h^2\!+\!c_{\gamma}\tau(A_he^{n+\frac12},e^{n+\frac12})_h
\lesssim\tau\big(\|e^{n+\frac12}\|_{1,h}\!+\!\|e^{*,n+\frac12}\|_h\!+\!h^2+\tau^2\big)
\|e^{n+\frac12}\|_h.    
\end{equation*}
The discrete G\aa rding inequality \eqref{equ:El} and Young's inequality then give
\begin{equation*}
\|e^{n+1}\|_h^2-\|e^n\|_h^2 \le C\tau\big(\|e^{n+1}\|_h^2+\|e^n\|_h^2+\|e^{n-1}\|_h^2+(h^2+\tau^2)^2\big),    
\end{equation*}
where $C$ is independent of $K$.
For sufficiently small $\tau$ satisfying $C\tau<1/2$, this implies
\begin{equation*}
\|e^{n+1}\|_h^2 \le (1+C\tau)\|e^n\|_h^2 +C\tau\|e^{n-1}\|_h^2 + C\tau(h^2+\tau^2)^2.
\end{equation*}
Define $A_n=\max\limits_{0\le j\le n} \|e^j\|_h^2$. The preceding estimate implies $A_{n+1}\le(1+C\tau)A_n+C\tau(h^2+\tau^2)^2$. Taking $C$ sufficiently large so that $A_1\le C(h^2+\tau^2)^2$, the discrete Gronwall inequality yields $\max\limits_{0\le k\le n+1}\|e^k\|_h \le {(C+1)^{1/2}}e^{CT/2}(h^2+\tau^2)$. Fixing $K\ge {(C+1)^{1/2}}e^{CT/2}$ and then choosing $h_0$ and $\tau_0$ sufficiently small closes the induction.
\end{proof}

\subsection{Discrete energy dissipation estimate}

Unlike the CN scheme, the LICN scheme does not satisfy an exact discrete energy dissipation law (\ref{equ:Eh_identity}) because of the extrapolation and the auxiliary correction. The following theorem estimates the residual in the discrete energy dissipation law.

\begin{theorem}\label{thm:energy_diss_lcn}
Under conditions of Theorem~\ref{thm:global_error_lcn}, the LICN scheme satisfies
\begin{equation}\label{equ:licnenerlaw}
\big|E_h(\psi^{n+1})-E_h(\psi^n)+2\gamma\tau\|D_t\psi^{n+\frac12}\|_h^2\big|
\lesssim \tau(h^2+\tau^2)\|D_t\psi^{n+\frac12}\|_h.
\end{equation}
\end{theorem}
\begin{proof}
Taking the real part of the discrete inner product
of \eqref{equ:linear_cn1} with $d^n=\psi^{n+1}-\psi^n$ yields
$E_h(\psi^{n+1})-E_h(\psi^n)=-2\gamma\tau\|D_t\psi^{n+\frac12}\|_h^2
+\mathcal R^{n+\frac12}$ with 
\begin{equation*}
\mathcal{R}^{n+\frac{1}{2}} = 2\Re(N^{n+\frac{1}{2}} - \mathcal{N}(\psi^{*, n+\frac{1}{2}}), d^n)_h + 2(\mu_h (\psi^{*, n+\frac{1}{2}}) + \tilde{\mu}^{*, n+\frac{1}{2}})\Re(\psi^{*,n+\frac{1}{2}} - \psi^{n+\frac{1}{2}}\!, d^n)_h.    
\end{equation*}
Under assumption (A2) and \eqref{equ:globalerr_lcn}, a decomposition similar to (\ref{equ:l2en-1}) yields $\|\psi^{*,n+\frac12} - \psi^{n+\frac12}\|_h \lesssim  h^2+\tau^2$. The $L^\infty$ bound in \eqref{equ:globalerr_lcn} and the local Lipschitz continuity of $\mathcal{N}$ imply $\|\mathcal{N}(\psi^{*,n+\frac12}) - \mathcal{N}(\psi^{n+\frac12})\|_h \lesssim h^2+\tau^2$. Moreover, it follows from assumption (A2), Theorem \ref{thm:global_error_lcn}, and the discrete Hölder inequality that, for $\tau \lesssim h$,
\begin{equation*}
\begin{aligned}
\big\||\psi^{n+1}-\psi^n|^2\big\|_h
&\lesssim \|\Psi^{n+1}-\Psi^n\|_\infty^2
+\||e^{n+1}|^2\|_h
+\||e^n|^2\|_h\lesssim h^2+\tau^2.
\end{aligned}
\end{equation*}
Combining this estimate with $N^{n+\frac12}-\mathcal{N}(\psi^{n+\frac12})=\frac{g}{4}|\psi^{n+1}-\psi^n|^2\psi^{n+\frac12}$
yields $\|N^{n+\frac12}-\mathcal{N}(\psi^{n+\frac12})\|_h
\lesssim h^2+\tau^2$. Then $\|N^{n+\frac12} - \mathcal{N}(\psi^{*,n+\frac12})\|_h \lesssim h^2+\tau^2$.

Regarding the boundedness of $\mu_h (\psi^{*, n+\frac{1}{2}}) + \tilde{\mu}^{*, n+\frac{1}{2}}$, the estimate \eqref{equ:globalerr_lcn} and the inverse inequality imply $\|\nabla_{h}^{+} e^{*, n+\frac{1}{2}} \|_h \lesssim h$ for $\tau \lesssim h$. Combining this with the regularity of $\psi$ yields $\|\psi^{*, n+\frac{1}{2}}\|_h \lesssim 1$ and $\|\nabla_{h}^{+}\psi^{*, n+\frac{1}{2}}\|_h \lesssim 1$. Hence, by \eqref{equ:dismu}, Lemma~\ref{lem:discrete-estimates}, and the lower bound \eqref{equ:psi*lowerbound_lcn}, we obtain $|\mu_h (\psi^{*, n+\frac{1}{2}})| \lesssim 1$.
Together with $|\tilde{\mu}^{*,n+\frac12}| \lesssim  h^2+\tau^2$ from Theorem \ref{thm:global_error_lcn}, this yields $|\mu_h (\psi^{*, n+\frac{1}{2}}) + \tilde{\mu}^{*, n+\frac{1}{2}}| \lesssim 1$.

Combining the above estimates yields $|\mathcal{R}^{n+\frac{1}{2}}| \lesssim \tau(h^2 + \tau^2)\|D_t \psi^{n+\frac{1}{2}}\|_h$.
\end{proof}

\begin{remark}
The preceding results extend to $3\mathrm{D}$ for $g\geq 0$
under the regularity assumptions, with minor
modifications of the dimension-dependent inequalities.
The long-time analysis carries over by using the compact
embedding $H^1(\Omega)\Subset L^4(\Omega)$ and the uniform
$H^2$ bound for $\{\psi^{n+\frac12}\}_{n\geq n_0}$.
With the corresponding discrete Sobolev and inverse
inequalities, the optimal error estimates remain valid
without a mesh-ratio restriction for the CN scheme and
under $\tau\lesssim h$ for the LICN scheme.
\end{remark}

\section{Numerical Experiments}
\label{sec:experiments}

In this section, we first examine the temporal convergence rates and compare the computational efficiency of the CN and LICN schemes. Then we investigate the structure preserving properties of these schemes over long-time simulations. Furthermore, we apply the LICN
scheme to investigate vortex-lattice formation and fast-rotation
dynamics. In all experiments, we consider the trapping potential
\begin{equation}\label{equ:V}
V(\mathbf{x}) =
\frac{1}{2}\big[(1+\epsilon_x)x^2+(1+\epsilon_y)y^2\big]
+ \frac{k}{4}(x^2+y^2)^2,
\end{equation}
where $k\geq 0$ controls the strength of the quartic term.
The case $k=0$ corresponds to a harmonic trap, while for $k>0$
the quartic term dominates the centrifugal contribution at large
radii, thereby maintaining confinement under fast rotation.

\begin{example}\label{ex:2D_con}
Consider the 2D dGPE with the trapping potential
\eqref{equ:V}, where $k=0$, $\epsilon_x=\epsilon_y=0.03$,
and $g=50$. The initial condition is given by $\psi(\mathbf{x}, 0) = \frac{2}{\sqrt{\pi}}(x + iy)e^{-(x^2 + y^2)}$ in $\Omega = [-8, 8]^2$ on a uniform mesh with $N_x=N_y=128$.
\end{example}

To examine the temporal convergence, we set $T=0.5$, $\omega=0.9$, and $\gamma=0.25$ and use time step sizes $\tau=2^{-\ell}$ with $\ell=6,7,\dots,10$.  The reference solution is computed using the CN scheme \eqref{equ:cn}-\eqref{equ:cn_mu} with $\tau=10^{-4}$. Tab. \ref{tab:cnomega0.9} shows that both schemes achieve second-order temporal convergence. Although the CN scheme yields smaller errors,
the LICN scheme requires substantially less CPU time. Tab. \ref{tab:spatial_convergence} further shows second-order spatial convergence of the CN and LICN scheme with $\tau=2^{-7}$, where the spatial errors are measured by $\|\psi_h-\psi_{h/2}\|_h$.

\begin{table}[htbp]
\centering
\footnotesize
\renewcommand{\arraystretch}{1.1}

\begin{minipage}[t]{0.58\textwidth}
\centering
\caption{Temporal convergence and CPU times.}
\label{tab:cnomega0.9}
\vspace{-5pt}
\setlength{\tabcolsep}{3pt}
\begin{tabular}{@{}ccccccc@{}}
\toprule
\multirow{2}{*}{$\tau$}
& \multicolumn{3}{c}{CN}
& \multicolumn{3}{c}{LICN} \\[-1pt]
\cmidrule(lr){2-4}
\cmidrule(lr){5-7}
& $L^2$ Error & Order & CPU
& $L^2$ Error & Order & CPU \\
\midrule
$2^{-6}$  & 9.239e-4 & --   & 13.44
          & 5.066e-3 & --   & 0.83 \\
$2^{-7}$  & 2.291e-4 & 2.01 & 27.01
          & 1.340e-3 & 1.92 & 0.78 \\
$2^{-8}$  & 5.712e-5 & 2.00 & 54.37
          & 3.435e-4 & 1.96 & 1.08 \\
$2^{-9}$  & 1.424e-5 & 2.00 & 112.73
          & 8.685e-5 & 1.98 & 1.67 \\
$2^{-10}$ & 3.533e-6 & 2.01 & 252.66
          & 2.182e-5 & 1.99 & 2.99 \\
\bottomrule
\end{tabular}
\end{minipage}%
\hspace{0.01\textwidth}%
\begin{minipage}[t]{0.41\textwidth}
\centering
\caption{Spatial convergence.}
\label{tab:spatial_convergence}
\vspace{-5pt}
\setlength{\tabcolsep}{3pt}
\begin{tabular}{@{}ccccc@{}}
\toprule
\multirow{2}{*}{$h$}
& \multicolumn{2}{c}{CN}
& \multicolumn{2}{c}{LICN} \\[-1pt]
\cmidrule(lr){2-3}
\cmidrule(lr){4-5}
& $L^2$ Error & Order
& $L^2$ Error & Order \\
\midrule
$2^{-1}$ & 1.354e-1 & --
         & 1.352e-1 & --   \\
$2^{-2}$ & 3.403e-2 & 1.99
         & 3.399e-2 & 1.99 \\
$2^{-3}$ & 8.166e-3 & 2.06
         & 8.162e-3 & 2.06 \\
$2^{-4}$ & 2.014e-3 & 2.02
         & 2.014e-3 & 2.02 \\
$2^{-5}$ & 5.019e-4 & 2.00
         & 5.017e-4 & 2.00 \\
\bottomrule
\end{tabular}
\end{minipage}
\end{table}

\begin{figure}[htbp]
\centering
  \begin{minipage}[b]{0.26\textwidth}
    \centering
    \includegraphics[width=\linewidth,height=3.0cm]{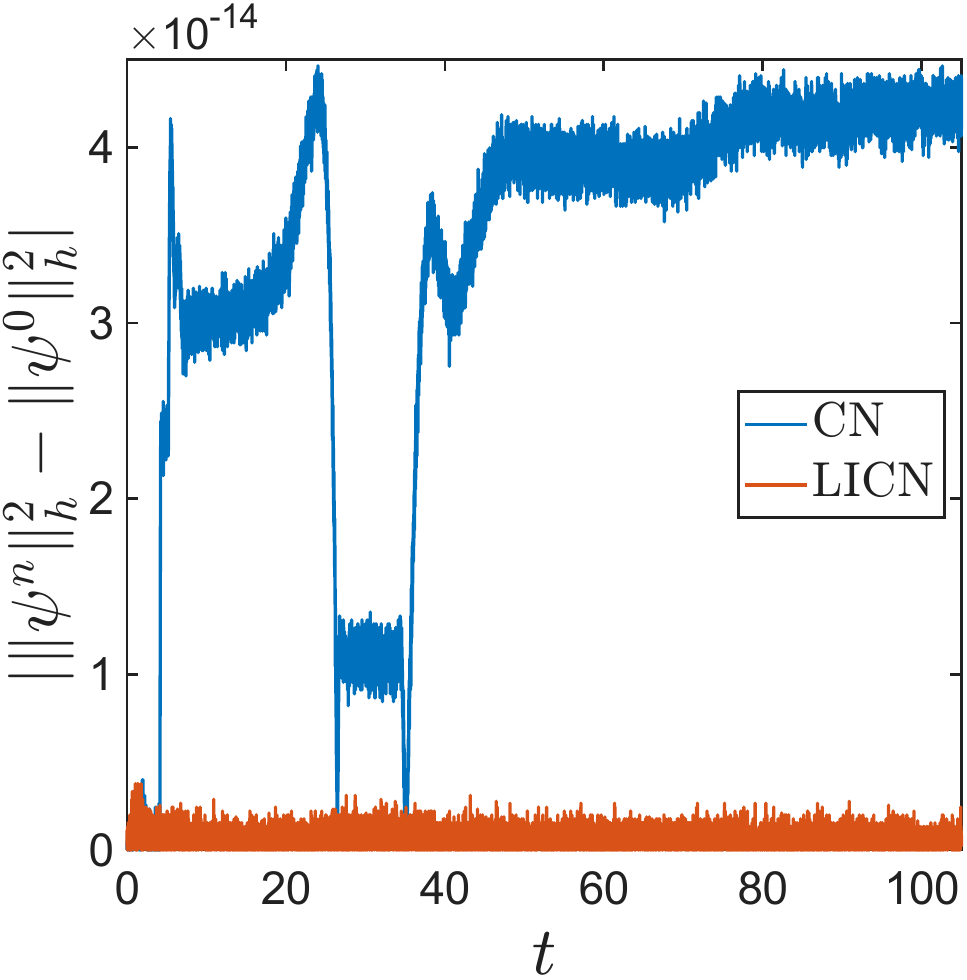}
  \end{minipage}%
\hspace{0.24em}
  \begin{minipage}[b]{0.26\textwidth}
    \centering
    \includegraphics[width=\linewidth,height=2.9cm]{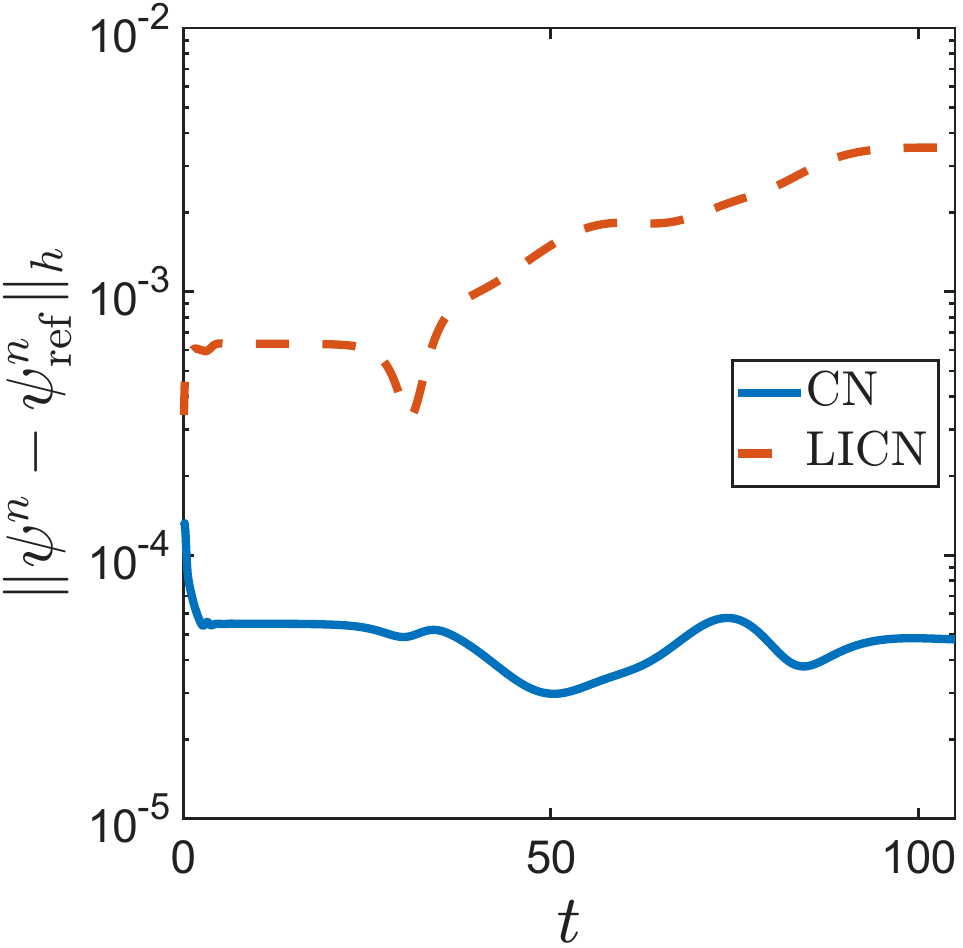}
  \end{minipage}%
\hspace{0.24em}
  \begin{minipage}[b]{0.26\textwidth}
    \centering
    \includegraphics[width=\linewidth,height=2.9cm]
    {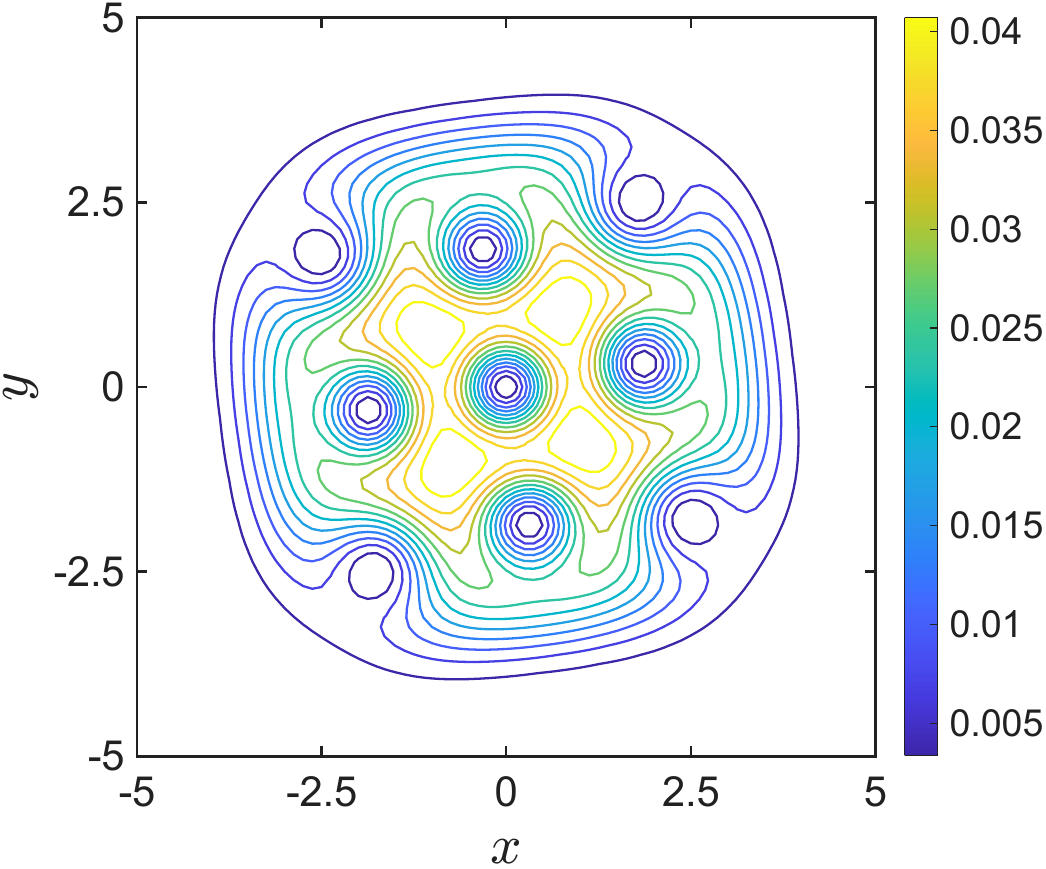}
  \end{minipage}

\par\vspace{-0.1em}

  \begin{minipage}[b]{0.26\textwidth}
    \centering
    \includegraphics[width=\linewidth,height=2.9cm]{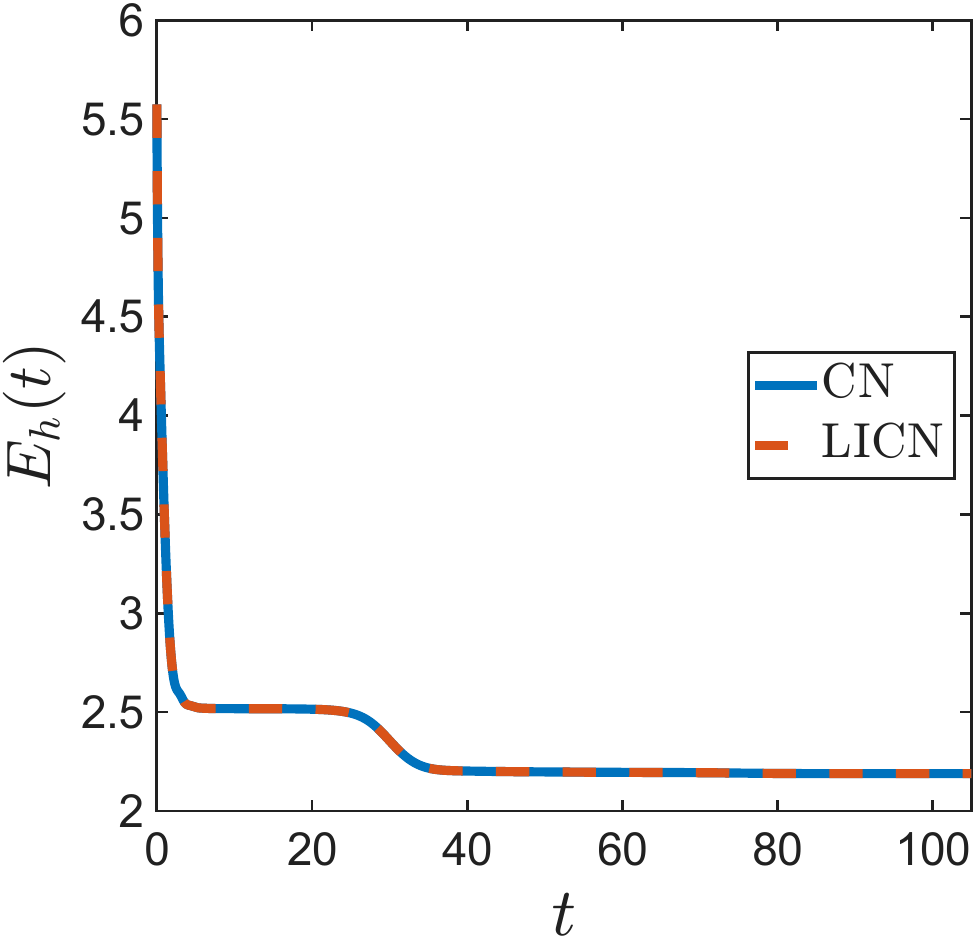}
  \end{minipage}%
\hspace{0.24em}
  \begin{minipage}[b]{0.26\textwidth}
    \centering
    \includegraphics[width=\linewidth,height=3.0cm]{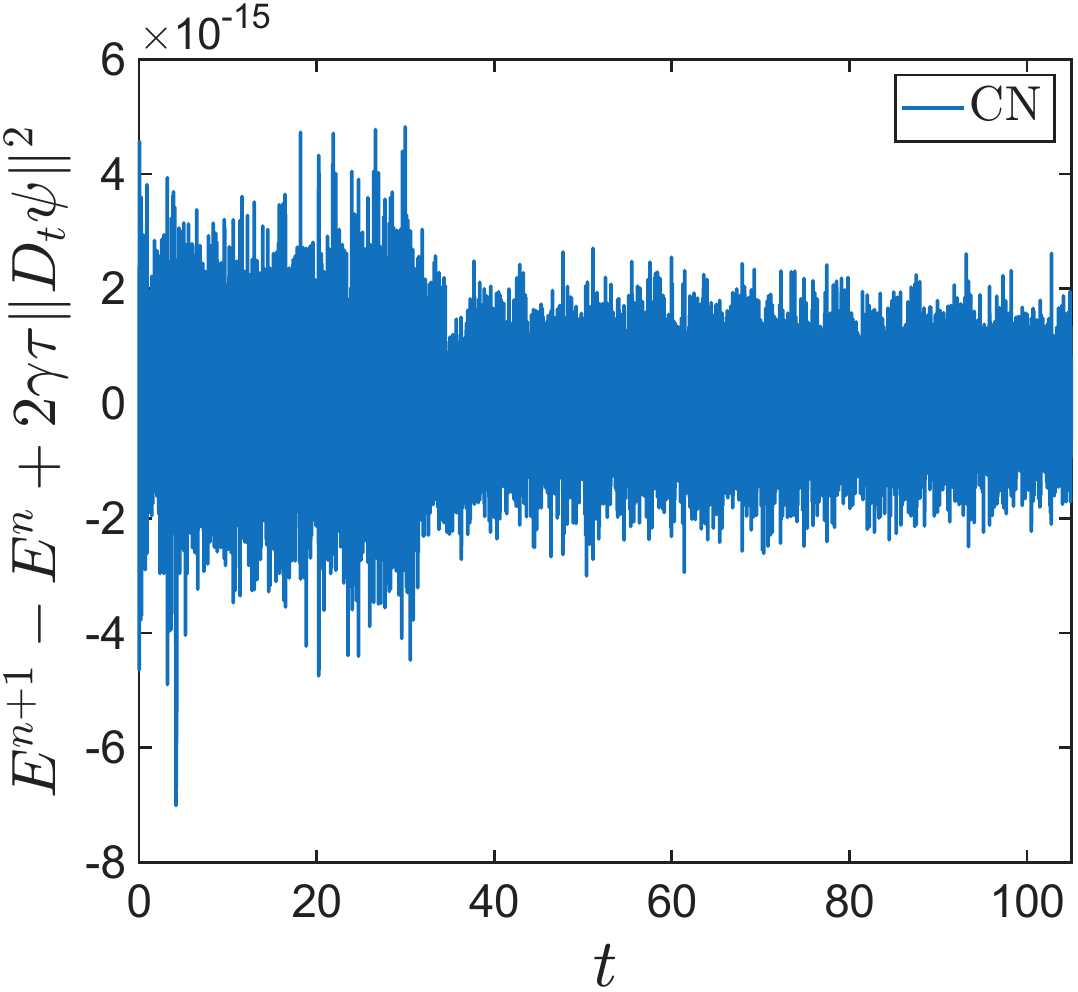}
  \end{minipage}%
\hspace{0.24em}
  \begin{minipage}[b]{0.26\textwidth}
    \centering
    \includegraphics[width=0.94\linewidth,height=3.0cm]
    {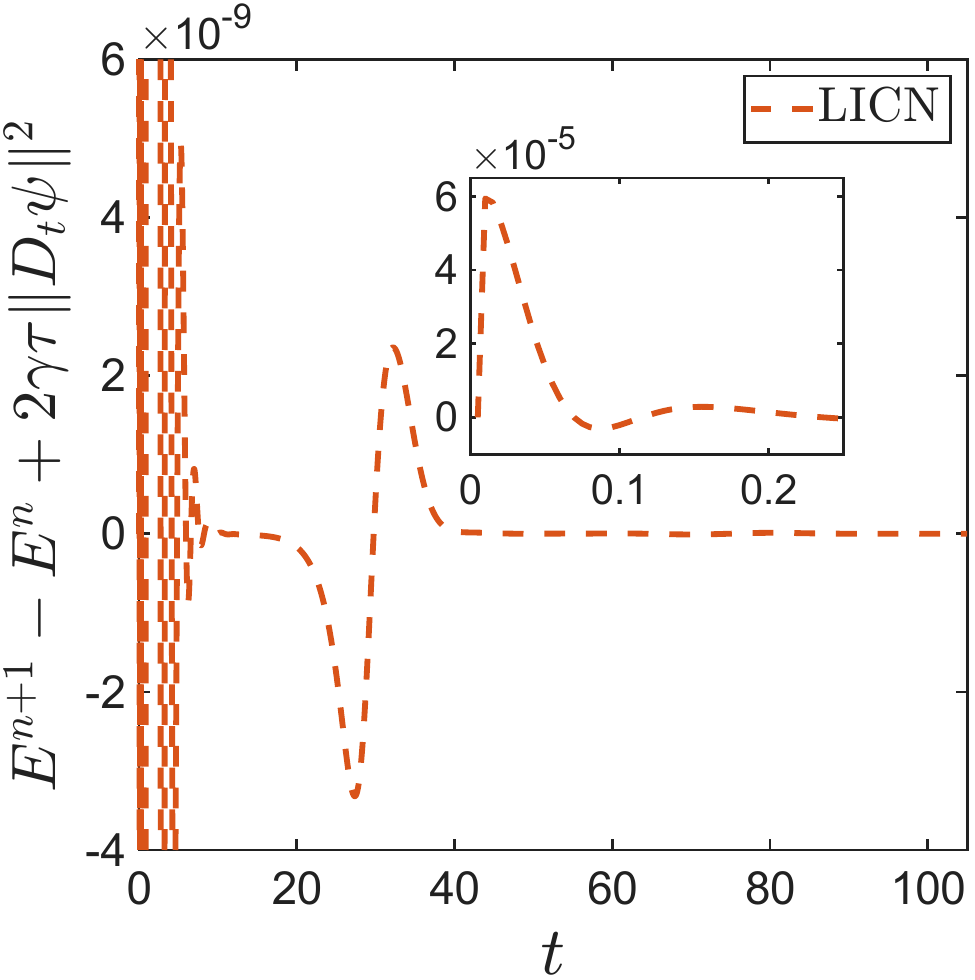}
  \end{minipage}%
\vspace{-0.2cm}
\caption{From left to right and top to bottom: mass errors,
wave-function errors, final density contours,
discrete energies and energy-dissipation residuals of CN and LICN schemes.}
\label{fig:cn_lcn_longtime_compare}
\end{figure}

For the long-time comparison, we set $\epsilon_x=\epsilon_y=0$, $\tau=0.005$, and $T=105$, and use the LICN scheme with $\tau=2.5\times10^{-4}$ as the reference.
As shown in Fig. \ref{fig:cn_lcn_longtime_compare}, both schemes conserve mass up to machine precision and yield consistent decreasing energy curves. The smaller mass error of the LICN scheme reflects its algebraic enforcement of the mass constraint, whereas the CN result is affected by the nonlinear solver tolerance. Although the CN scheme yields smaller wave-function errors, the errors of the LICN scheme remain below $4\times10^{-3}$, and the two schemes produce nearly identical final density contours.

The dissipation residual of the CN scheme remains negligible, consistent with \eqref{equ:Eh_identity}. For the LICN scheme, the residual is initially negligible
owing to the CN starting step, increases upon switching to the LICN scheme, and subsequently decreases rapidly in magnitude. This behavior is consistent with \eqref{equ:licnenerlaw}: the bound scales with $\|D_t\psi^{n+\frac12}\|_h$ and is therefore larger during rapid initial relaxation and smaller as the temporal variation weakens. This dependence motivates the investigation of adaptive time stepping for LICN or switching to CN during periods of rapid temporal variation.

\begin{example}\label{ex:vortex_lattice}
This example is designed to assess the capability of the LICN scheme in capturing the vortex lattice dynamics \cite{tsubota2002vortex}. We consider the $2\mathrm{D}$ dGPE  with the anisotropic harmonic potential \eqref{equ:V} and take $\epsilon_x=0.03$, $\epsilon_y=0.09$, and $k=0$, and set $\gamma=0.03$. We first compute an equilibrium condensate with $\beta=1400$ in the stationary trap, and suddenly set the trap into rotation about the $z$-axis at $t=0$ with $\omega=0.7$. In the equilibrium computation, the iteration is initialized by an anisotropic Gaussian profile, with $g=\frac{\beta}{2\|\psi^0\|_h^2}$. 
\end{example}

\begin{figure}[htbp]
\centering
\def\myw{0.220\textwidth}
\def\mywc{0.256\textwidth}
  \includegraphics[width=\myw]{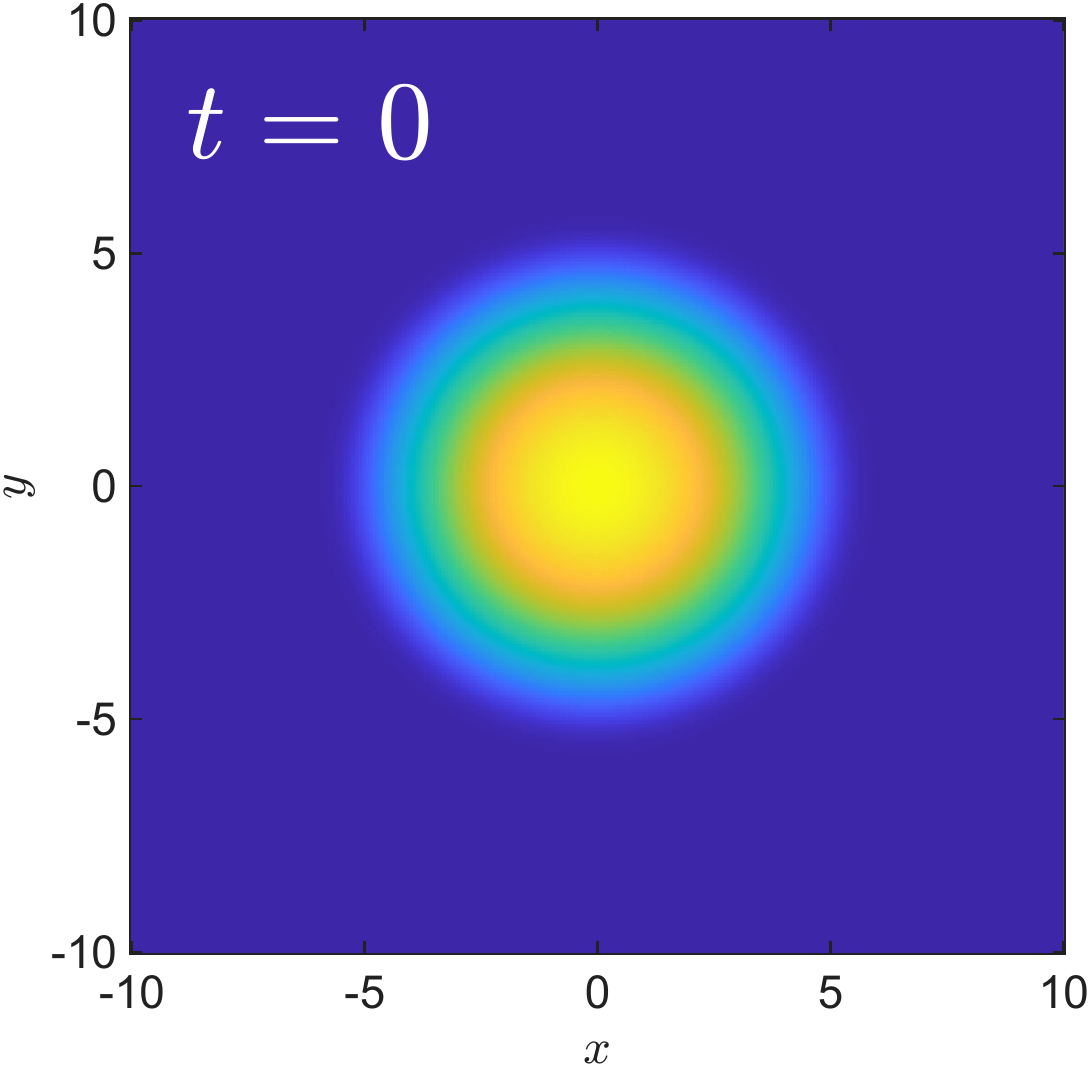}%
\hspace{0.24em}
  \includegraphics[width=\myw]{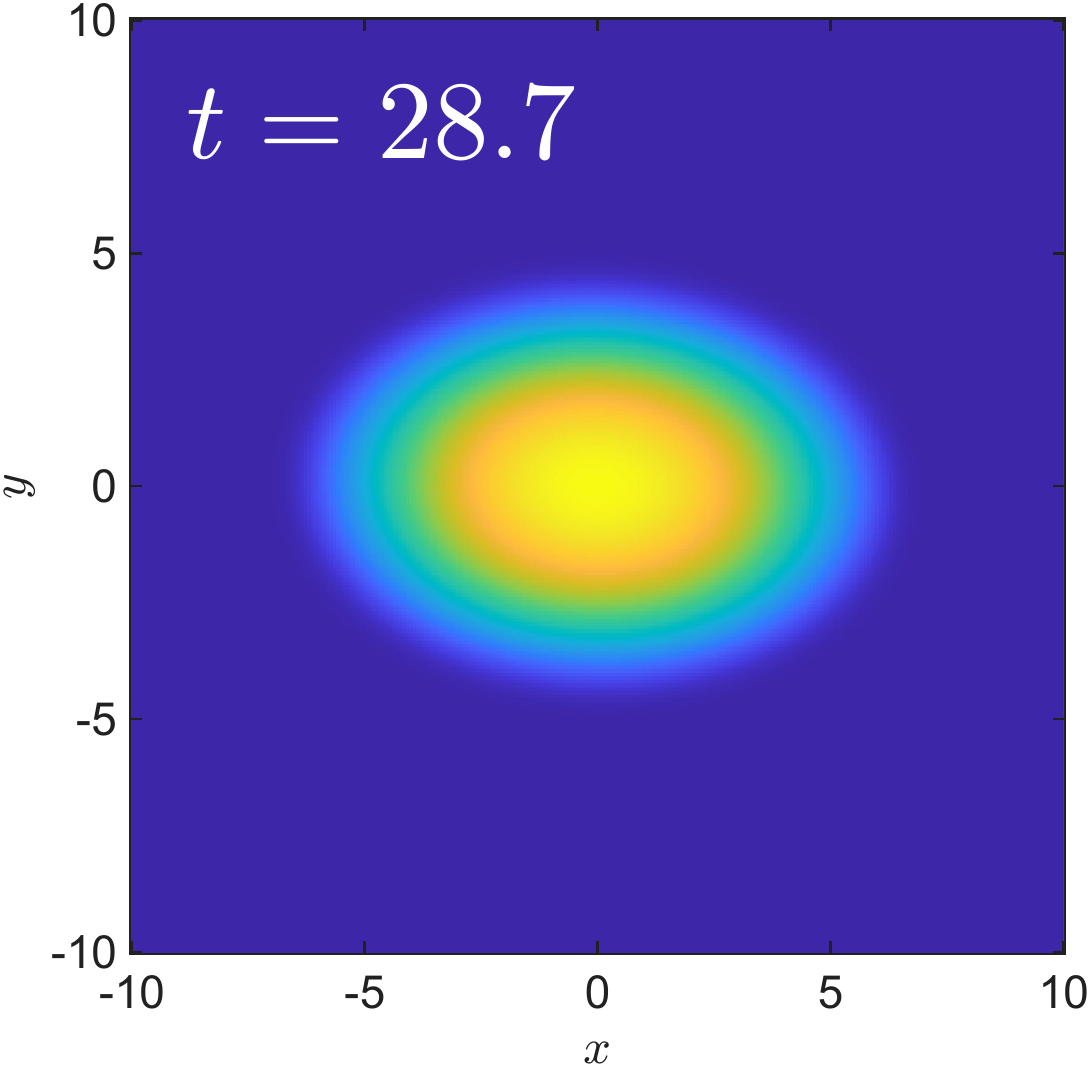}%
\hspace{0.24em}
  \includegraphics[width=\myw]{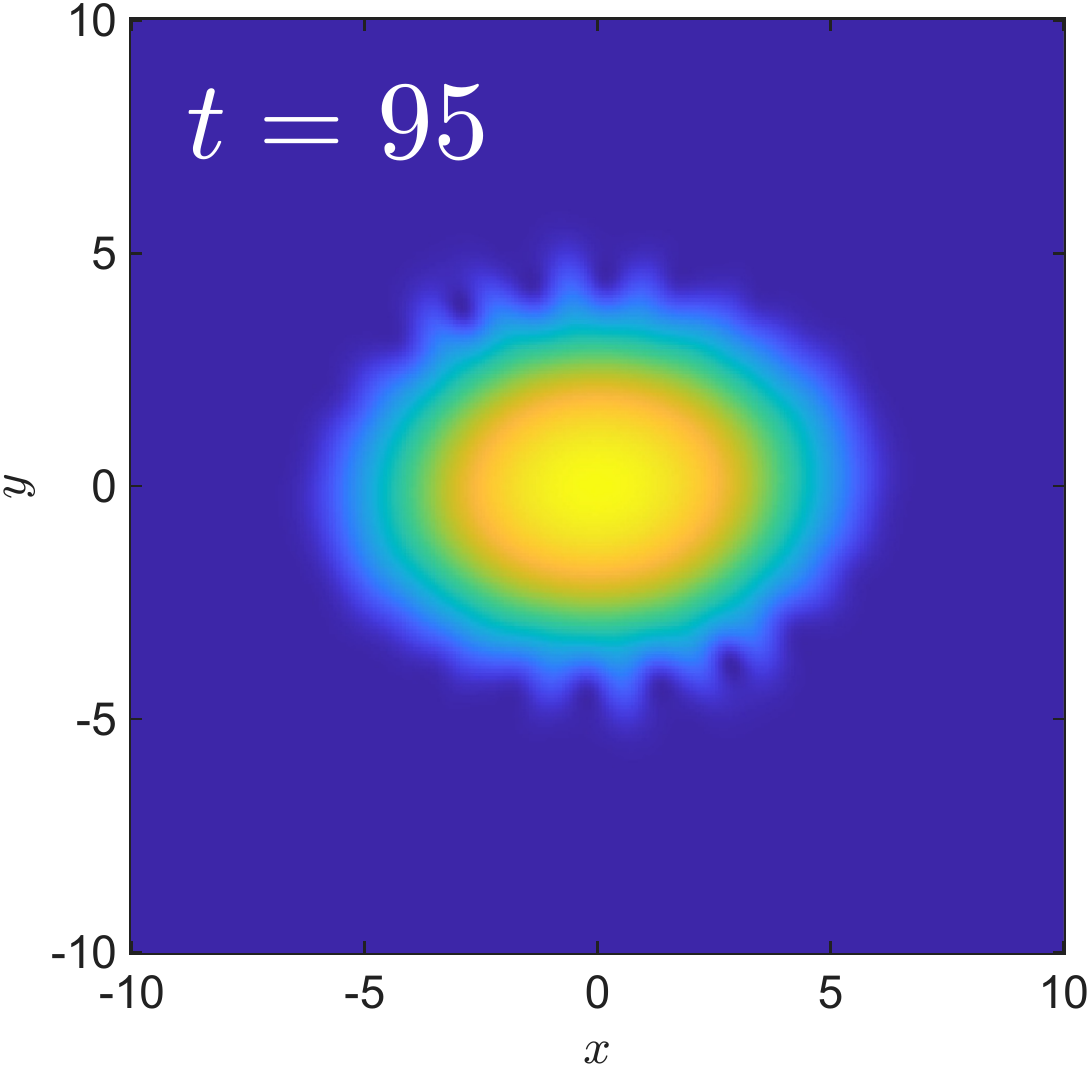}%
\hspace{0.24em}
  \includegraphics[width=\mywc]{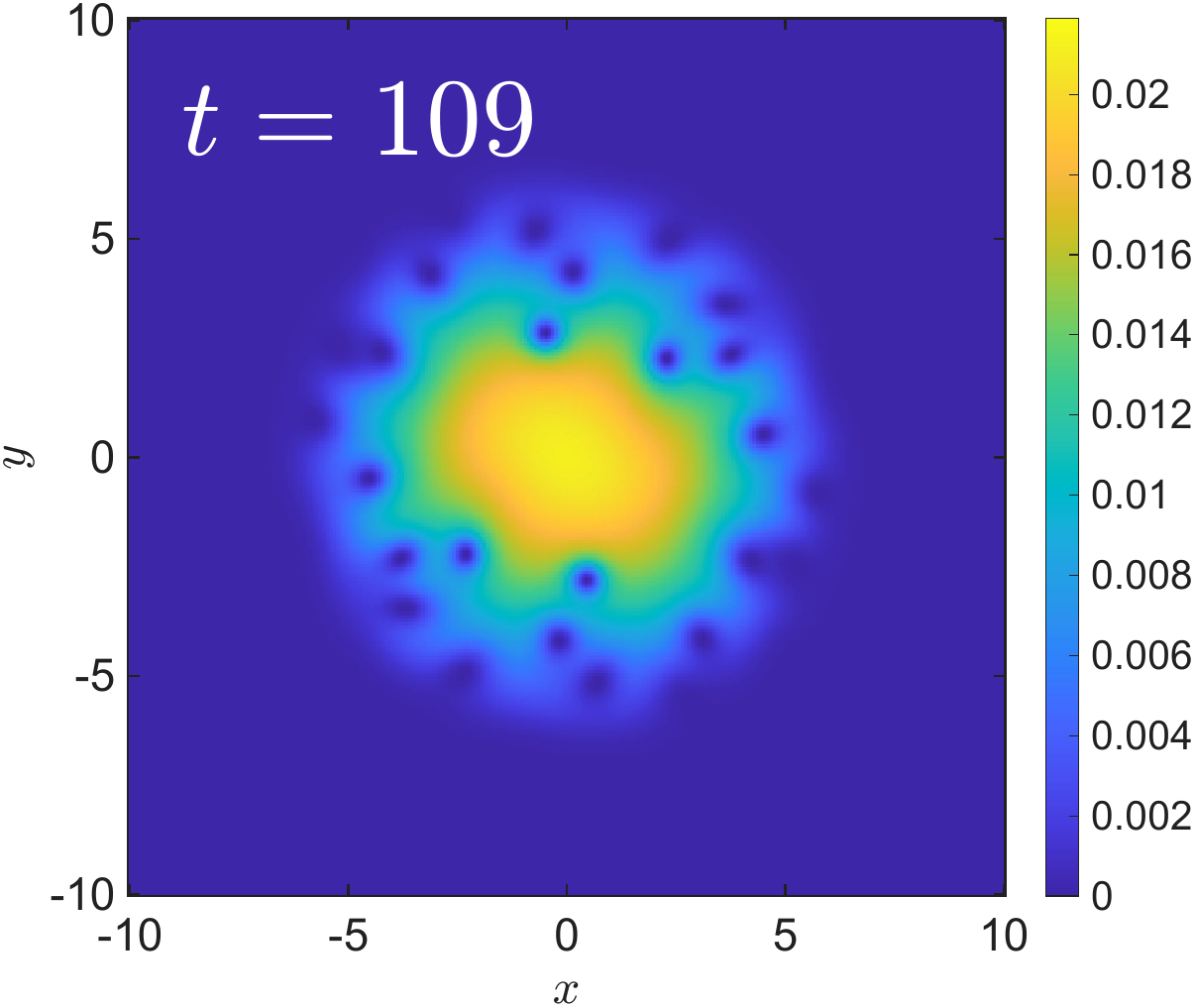}%
\par\vspace{-0.1em}
  \includegraphics[width=\myw]{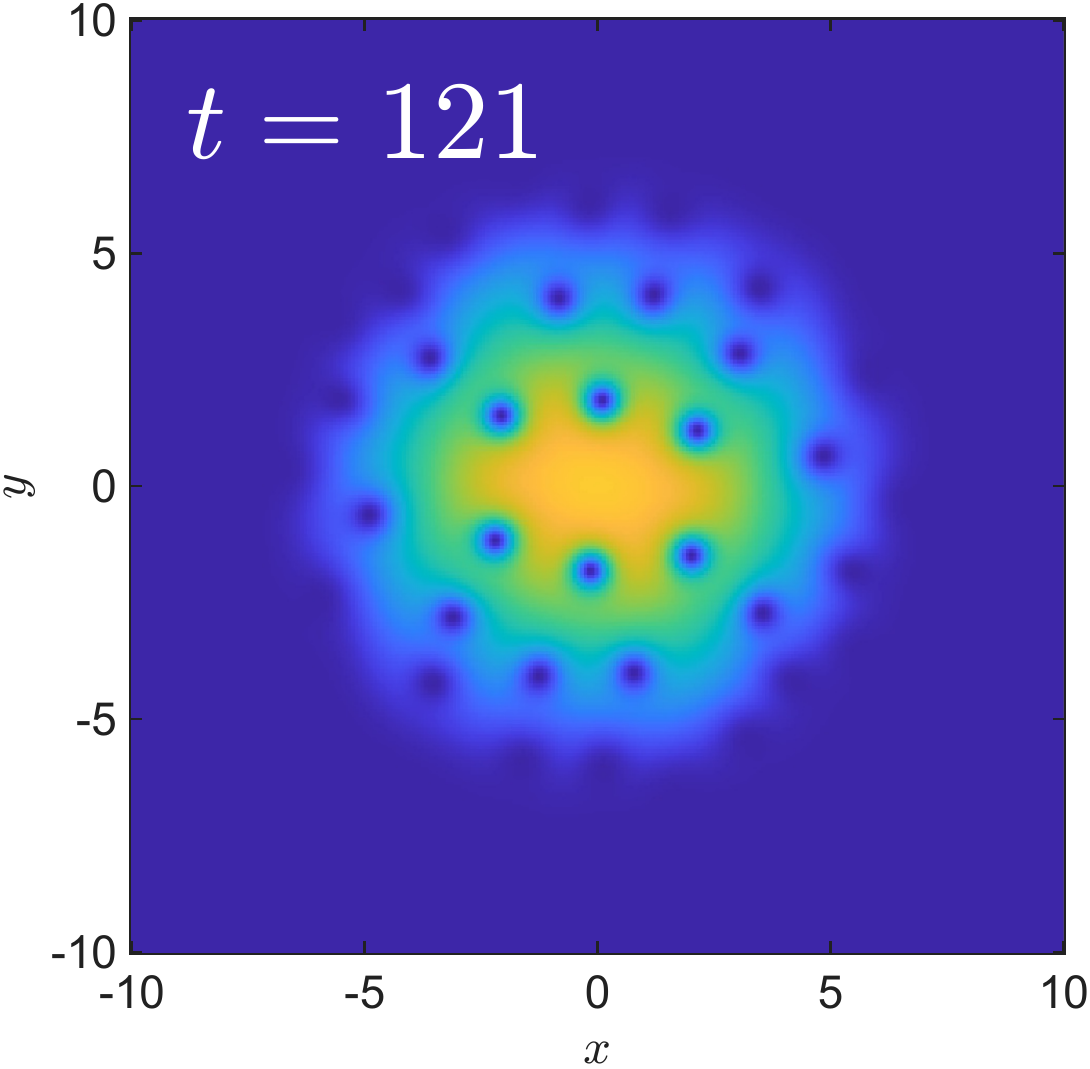}%
\hspace{0.24em}
  \includegraphics[width=\myw]{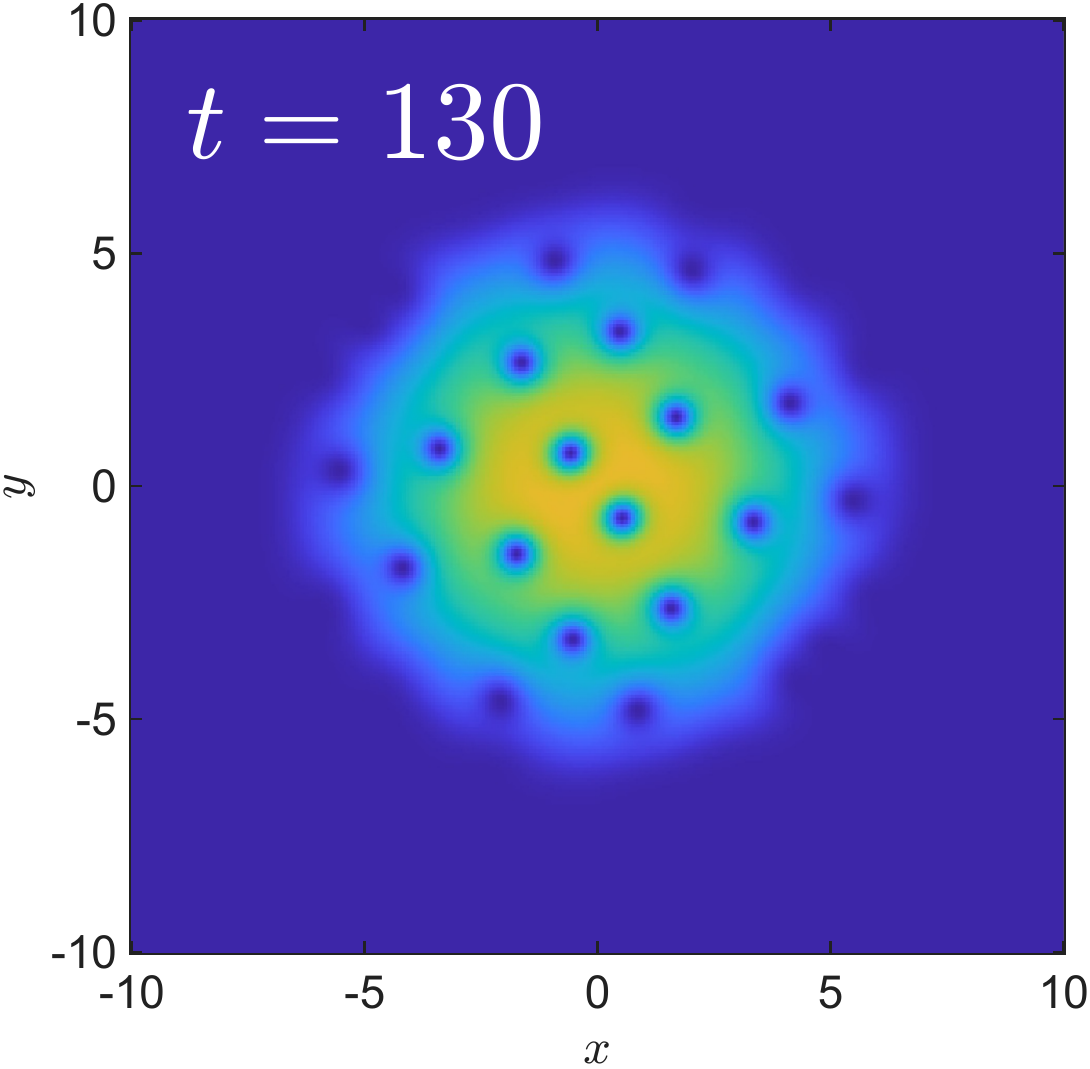}%
\hspace{0.24em}
  \includegraphics[width=\myw]{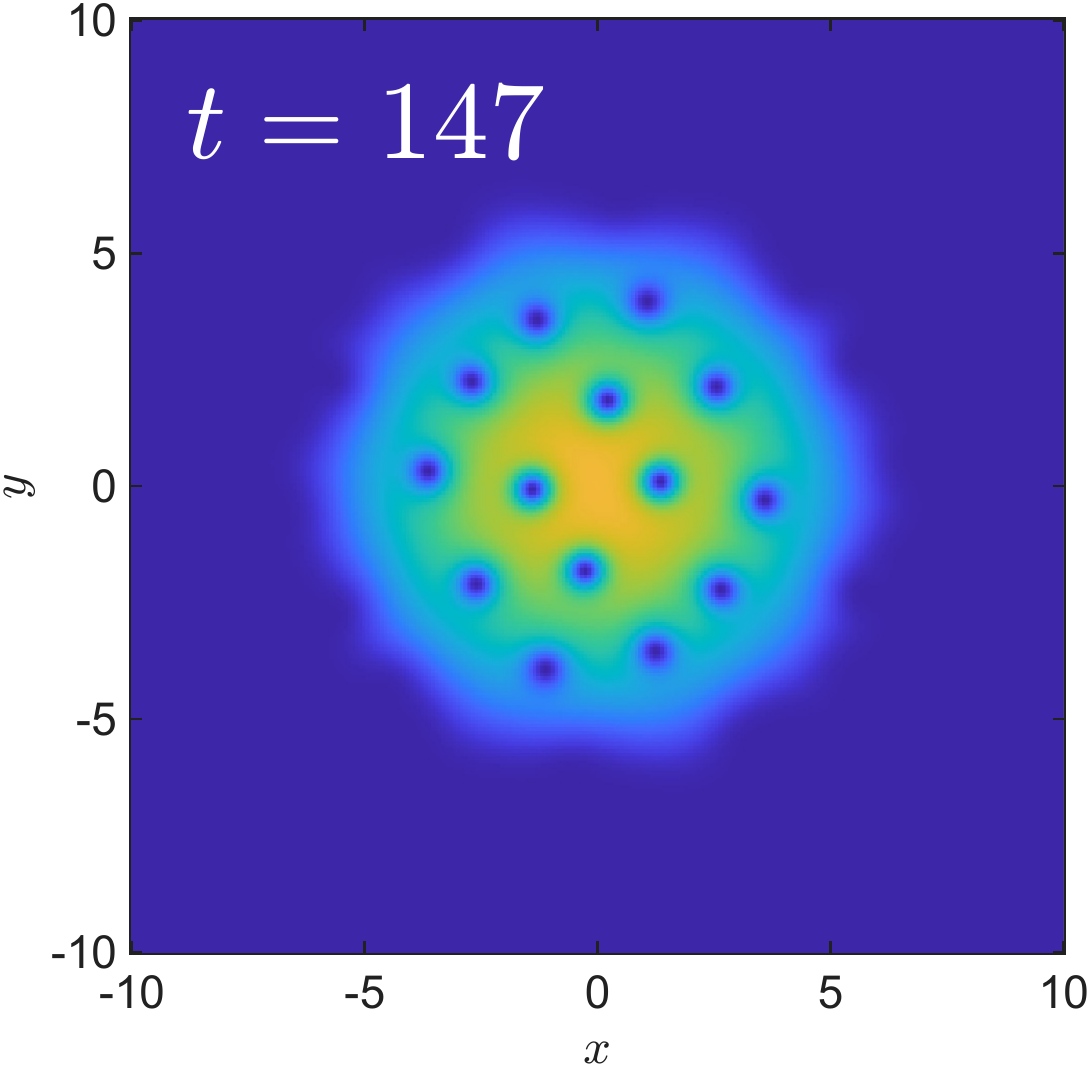}%
\hspace{0.24em}
  \includegraphics[width=\mywc]{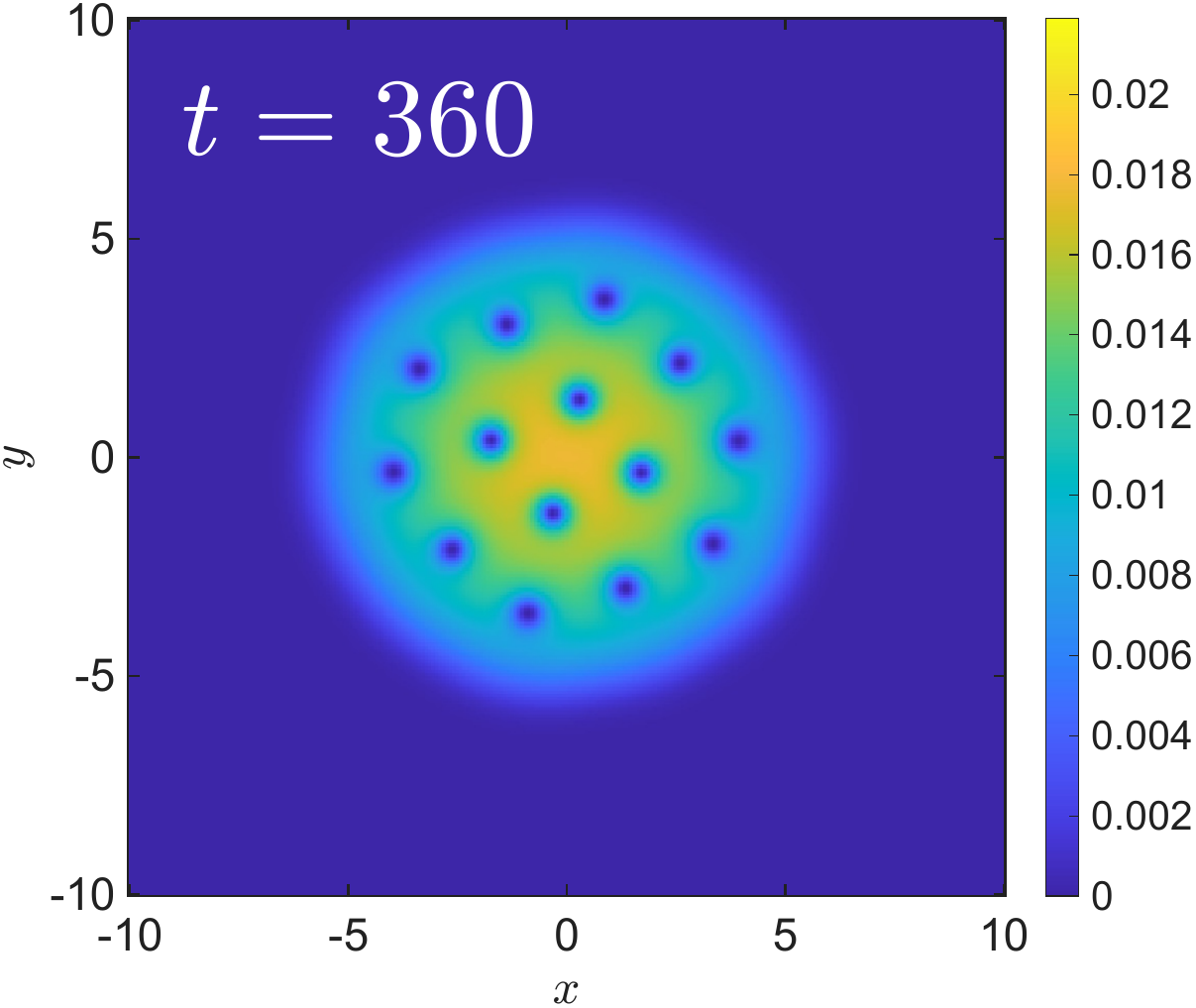}%
  \vspace{-0.1cm}
\caption{Evolution of the density distribution
$|\psi(x,y,t)|^2$ in \mbox{Example~\ref{ex:vortex_lattice}}
after the anisotropic trapping potential starts rotating with
dimensionless angular frequency $\omega=0.7$.}
\label{fig:density}
\end{figure}

Fig.~\ref{fig:density} shows the evolution of the density $|\psi(x,y,t)|^2$ at several representative time instants, illustrating that the LICN scheme successfully reproduces the transient dynamics described in Ref.~\cite{tsubota2002vortex}. Starting from the equilibrium state in a non-rotating trap, the condensate first undergoes a pronounced elliptic deformation after the rotation is suddenly switched on. Subsequently, unstable surface excitations emerge near the low-density boundary, where surface ripples gradually evolve into vortex cores. Driven by dissipation, part of these vortices penetrate into the high-density region and eventually arrange themselves into a regular vortex lattice.  

\begin{figure}[htbp]
\centering
\def\myw{0.220\textwidth}
\def\mywc{0.245\textwidth}
  \includegraphics[width=\myw]{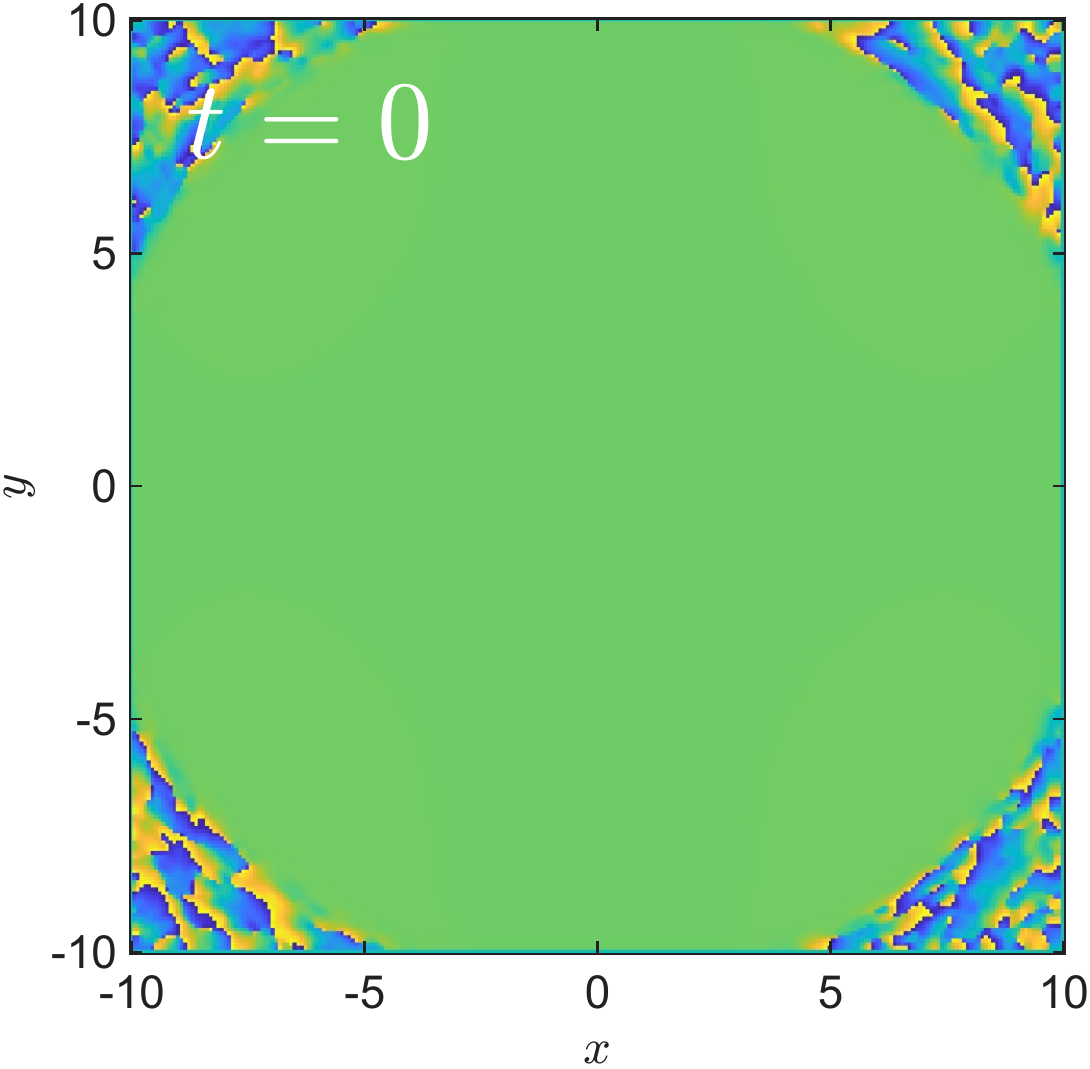}%
\hspace{0.24em}
  \includegraphics[width=\myw]{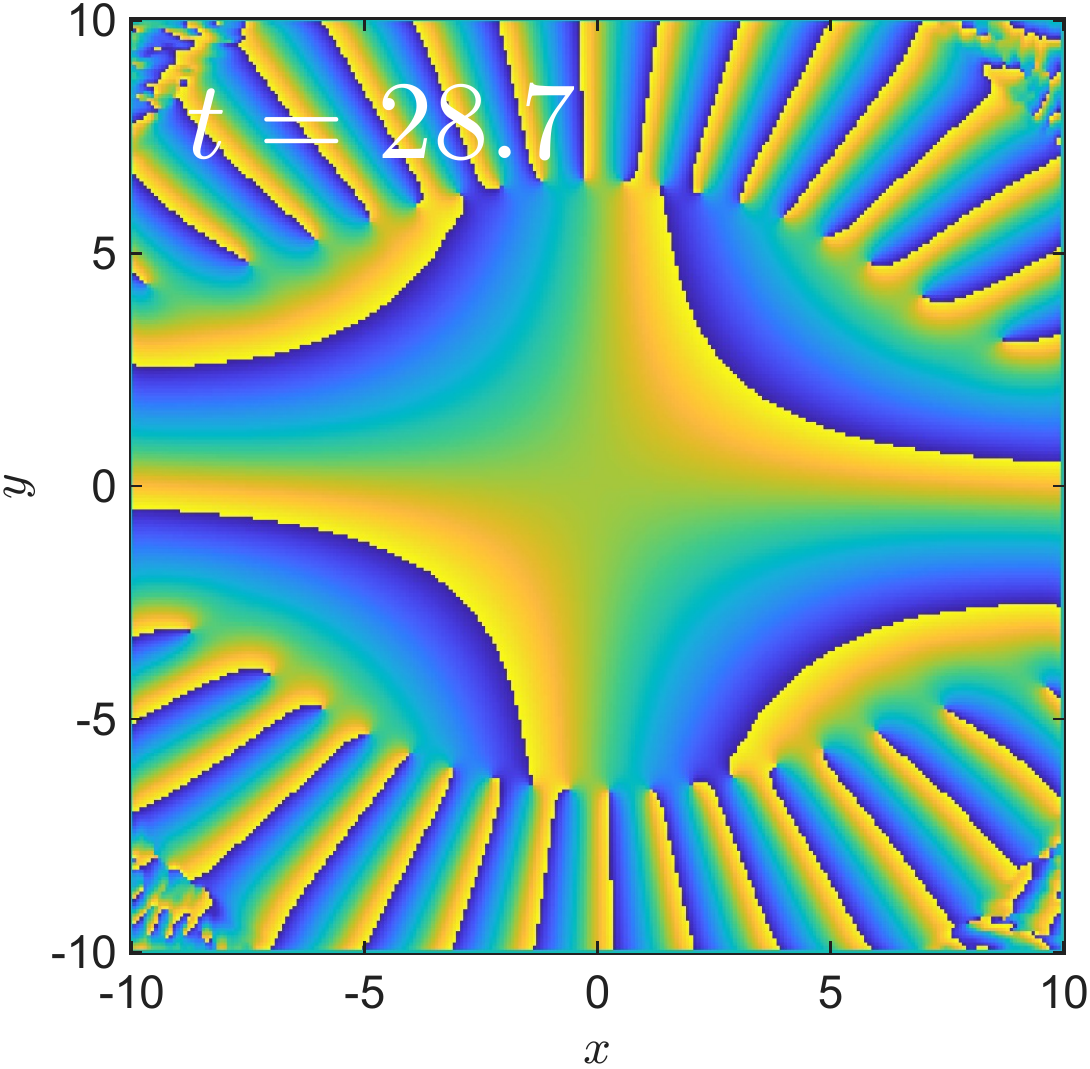}%
\hspace{0.24em}
  \includegraphics[width=\myw]{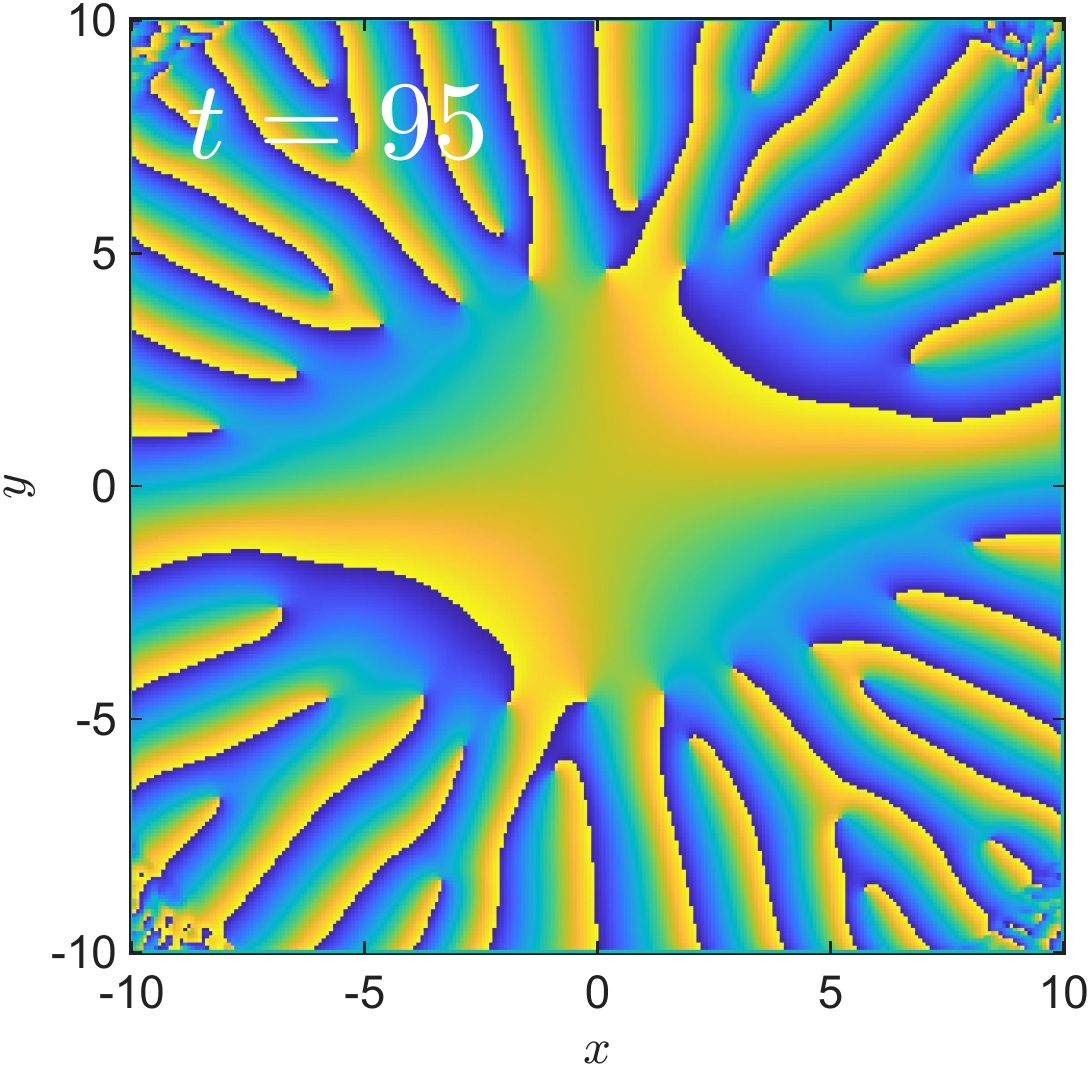}%
\hspace{0.24em}
  \includegraphics[width=\mywc]{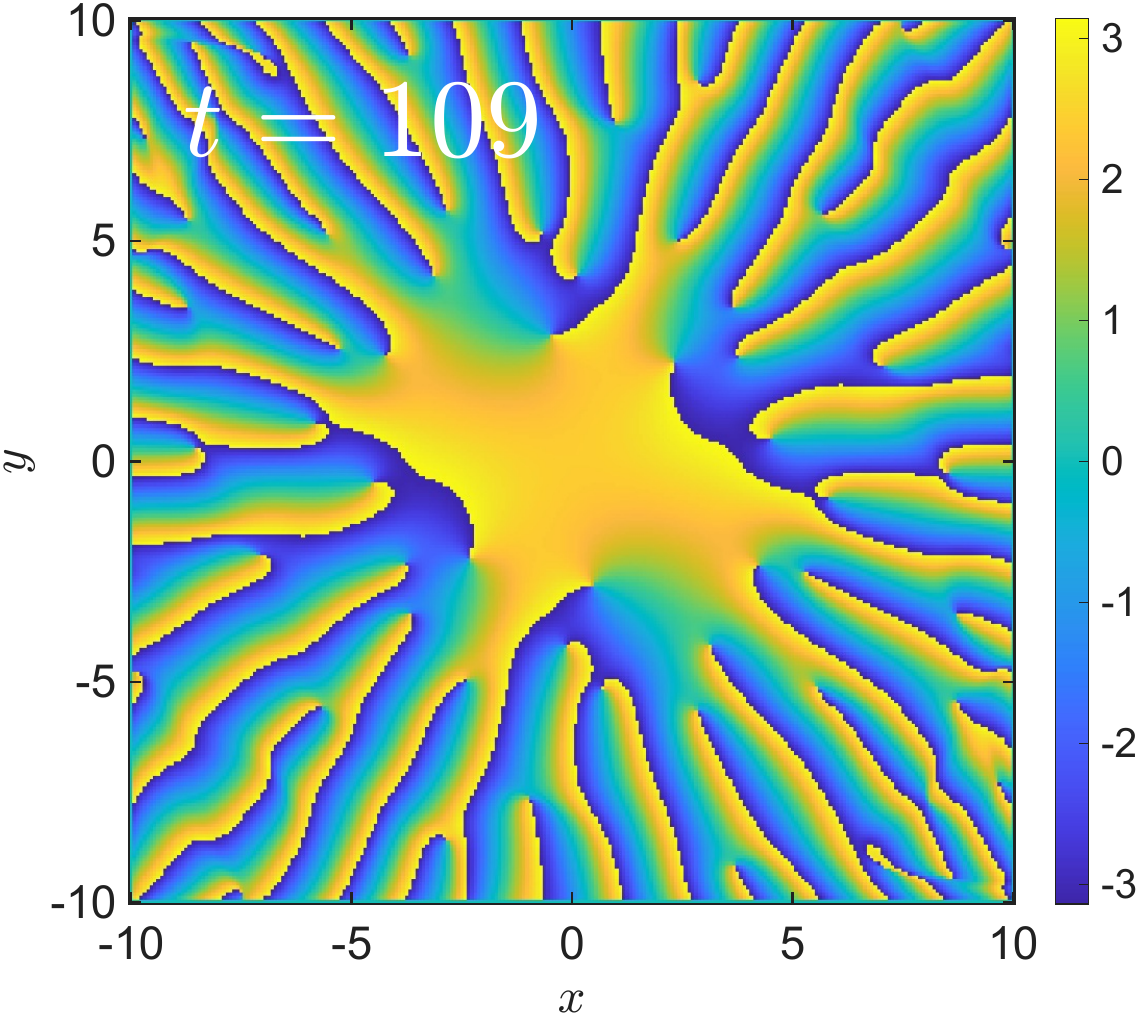}%
\par\vspace{-0.1em}
  \includegraphics[width=\myw]{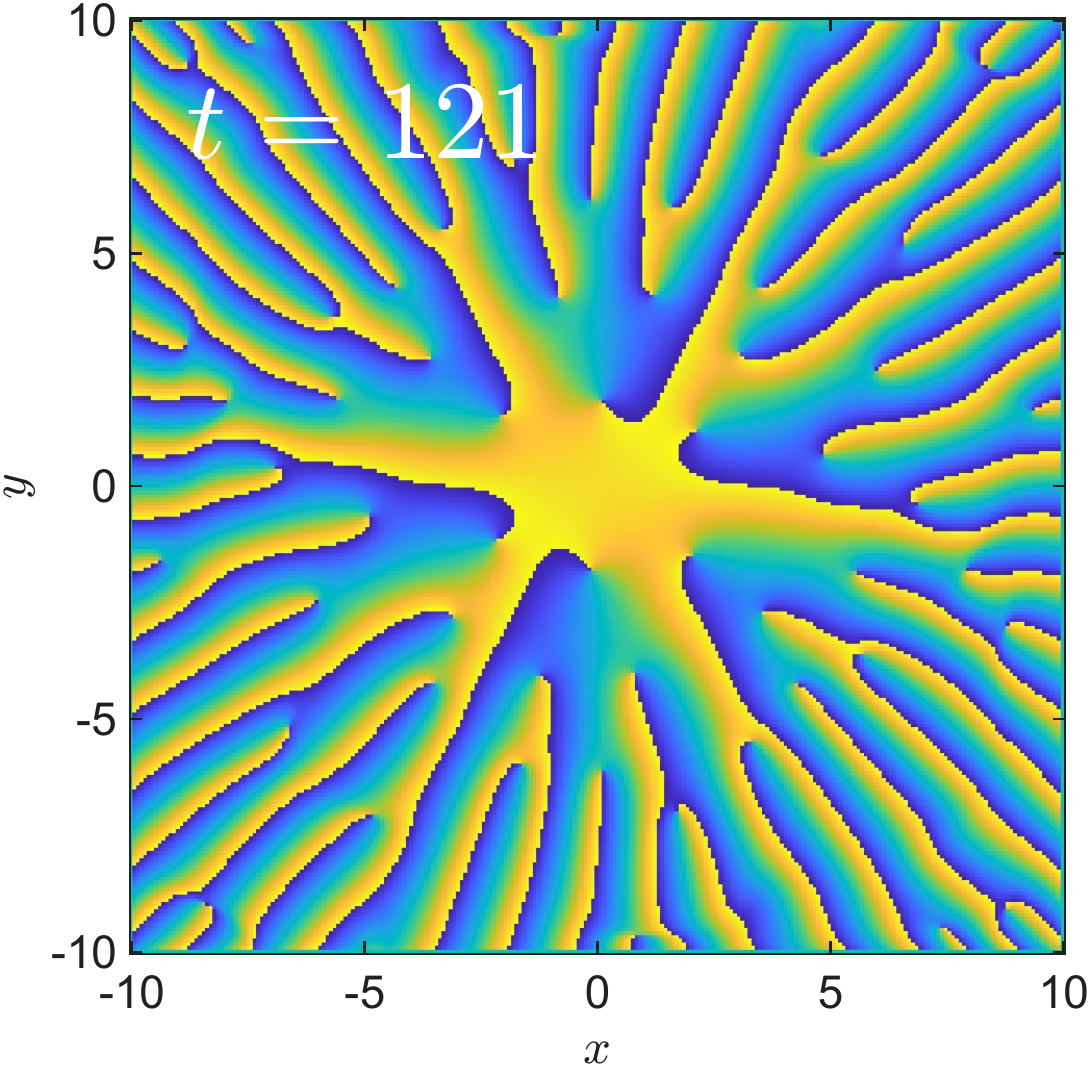}%
\hspace{0.24em}
  \includegraphics[width=\myw]{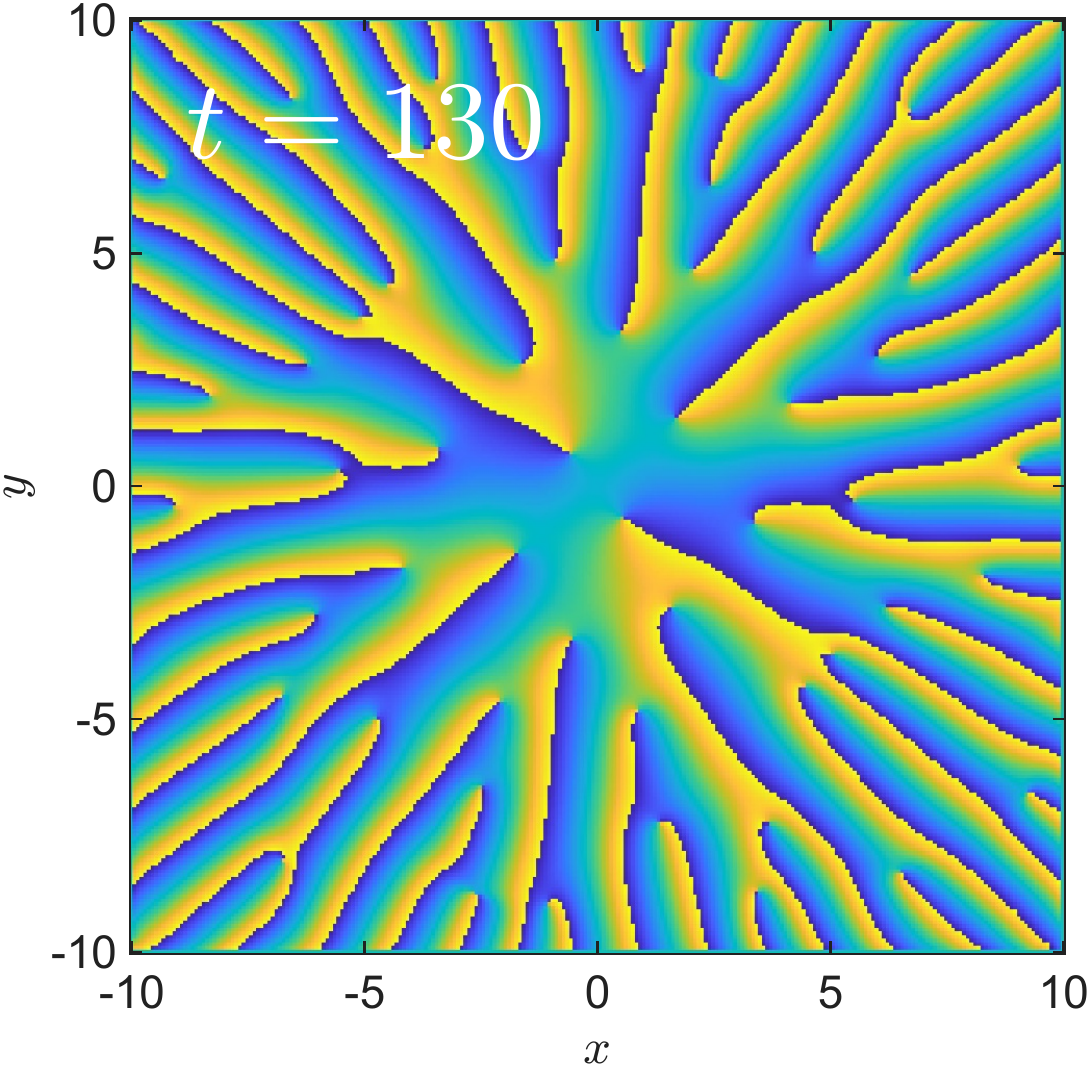}%
\hspace{0.24em}
  \includegraphics[width=\myw]{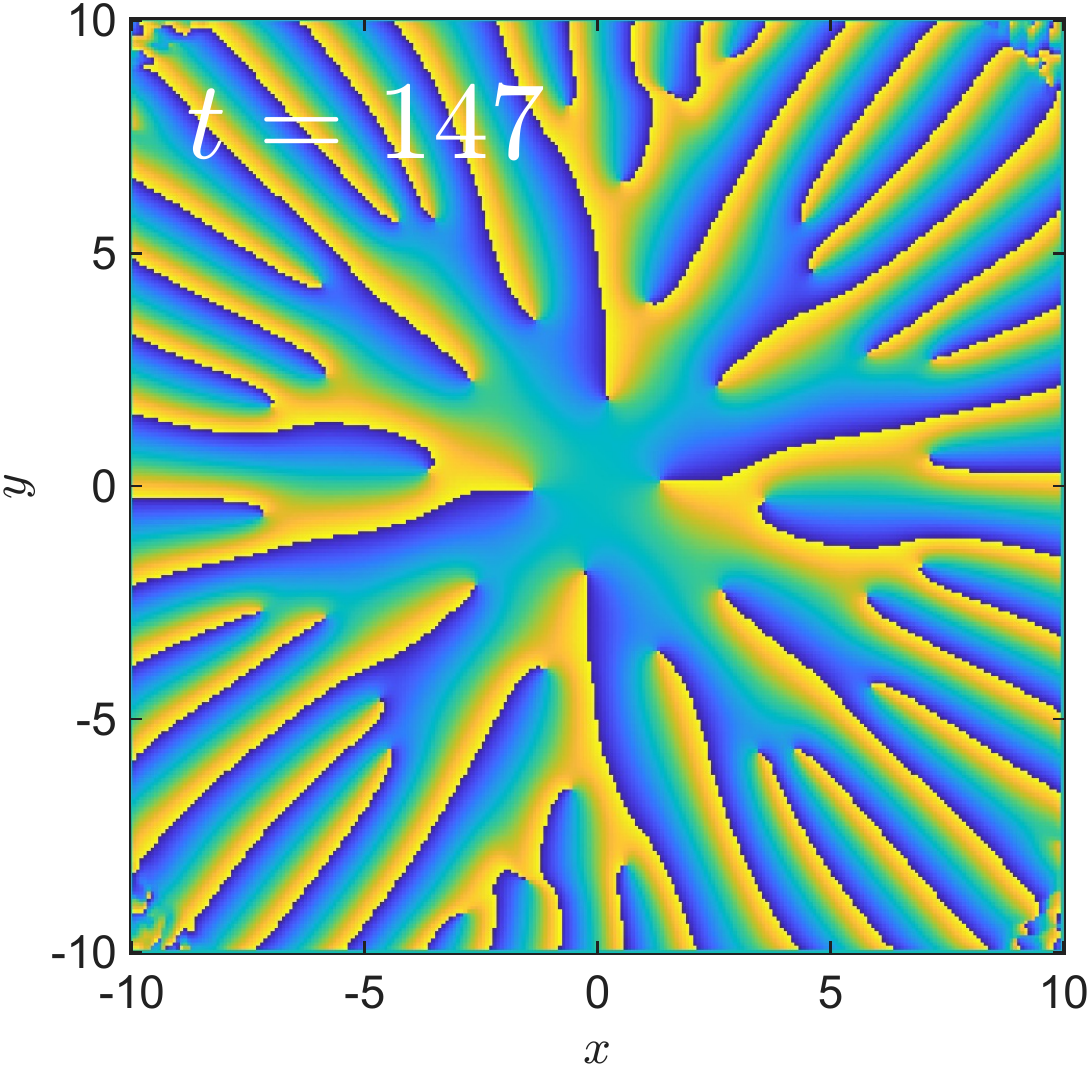}%
\hspace{0.24em}
  \includegraphics[width=\mywc]{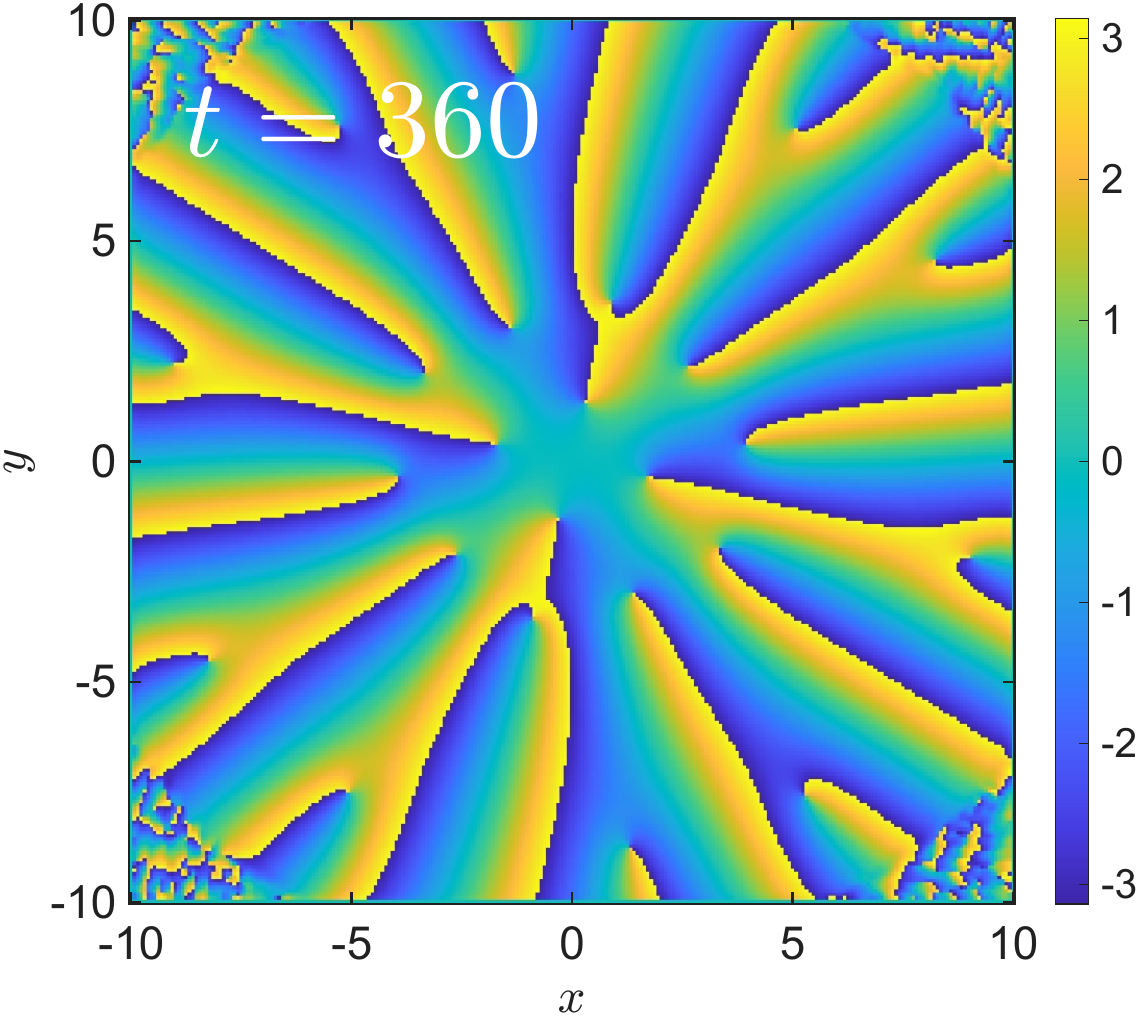}%
  \vspace{-0.1cm}
\caption{Evolution of the phase field
$\arg\bigl(\psi(x,y,t)\bigr)$ in
\mbox{Example~\ref{ex:vortex_lattice}}, corresponding to the density evolution shown in \cref{fig:density}. The phase is represented modulo $2\pi$ over the interval $[-\pi,\pi)$.}
\label{fig:phase}
\end{figure}
The corresponding phase distributions $\arg\psi(x,y,t)$ in Fig.~\ref{fig:phase} show radial stripes in the surrounding low-density region that become distorted
and branched  after the onset of rotation. At later times, phase defects within the condensate correspond to the vortex cores visible in Fig.~\ref{fig:density}, while additional defects in the low-density periphery are qualitatively consistent with the ghost vortices described in \cite{tsubota2002vortex}.

\begin{figure}[htbp]
\centering
\def\myh{3.1cm}
  \includegraphics[width=0.31\textwidth,height=\myh]
  {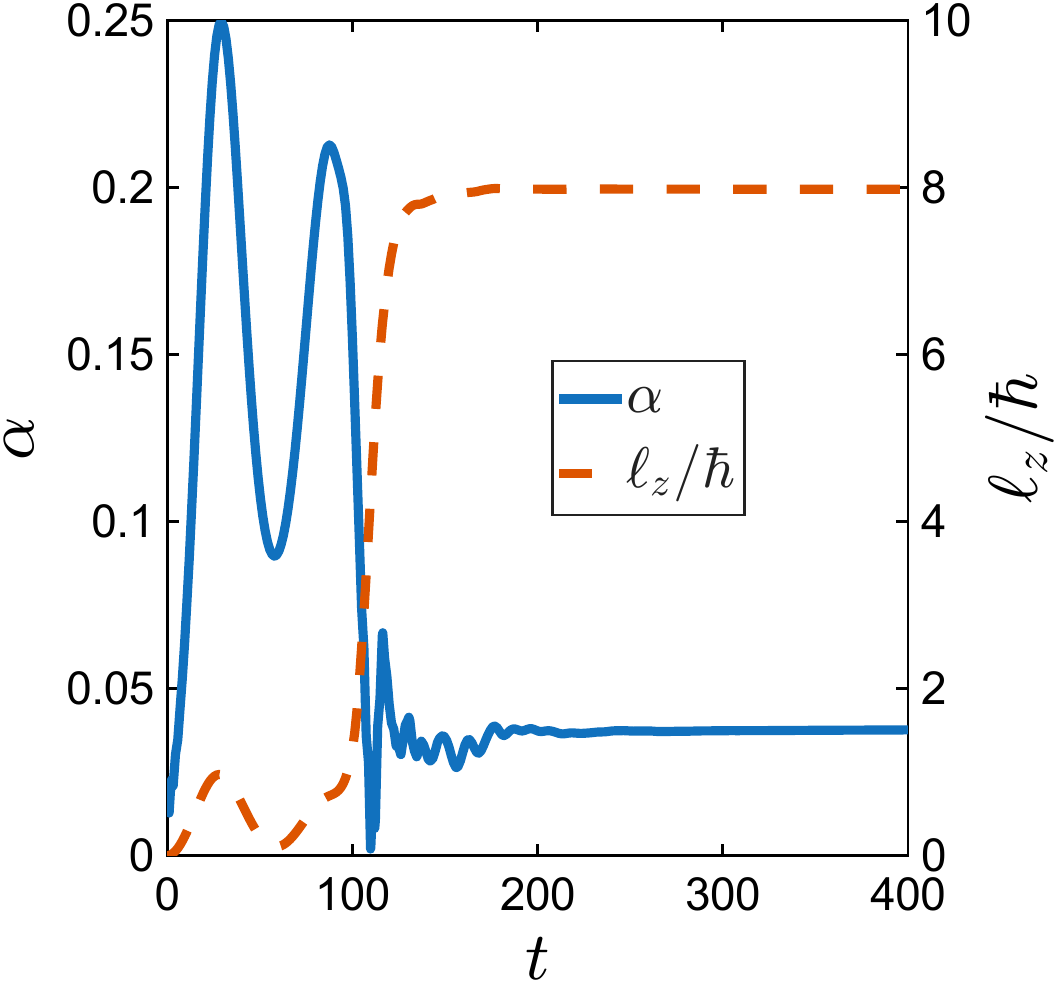}%
\hspace{0.3em}
  \includegraphics[width=0.275\textwidth,height=\myh]
  {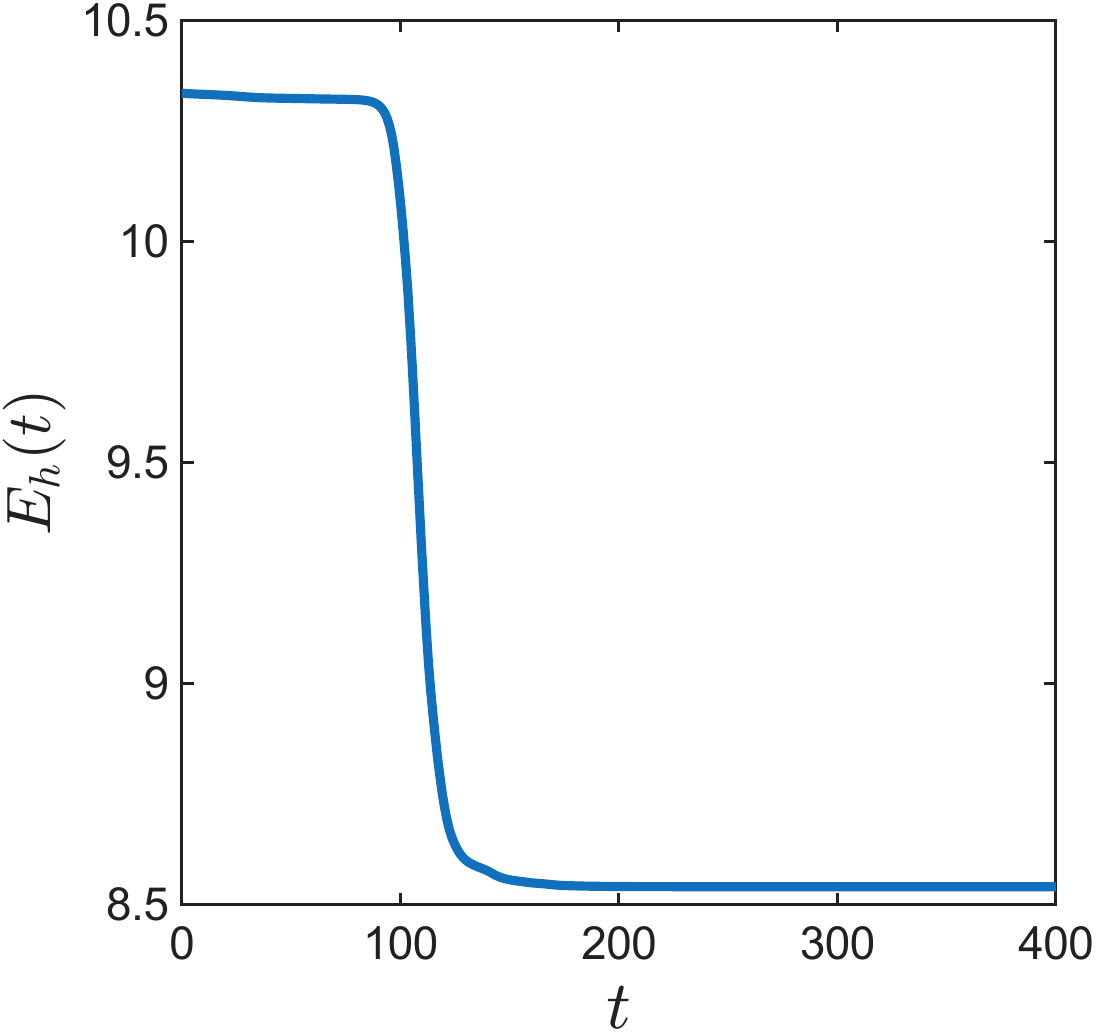}%
\hspace{0.3em}
  \includegraphics[width=0.255\textwidth,height=3.1cm]
  {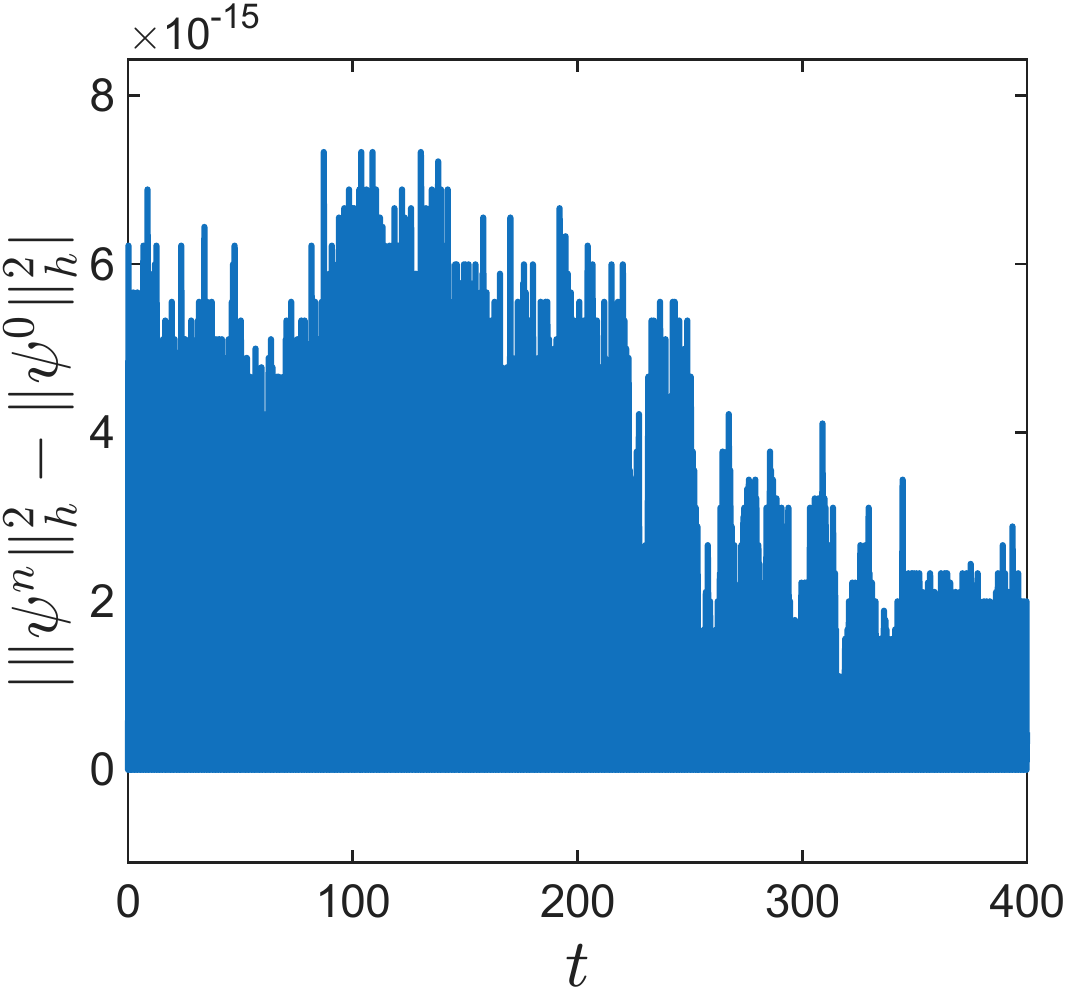}%
  \vspace{-0.2cm}
\caption{Evolution of the distortion parameter $\alpha(t)$, angular
momentum per particle $\ell_z/\hbar$, discrete energy, and mass error
during the vortex-lattice formation in
\mbox{Example~\ref{ex:vortex_lattice}}.}
\label{fig:diagnostics}
\end{figure}
Fig.~\ref{fig:diagnostics} shows the evolution of the distortion parameter $\alpha(t)$ and the angular momentum per particle $\ell_z/\hbar$ along the $z$-direction. Here $\alpha(t)=\omega\frac{R_x^2(t)-R_y^2(t)} {R_x^2(t)+R_y^2(t)}$, where $R_x(t)$ and $R_y(t)$ denote the root-mean-square widths of the condensate along the $x$- and $y$-directions, respectively.
Both quantities agree qualitatively with the
observations in Ref.~\cite{tsubota2002vortex}: $\alpha(t)$ oscillates during the early stage and drops rapidly as vortices enter the condensate, whereas $\ell_z/\hbar$ increases significantly  as the vortex
lattice forms.

\begin{example}\label{ex:giant_vortex}
We further assess the performance of the LICN scheme by simulating the dissipative dynamics of a rapidly rotating condensate, taking $k=1$ in the trapping potential \eqref{equ:V} and setting $\beta=250$, $\gamma=0.03$, and $\Omega=[-7,7]^2$ with $N_x=N_y=256$.
We consider two rotation frequencies: (i) $\omega = 2.5$ and (ii) $\omega = 3.4$. The initial state is taken as the equilibrium state of the non-rotating condensate, obtained by evolving the dGPE from a Gaussian trial state using the LICN scheme until convergence. At $t=0$, the prescribed rotation $\omega$ is switched on, and a small anisotropy is introduced into the harmonic part of the trapping potential by setting $\epsilon_x=0.03$ and $\epsilon_y=0.09$ to break rotational symmetry and trigger the dynamics.
\end{example}

\begin{figure}[htbp]
\centering
\def\myw{0.220\textwidth}
\def\mywc{0.250\textwidth}
\includegraphics[width=\myw]{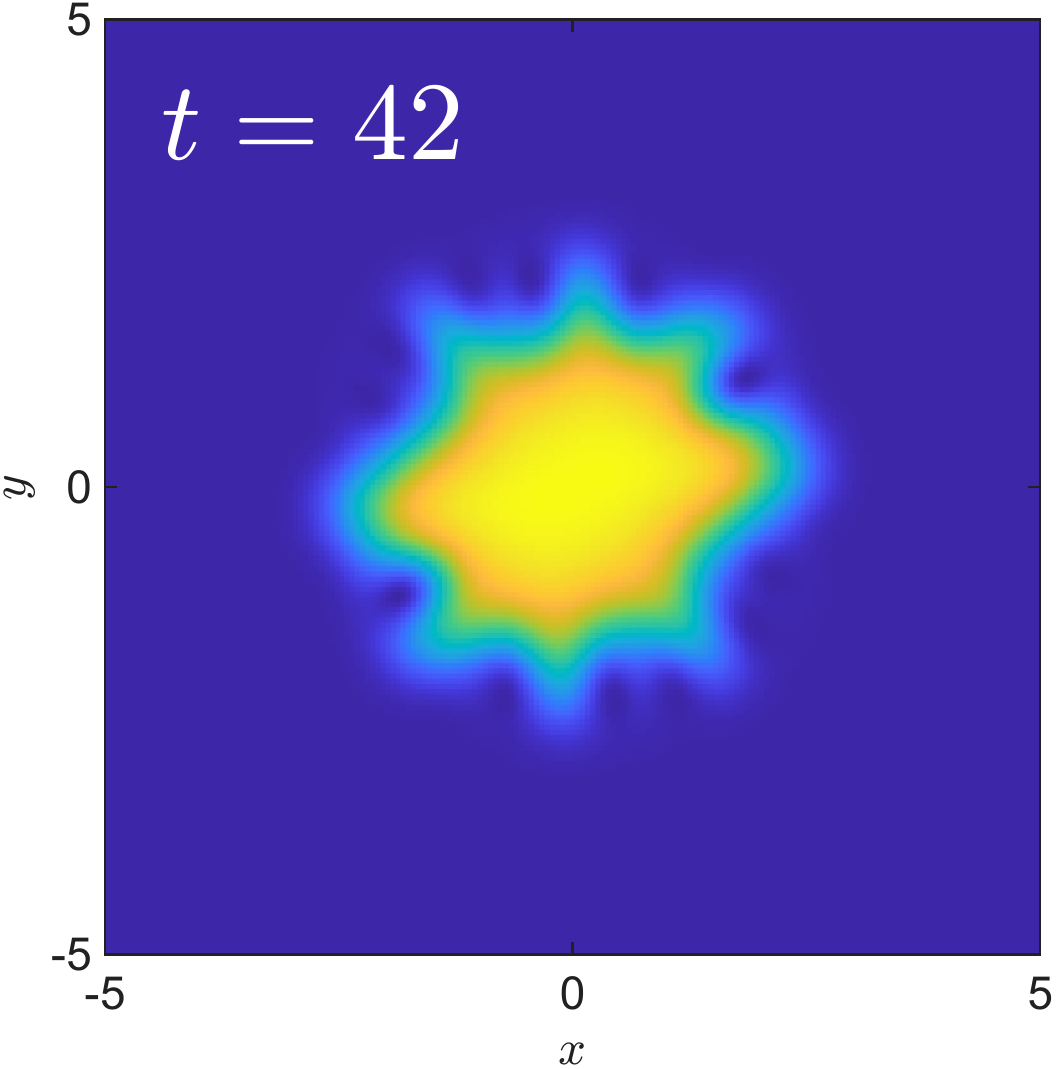}%
\hspace{0.22em}
\includegraphics[width=\myw]{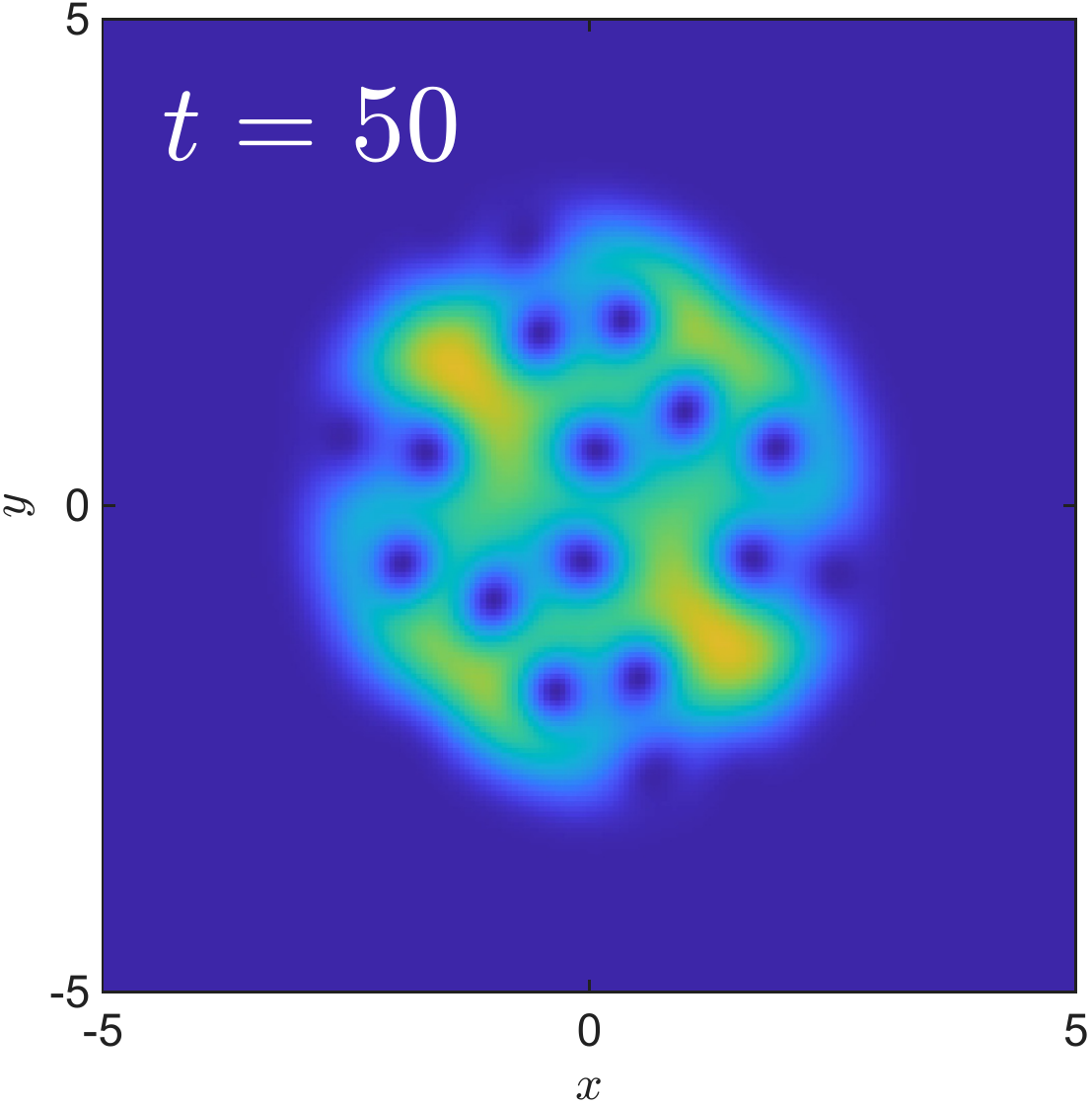}%
\hspace{0.22em}
\includegraphics[width=\myw]{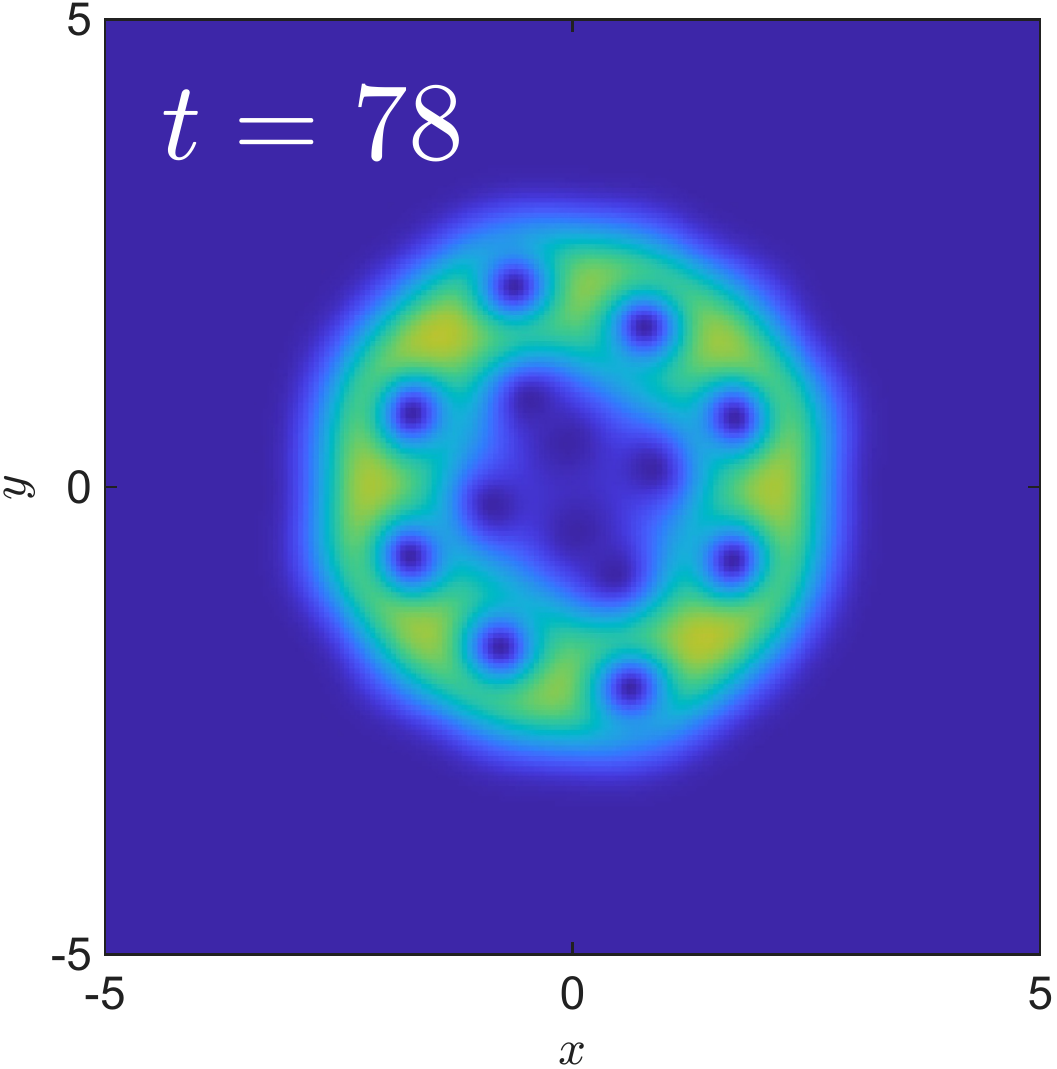}%
\hspace{0.22em}
\includegraphics[width=\mywc]{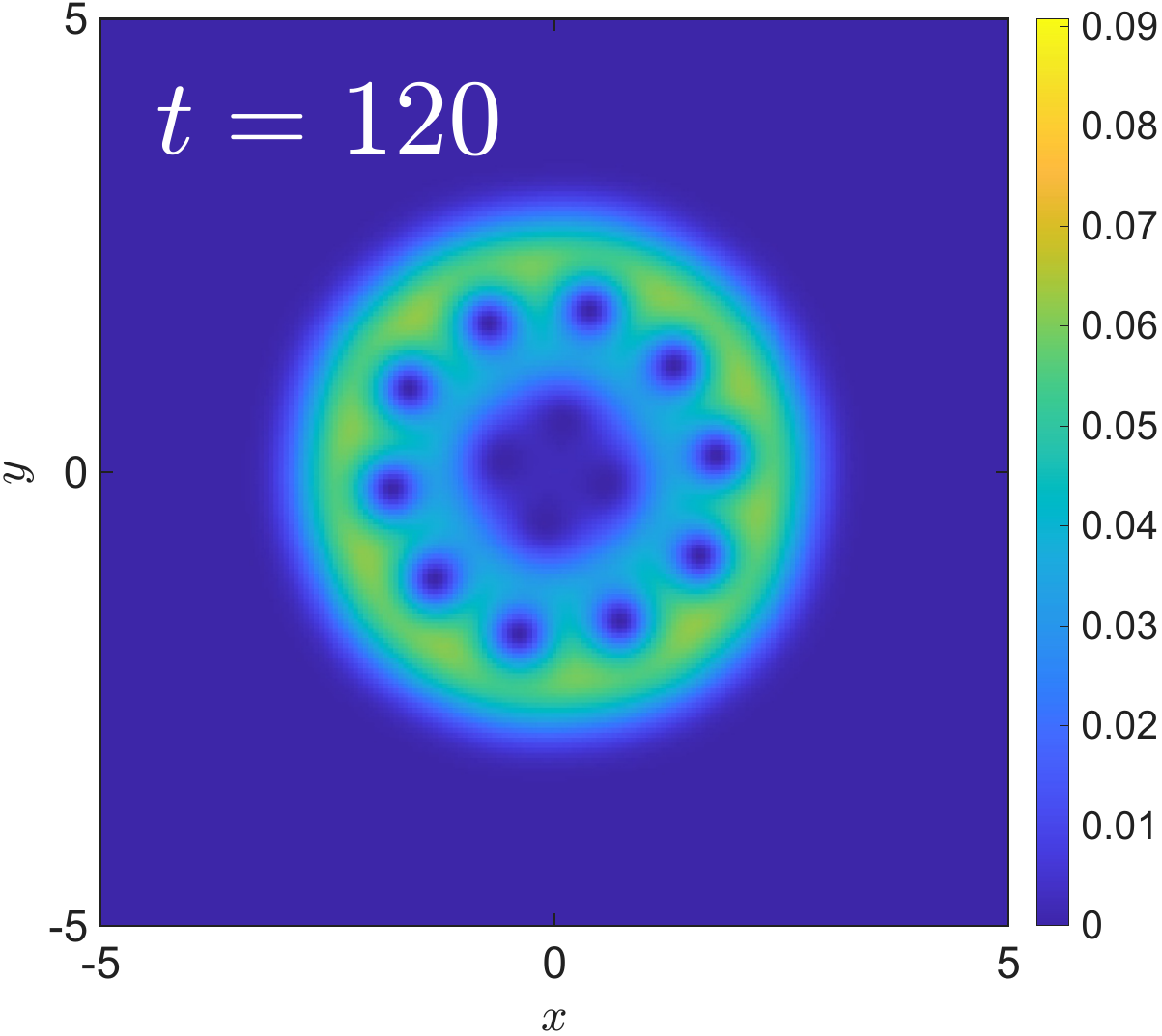}%
\par\vspace{-0.1em}
\includegraphics[width=\myw]{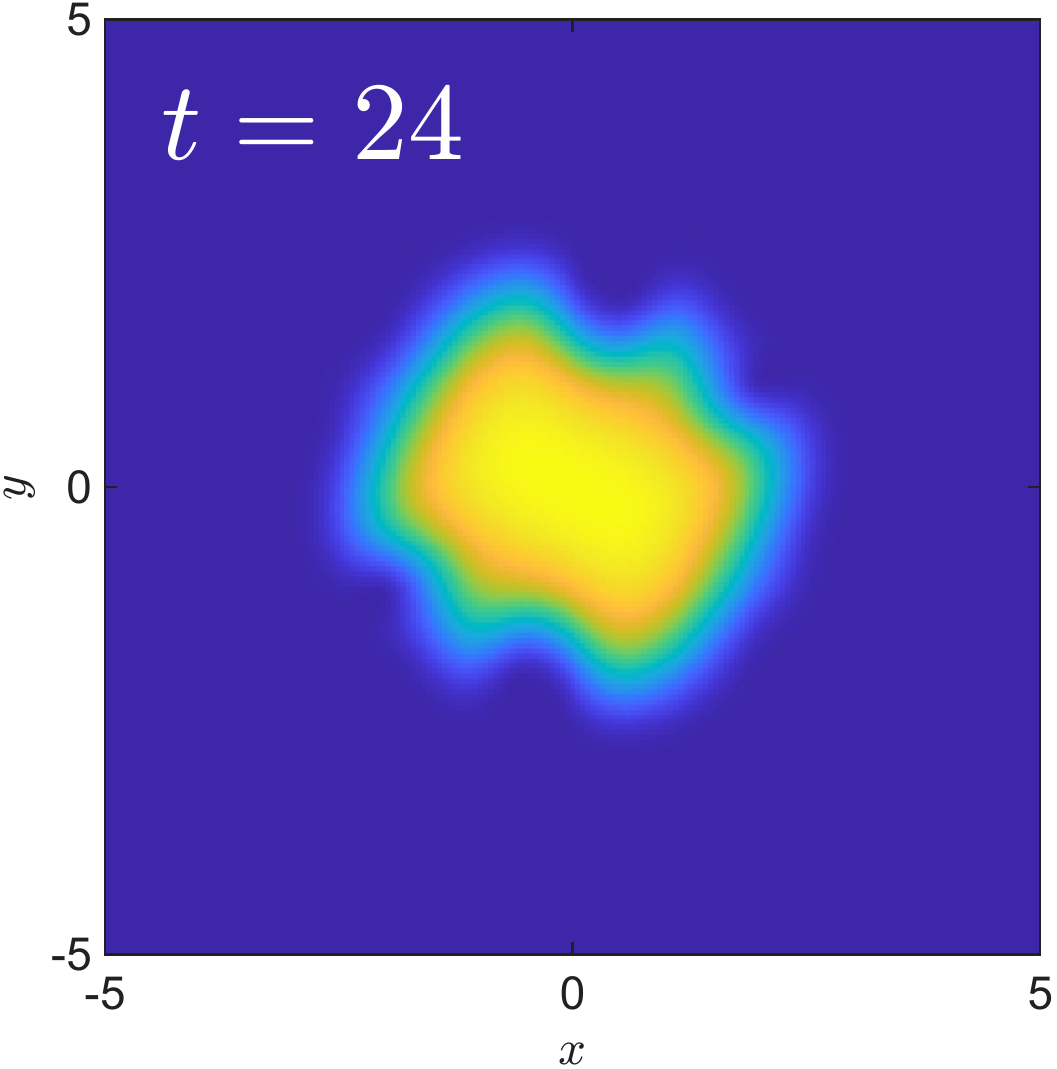}%
\hspace{0.22em}
\includegraphics[width=\myw]{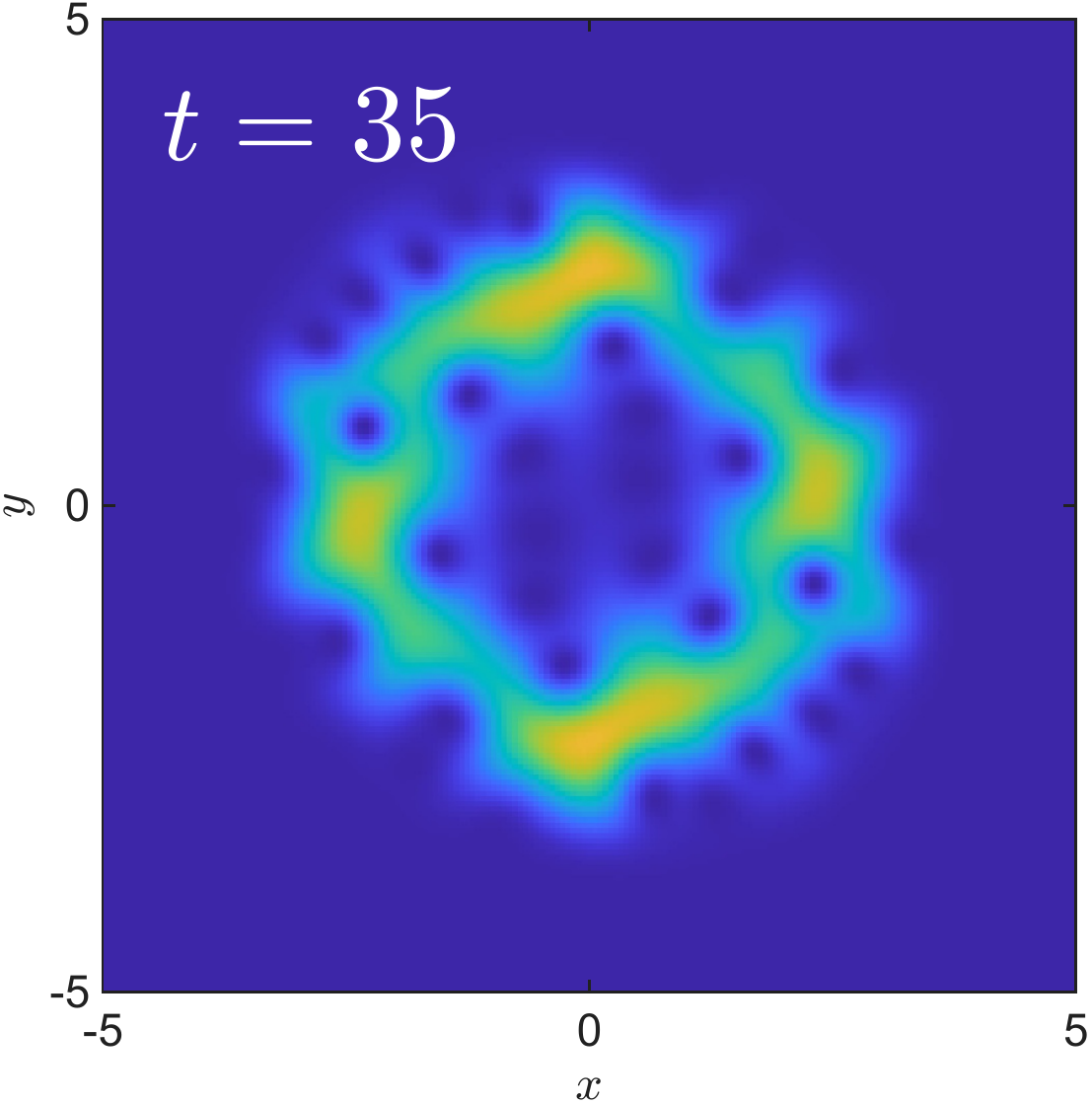}%
\hspace{0.22em}
\includegraphics[width=\myw]{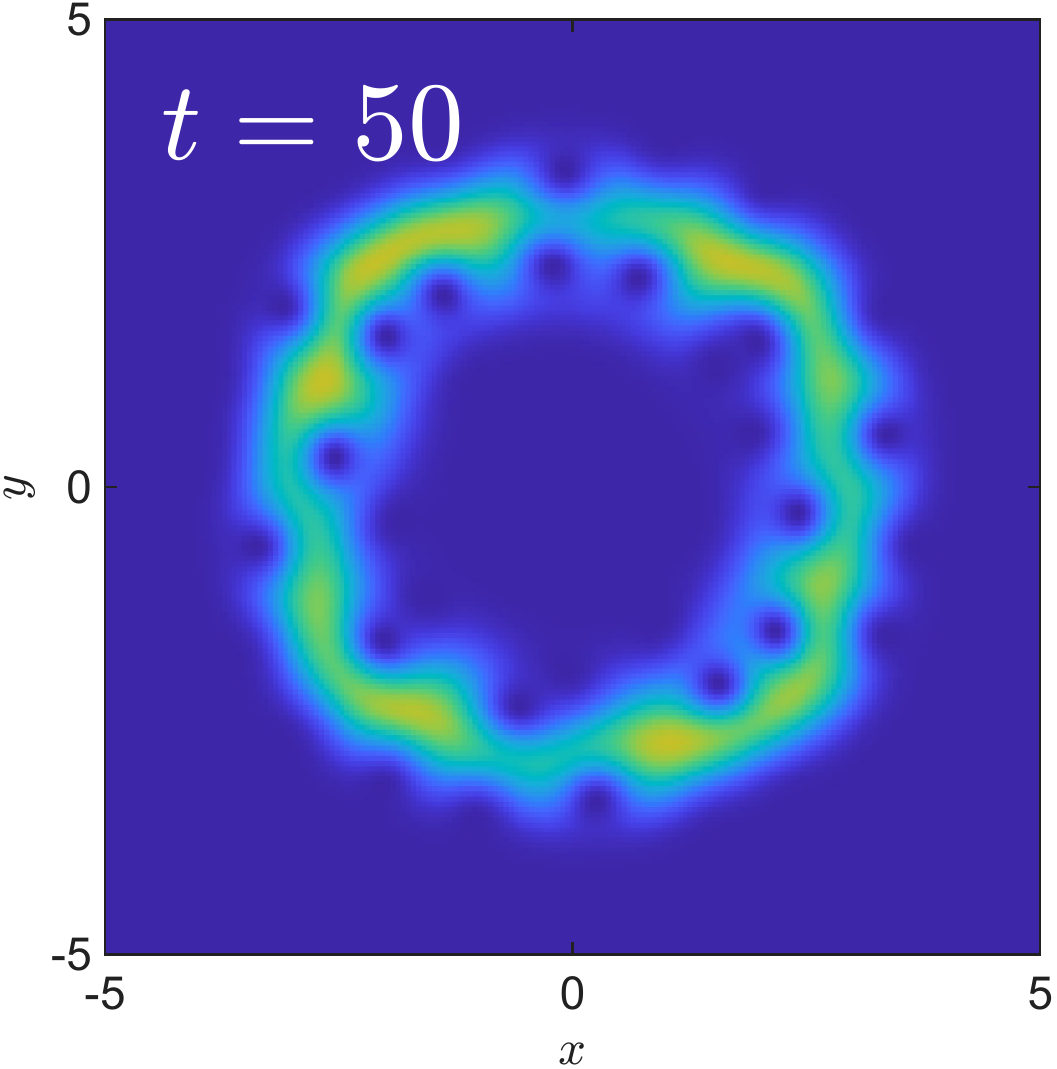}%
\hspace{0.22em}
\includegraphics[width=\mywc]{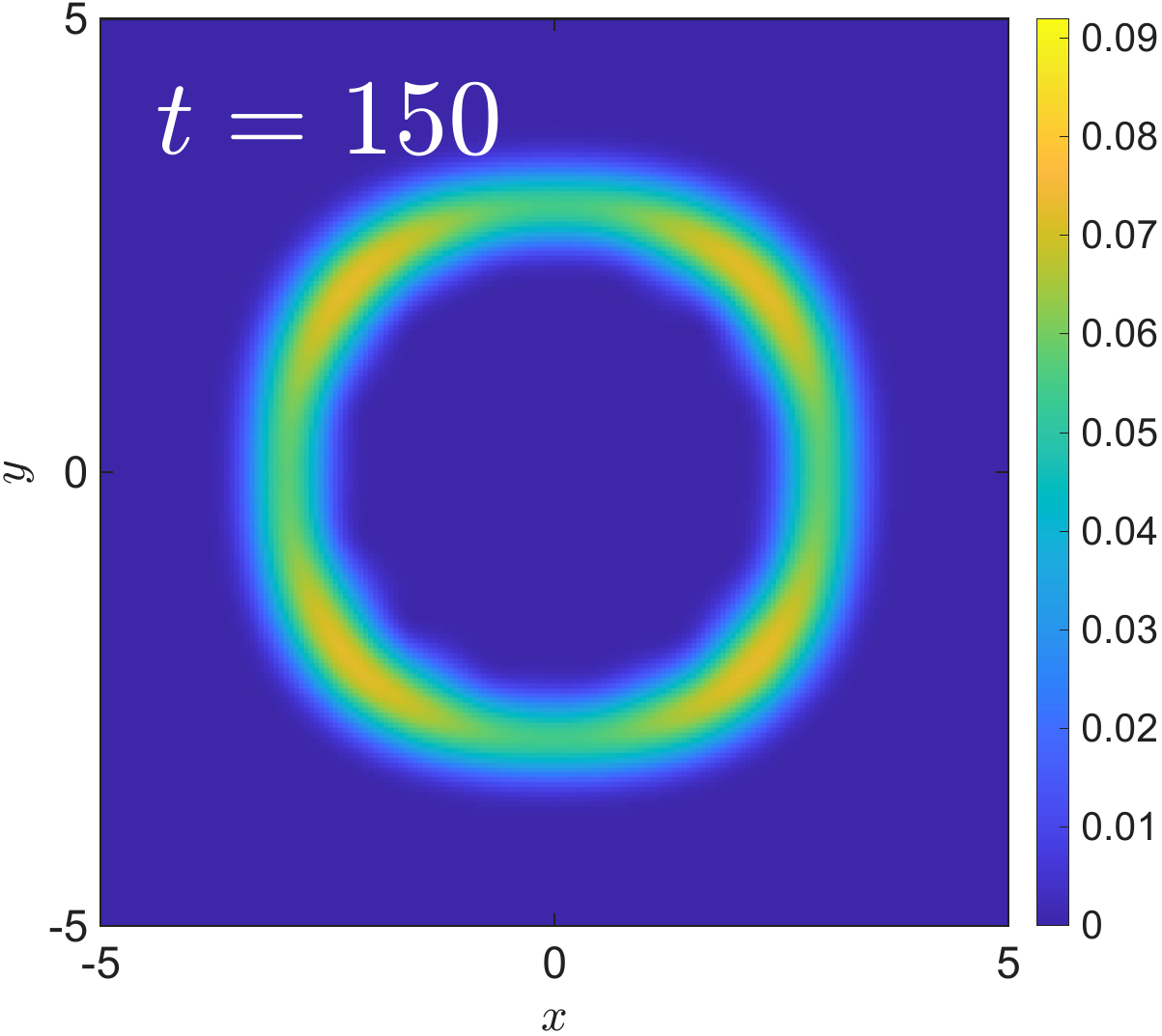}%
\vspace{-0.2cm}
\caption{Evolution of the density $|\psi(x,y,t)|^2$ in \mbox{Example~\ref{ex:giant_vortex}} for two rotation frequencies. Top row: $\omega=2.5$; bottom row: $\omega=3.4$.}
\label{fig:fast_rotation}
\end{figure}

Fig.~\ref{fig:fast_rotation} shows density snapshots for $\omega=2.5$ and $\omega=3.4$  at representative times spanning the main stages of the energy and angular-momentum evolution. For $\omega=2.5$, a central low-density hole gradually develops as vortices migrate inward, around which the vortices form an approximately circular arrangement rather than the triangular lattice observed in the harmonic-trap case. For $\omega=3.4$, the central density depletion becomes more pronounced, and the condensate eventually exhibits a smooth annular density profile. The corresponding phase fields resemble those in Fig.~\ref{fig:phase}, with phase defects located within or near the central hole. These observations are consistent with the giant-vortex formation scenario reported in \cite{kasamatsu2002giant}.

\section{Conclusions}
\label{sec:conclusions}
We developed two second-order CN-type schemes for dGPE. We first analyzed the time-semidiscrete CN scheme, establishing mass conservation and energy-dissipation law, from which the long-time behavior follows, characterized by uniform $H^1$ boundedness and subsequential convergence toward a stationary state. The fully discrete scheme was then shown to retain these structural properties, with solvability and second-order error estimates established in the discrete $L^2$ norm. Furthermore, by using a discrete G{\aa}rding inequality to control the rotating linear operator, the stability and error analysis holds for any fixed rotation frequency. To improve computational efficiency, we further proposed a linearly implicit CN scheme based on temporal extrapolation and an auxiliary chemical-potential correction. The scheme conserves mass, retains second-order accuracy, and admits an energy-dissipation residual bound, while the auxiliary correction is of $\mathcal{O}(\tau^2 + h^2)$. Numerical experiments confirmed the predicted convergence rates and demonstrated the computational advantage of the linearly implicit scheme. Long-time simulations further showed that the method accurately captures the transient vortex-lattice formation dynamics and the fast-rotation regime in quadratic-plus-quartic traps, providing an efficient and analytically justified numerical approach for simulating dissipative rotating condensates.

\appendix
\section{Newton solver for the fully discrete CN scheme}
\label{app:cn_newton}
At each time level, write $\psi^{n+1}=u+\mathrm{i}v$ and
$U=(u,v)^T\in\mathbb R^{2N}$, where $N=(N_x-1)(N_y-1)$. Let $F(U)=0$ denote the nonlinear system. Its Jacobian admits the decomposition
\begin{equation*}
J(U)=J_{\rm loc}(U)+S(U)G(U)^T,
\quad
S(U)=
\begin{bmatrix}
u^{n+\frac12}\\
v^{n+\frac12}
\end{bmatrix},
\quad
G(U)=\nabla_U\mu_h^{n+\frac12},
\end{equation*}
where $J_{\mathrm{loc}}(U)$ is obtained by holding $\mu_h^{n+\frac12}$ fixed when differentiating $F(U)$. Its block representation is $J_{\mathrm{loc}}(U)=
\begin{bmatrix}
J_{uu}&J_{uv}\\
J_{vu}&J_{vv}
\end{bmatrix}$, 
with $J_{**} \in \mathbb R^{N\times N}$. Specifically,
\begin{align*}
J_{uu}
&=\bigg(-\frac{\gamma}{\tau} +\frac{\mu_h^{n+\frac12}}{2}\bigg)I_N
-\frac12\Re A_h -g\operatorname{diag}
\big(u\odot u^{n+\frac12}+\frac{\rho}{2}\big),
\\
J_{uv}
&=-\frac1{\tau}I_N + \frac{\omega}{2}\hat{L}_z^h
-g\operatorname{diag}\big(v\odot u^{n+\frac12}\big),
\\
J_{vu}
&=\frac1{\tau}I_N -  \frac{\omega}{2}\hat{L}_z^h
-g\operatorname{diag}\big(u\odot v^{n+\frac12}\big),
\\
J_{vv}
&=\bigg(-\frac{\gamma}{\tau}+\frac{\mu_h^{n+\frac12}}{2}\bigg)I_N
-\frac12\Re A_h-g\operatorname{diag}
\big(v\odot v^{n+\frac12}+\frac{\rho}{2}\big).
\end{align*}
Here, $I_N$ is the identity matrix, $\odot$ denotes the componentwise product, $\Re A_h=-\frac12\Delta_h+V$, $\hat{L}_z^h:=\mathrm{i}L_z^h$, $u^{n+\frac12}:=\frac{u+\Re\psi^n}{2}$, $v^{n+\frac12}:=\frac{v+\Im\psi^n}{2}$, and $\rho:=\frac{|\psi^{n+1}|^2+|\psi^n|^2}{2}$.
At the $m$th Newton iteration, we solve
\begin{equation*}
J_{\mathrm{loc}}(U^{(m)})y=-F(U^{(m)}),
\quad
J_{\mathrm{loc}}(U^{(m)})z=S(U^{(m)}).    
\end{equation*}
The Sherman--Morrison formula gives
\begin{equation*}
\delta U^{(m)}
=y-z\frac{(G(U^{(m)}))^Ty}
{1+(G(U^{(m)}))^Tz},
\quad
U^{(m+1)}=U^{(m)}+\delta U^{(m)},    
\end{equation*}
provided that $J_{\mathrm{loc}}(U^{(m)})$ is nonsingular and $1+(G^{(m)})^Tz\ne0$. Thus, each Newton iteration requires two sparse linear
solves with the same coefficient matrix, avoiding a direct solve with the full Jacobian.


\bibliographystyle{siamplain}
\bibliography{references}

@article{choi1998phenomenological,
  title={{Phenomenological damping in trapped atomic Bose--Einstein condensates}},
  author={Choi, S. and Morgan, S. A. and Burnett, K.},
  journal={Phys. Rev. A},
  volume={57},
  number={5},
  pages={4057},
  year={1998},
  publisher={APS}
}

@article{tsubota2002vortex,
  title={{Vortex lattice formation in a rotating Bose--Einstein condensate}},
  author={Tsubota, Makoto and Kasamatsu, Kenichi and Ueda, Masahito},
  journal={Phys. Rev. A},
  volume={65},
  number={2},
  pages={023603},
  year={2002},
  publisher={APS}
}

@article{kasamatsu2003nonlinear,
  title={{Nonlinear dynamics of vortex lattice formation in a rotating Bose--Einstein condensate}},
  author={Kasamatsu, Kenichi and Tsubota, Makoto and Ueda, Masahito},
  journal={Phys. Rev. A},
  volume={67},
  number={3},
  pages={033610},
  year={2003},
  publisher={APS}
}

@article{kasamatsu2005three,
  title={{Three-dimensional dynamics of vortex-lattice formation in Bose--Einstein condensates}},
  author={Kasamatsu, Kenichi and Machida, Masahiko and Sasa, Narimasa and Tsubota, Makoto},
  journal={Phys. Rev. A},
  volume={71},
  number={6},
  pages={063616},
  year={2005},
  publisher={APS}
}

@article{bao2013optimal,
  title={{Optimal error estimates of finite difference methods for the Gross--Pitaevskii equation with angular momentum rotation}},
  author={Bao, Weizhu and Cai, Yongyong},
  journal={Math. Comp.},
  volume={82},
  number={281},
  pages={99--128},
  year={2013},
}

@article{cheng2020new,
  title={{A new Lagrange multiplier approach for gradient flows}},
  author={Cheng, Qing and Liu, Chun and Shen, Jie},
  journal={Comput. Methods Appl. Mech. Engrg.},
  volume={367},
  pages={113070},
  year={2020},
  publisher={Elsevier}
}

@article{cheng2020global,
  title={{Global constraints preserving scalar auxiliary variable schemes for gradient flows}},
  author={Cheng, Qing and Shen, Jie},
  journal={SIAM J. Sci. Comput.},
  volume={42},
  number={4},
  pages={A2489--A2513},
  year={2020},
  publisher={SIAM}
}

@article{shen2018scalar,
  title={{The scalar auxiliary variable (SAV) approach for gradient flows}},
  author={Shen, Jie and Xu, Jie and Yang, Jiang},
  journal={J. Comput. Phys.},
  volume={353},
  pages={407--416},
  year={2018},
  publisher={Elsevier}
}

@article{zhang2023new,
  title={{A new class of efficient SAV schemes with Lagrange multipliers for dissipative systems with global constraints}},
  author={Zhang, Yanrong and Shen, Jie},
  journal={East Asian J. Appl. Math.},
  volume={13},
  number={3},
  pages={550--575},
  year={2023},
}

@article{huang2025high,
  title={{High-order energy stable discrete variational derivative schemes for gradient flows}},
  author={Huang, Jizu},
  journal={IMA J. Numer. Anal.},
  volume={45},
  number={4},
  pages={2329--2360},
  year={2025},
  publisher={Oxford University Press}
}

@article{celledoni2012preserving,
  title = {Preserving energy resp. dissipation in numerical {PDEs} using the ``{Average Vector Field}'' method},
  author={Celledoni, Elena and Grimm, Volker and McLachlan, Robert I and McLaren, David I and O'Neale, Dion and Owren, Brynjulf and Quispel, G. R. W.},
  journal={J. Comput. Phys.},
  volume={231},
  number={20},
  pages={6770--6789},
  year={2012},
  publisher={Elsevier}
}

@article{yang2017numerical,
  title={{Numerical approximations for the molecular beam epitaxial growth model based on the invariant energy quadratization method}},
  author={Yang, Xiaofeng and Zhao, Jia and Wang, Qi},
  journal={J. Comput. Phys.},
  volume={333},
  pages={104--127},
  year={2017},
  publisher={Elsevier}
}

@article{zhao2017numerical,
  title={{Numerical approximations for a phase field dendritic crystal growth model based on the invariant energy quadratization approach}},
  author={Zhao, Jia and Wang, Qi and Yang, Xiaofeng},
  journal={Internat. J. Numer. Methods Engrg.},
  volume={110},
  number={3},
  pages={279--300},
  year={2017},
  publisher={Wiley Online Library}
}

@article{gross1963hydrodynamics,
  title={{Hydrodynamics of a superfluid condensate}},
  author={Gross, Eugene P},
  journal={J. Math. Phys.},
  volume={4},
  number={2},
  pages={195--207},
  year={1963},
  publisher={American Institute of Physics}
}

@article{pitaevskii1961vortex,
  title={{Vortex lines in an imperfect Bose gas}},
  author={Pitaevskii, Lev P},
  journal={Sov. Phys. JETP},
  volume={13},
  number={2},
  pages={451--454},
  year={1961}
}

@article{pitaevskii1959phenomenological,
  title={{Phenomenological theory of superfluidity near the {$\lambda$} point}},
  author={Pitaevskii, L. P.},
  journal={Sov. Phys. JETP},
  volume={8},
  number={2},
  pages={282--287},
  year={1959}
}

@article{proukakis2004parametric,
  title={{Parametric driving of dark solitons in atomic Bose--Einstein condensates}},
  author={Proukakis, N. P. and Parker, N. G. and Barenghi, C. F. and Adams, C. S.},
  journal={Phys. Rev. Lett.},
  volume={93},
  number={13},
  pages={130408},
  year={2004},
  publisher={APS}
}

@article{bland2022two,
  title={{Two-dimensional supersolid formation in dipolar condensates}},
  author={Bland, Thomas and Poli, Elena and Politi, Claudia and Klaus, Lauritz and Norcia, Matthew A and Ferlaino, Francesca and Santos, Luis and Bisset, Russell N},
  journal={Phys. Rev. Lett.},
  volume={128},
  number={19},
  pages={195302},
  year={2022},
  publisher={APS}
}

@article{bao2013mathematical,
  title={{Mathematical theory and numerical methods for Bose--Einstein condensation}},
  author={Bao, Weizhu and Cai, Yongyong},
  journal={Kinet. Relat. Models},
  volume={6},
  number={1},
  pages={1--135},
  year={2013},
}

@article{kasamatsu2002giant,
  title={{Giant hole and circular superflow in a fast rotating Bose-Einstein condensate}},
  author={Kasamatsu, Kenichi and Tsubota, Makoto and Ueda, Masahito},
  journal={Phys. Rev. A},
  volume={66},
  number={5},
  pages={053606},
  year={2002},
  publisher={APS}
}

@article{cui2018optimal,
  title={{Optimal {$H^1$}-error estimates for Crank--Nicolson finite difference scheme for Gross--Pitaevskii equation with angular momentum rotation term}},
  author={Cui, Jin and Jiang, Chaolong and Wang, Yushun},
  journal={East Asian J. Appl. Math.},
  volume={8},
  number={3},
  pages={385--398},
  year={2018},
}

@article{wang2018unconditional,
  title={{Unconditional and optimal {$H^1$} error estimate of a Crank--Nicolson finite difference scheme for the Gross--Pitaevskii equation with an angular momentum rotation term}},
  author={Wang, Tingchun and Jiang, Jiaping and Xue, Xiang},
  journal={J. Math. Anal. Appl.},
  volume={459},
  number={2},
  pages={945--958},
  year={2018},
  publisher={Elsevier}
}

@article{antonelli2024existence,
  title   = {{Existence and large time behavior for a dissipative Variant of the rotational {NLS} equation}},
  author  = {Antonelli, Paolo and Shakarov, Boris},
  journal = {Commun. Math. Sci.},
  volume  = {22},
  number  = {6},
  pages   = {1601--1633},
  year    = {2024},
}

@article{cheskidov2017global,
  title={{Global attractor for a Ginzburg--Landau type model of rotating Bose--Einstein condensates}},
  author={Cheskidov, Alexey and Marahrens, Daniel and Sparber, Christof},
  journal={Dyn. Partial Differ. Equ.},
  volume={14},
  number={1},
  pages={5--32},
  year={2017},
  publisher={International Press}
}

@article{matsuo2001dissipative,
  title={{Dissipative or conservative finite-difference schemes for complex-valued nonlinear dartial differential equations}},
  author={Matsuo, Takayasu and Furihata, Daisuke},
  journal={J. Comput. Phys.},
  volume={171},
  number={2},
  pages={425--447},
  year={2001},
  publisher={Academic Press}
}

@article{madison2001stationary,
  title={{Stationary states of a rotating Bose--Einstein condensate: routes to vortex nucleation}},
  author={Madison, K. W. and Chevy, F. and Bretin, V. and Dalibard, J.},
  journal={Phys. Rev. Lett.},
  volume={86},
  number={20},
  pages={4443--4446},
  year={2001},
  publisher={American Physical Society}
}

@article{zhao2025kolmogorov,
  title={{Kolmogorov scaling in turbulent 2D Bose--Einstein condensates}},
  author={Zhao, Mingshu and Tao, Junheng and Spielman, I. B.},
  journal={Phys. Rev. Lett.},
  volume={134},
  number={8},
  pages={083402},
  year={2025},
  publisher={American Physical Society}
}

@article{akrivis1991fully,
  title={{On fully discrete Galerkin methods of second-order temporal accuracy for the nonlinear Schr\"odinger equation}},
  author={Akrivis, Georgios D. and Dougalis, Vassilios A. and Karakashian, Ohannes A.},
  journal={Numer. Math.},
  volume={59},
  number={1},
  pages={31--53},
  year={1991},
  publisher={Springer}
}

@article{zouraris2001convergence,
  title={{On the convergence of a linear two-step finite element method for the nonlinear Schr\"odinger equation}},
  author={Zouraris, Georgios E.},
  journal={ESAIM Math. Model. Numer. Anal.},
  volume={35},
  number={3},
  pages={389--405},
  year={2001},
  publisher={EDP Sciences}
}

@article{qiao2015error,
  author  = {Qiao, Zhonghua and Tang, Tao and Xie, Hehu},
  title   = {{Error analysis of a mixed finite element method
             for the molecular beam epitaxy model}},
  journal = {SIAM J. Numer. Anal.},
  volume  = {53},
  number  = {1},
  pages   = {184--205},
  year    = {2015}
}

@article{gong2021supplementary,
  title={{Supplementary variable method for thermodynamically consistent partial differential equations}},
  author={Gong, Yuezheng and Hong, Qi and Wang, Qi},
  journal={Comput. Methods Appl. Mech. Engrg.},
  volume={381},
  pages={113746},
  year={2021},
  publisher={Elsevier}
}

@article{feng2021highorder,
  title={{High-order mass- and energy-conserving SAV-Gauss collocation finite element methods for the nonlinear Schr{\"o}dinger equation}},
  author={Feng, Xiaobing and Li, Buyang and Ma, Shu},
  journal={SIAM J. Numer. Anal.},
  volume={59},
  number={3},
  pages={1566--1591},
  year={2021},
  publisher={SIAM}
}

\end{document}